\pdfoutput=1
\documentclass[11pt, a4paper]{article}
\usepackage[a4paper,marginparwidth=2cm, scale=0.75, heightrounded]{geometry}
\usepackage[utf8]{inputenc} %
\usepackage{scrextend}
\usepackage[ngerman,main=english]{babel}
  \babeltags{german=ngerman}
\usepackage{graphicx}
\usepackage[labelfont=bf]{caption}
\usepackage{subcaption}
\usepackage{amsthm,amsmath,mathtools,amssymb,amsfonts,multicol}
\usepackage{bm}
\usepackage{longtable}
\usepackage{mathrsfs}
\usepackage{tikz-cd}
\usepackage{marvosym}
\usepackage{array}
\usepackage{slashed}
\usepackage[autostyle=true]{csquotes}
\usepackage[final]{microtype}
\usepackage{setspace}
\usepackage{titlesec}
\usepackage[pdfusetitle, linktocpage, hypertexnames=false]{hyperref}
\usepackage{xcolor}
\usepackage{todonotes}
\usepackage{comment}
\usepackage{xfrac}
\usepackage[shortlabels]{enumitem}
  \newlist{myenumi}{enumerate}{1}
  \newlist{myenuma}{enumerate}{1}
\usepackage{ifluatex}
\ifluatex
   \usepackage{fontspec}
   \usepackage{unicode-math}
\else
  \usepackage{lmodern}
  \usepackage[T1]{fontenc}
\fi
\usepackage[backend=biber,
            citestyle=alphabetic,
            bibstyle=alphabetic,
            maxnames=5,
            maxbibnames=9,
            maxcitenames=3, 
            maxalphanames = 4,
            url=false,
            urldate=comp,
            doi=true,
            isbn=false,
            giveninits=true,
            eprint=false,
            noerroretextools]{biblatex}

\bibliography{literatur.bib}
\AtEveryBibitem{\clearfield{month}}
\AtEveryBibitem{\clearfield{day}}
\AtEveryBibitem{\clearlist{language}}
\usepackage[noabbrev]{cleveref} %
\theoremstyle{plain}

\newtheorem{thm}{Theorem}[section]
\newtheorem*{thm*}{Theorem}
\newtheorem{lem}[thm]{Lemma}
\newtheorem*{lem*}{Lemma}
\newtheorem*{claim*}{Claim}
\newtheorem{cor}[thm]{Corollary}
\newtheorem{prop}[thm]{Proposition}

\theoremstyle{definition}

\newtheorem{defi}[thm]{Definition}

\theoremstyle{remark}

\newtheorem{ex}[thm]{Example}
\newtheorem{rem}[thm]{Remark}

\newtheorem{nota}[thm]{Notation}
\newtheorem*{nota*}{Notation}
\newtheorem{const}[thm]{Construction}
\newtheorem*{const*}{Construction}
\newtheorem{setup}[thm]{Setup}

\theoremstyle{plain}

\newtheorem*{que*}{Open Question}

\newtheorem{prethm}{Theorem}

\newtheorem{preprop}[prethm]{Proposition}

\theoremstyle{definition}
\newtheorem{predef}[prethm]{Definition}
\newtheorem{preex}[prethm]{Example}

\theoremstyle{remark}

\numberwithin{equation}{section}
\crefname{figure}{Figure}{Figures}
\crefname{nota}{Notation}{Notations}
\crefname{table}{Table}{Tables}
\crefname{que}{Open Question}{Open Questions}
\crefname{thm}{Theorem}{Theorems}
\crefname{lem}{Lemma}{Lemmas}
\crefname{defi}{Definition}{Definitions}
\crefname{cor}{Corollary}{Corollaries}
\crefname{prop}{Proposition}{Propositions}
\crefname{ex}{Example}{Examples}
\crefname{setup}{Setup}{Setups}
\crefname{rem}{Remark}{Remarks}
\crefname{const}{Construction}{Constructions}
\crefname{conj}{Conjecture}{Conjectures}
\crefname{section}{Section}{Sections}
\crefname{chapter}{Chapter}{Chapters}
\crefname{appendix}{Appendix}{Appendices}
\crefdefaultlabelformat{#2\textup{#1}#3}
\creflabelformat{enumi}{(#2#1#3)}
\crefname{prethm}{Theorem}{}
\crefname{precor}{Corollary}{}
\crefname{prelem}{Lemma}{}
\crefname{preprop}{Proposition}{}
\crefname{pregen}{Principle}{}
\crefname{predef}{Definition}{}
\crefname{preex}{Example}{}
\crefname{guide}{Guideline}{}
\newcommand{\crefSharedCounter}[2]{\AtBeginEnvironment{#2}{\crefalias{#1}{#2}}}
\forcsvlist{\crefSharedCounter{thm}}{lem,cor,prop,defi,ex,rem,conj,quest,nota,const,setup,que}
\forcsvlist{\crefSharedCounter{prethm}}{prelem,precor,preprop,predef,preex}
\usepackage{xparse}
\usepackage{autonum} 
\usepackage{thomasmacros}
\NewDocumentCommand{\Dirac}{}{\mathcal{D}}
\renewcommand{\epsilon}{\varepsilon}
\renewcommand{\phi}{\varphi}

\newcommand{\slfrac}[2]{\left.#1\middle/#2\right.}

\DeclareMathOperator{\Hhat}{\hat{H}}
\DeclareMathOperator{\Hcheck}{\check{H}}
\DeclareMathOperator{\Dmax}{\Dirac_{\mathrm{max}}}
\DeclareMathOperator{\DB}{\Dirac_{B}}
\DeclareMathOperator{\Dmin}{\Dirac_{\mathrm{min}}}
\newcommand{\Rmap}{\mathscr{R}}
\newcommand{\Emap}{\mathcal{E}}
\newcommand{\ad}{\mathrm{ad}}
\newcommand\restrict[2]{#1\raisebox{-.2ex}{$|$}\raisebox{-0.6ex}{}_{#2}}
\DeclarePairedDelimiterX\pairing[2]{\langle\mkern-5mu\langle}{\rangle\mkern-5mu\rangle}{#1\mkern2mu,#2}
   \allowdisplaybreaks[4]
\setlist{topsep=6pt plus 2pt minus 2pt, partopsep=0pt, itemsep=4pt, parsep=0pt}
\setlist[enumerate]{label=\upshape(\arabic*), ref=\arabic*}
\setlist[myenumi]{label=\upshape(\roman*), ref=\roman*}
\setlist[myenuma]{label=\upshape(\alph*), ref=\alpha*}
  \usepackage{tocloft}
  \titleformat*{\section}{\large\bfseries}
  \titleformat*{\subsection}{\bfseries}
  \titleformat{\subsubsection}{\itshape}{\thesubsubsection}{0.5em}{}
\usepackage{titling}
\usepackage{authblk}
 
\title{\Large\textbf{Boundary value problems for first-order differential operators on bundles of Hilbert \texorpdfstring{$\Cstar$}{C*}-modules}}
\author{
  Thomas Tony
}
\date{\vspace{-2.5\baselineskip}}
\hypersetup{
  colorlinks=true,
  allcolors=blue,
  pdfauthor=Thomas Tony,
}
\newcommand*{\keywordbullet}{\,\textcolor{darkgray}{\scriptsize\textbullet\footnotesize\,}}
\providecommand{\keywords}[4]
{
  \footnotesize
  \textbf{\textit{Keywords---}} #1\keywordbullet #2\keywordbullet #3\keywordbullet #4
}
\AtEndDocument{\bigskip{\footnotesize%
  \textsc{Texas A\&M University, Department of Mathematics, 155 Ireland Street, TX 77843, USA} \par  
  email:~\href{mailto:math@ttony.eu}{math@ttony.eu}, url:~\href{https://www.ttony.eu}{www.ttony.eu}
}}
\definecolor{myCustomColor}{rgb}{0.0, 0.2, 0.4}
\begin{document}
\maketitle
\begin{abstract}
  We develop a theory of boundary value problems for first-order differential operators acting on smooth sections of bundles of finitely generated projective Hilbert $\Cstar$-modules. This extends the framework of Bär and Ballmann to the Hilbert module setting, where the fibers can be infinite-dimensional as vector spaces. We introduce a class of elliptic boundary conditions and give criteria for the associated unbounded operators to be self-adjoint, regular, and Fredholm. Finally, we prove a splitting theorem relating the index of an operator on a manifold without boundary to that of a suitable boundary value problem obtained by cutting the manifold open along a two-sided hypersurface.
\end{abstract}
\keywords{Elliptic boundary conditions}{regularity}{Hilbert $\Cstar$-module bundles}{higher index theory}
\normalsize
%
\begingroup
  \setstretch{1}
  \tableofcontents
\endgroup
%
%
\section{Introduction and main results}
Questions about scalar curvature on manifolds with boundary have led to several applications of boundary conditions for first-order elliptic differential operators \cite{Gromov2023}. Examples include the band rigidity theorem of \textcite{Cecchini2024} and the scalar and mean curvature rigidity theorem of \textcite{Lott2021} (see also \cite{Baer2024,Brendle2025,Wang2025}). For finite-rank vector bundles, the classical theory gives conditions under which the resulting operators are Fredholm and thus have a well-defined index \cite{Atiyah1964,Atiyah1975,Booss1993,Baer2012}. In scalar curvature comparison geometry, higher index theory \cite{Willett2020} can strengthen results based on classical invariants such as the $\widehat A$-genus. For instance, higher index methods have been used to derive new obstructions to positive scalar curvature \cite{Rosenberg1983,Hanke2015} and to generalize classical extremality and rigidity theorems \cite{Tony2025a,Riedler2026}.\medbreak
In this article, we therefore develop a theory of boundary value problems for first-order differential operators acting on smooth sections of bundles of finitely generated projective Hilbert $\Cstar$-modules, with the aim of applying higher-index methods to manifolds with boundary. One of the main motivations for developing this theory was to extend the band rigidity theorem of Cecchini and Zeidler to the setting of higher index theory. We carry out this application in the article \cite{Tony2026b}. We follow the general strategy of \textcite{Baer2012}. A main difficulty is that the fibers of a Hilbert $\Cstar$-module bundle can be infinite-dimensional as vector spaces, and the adapted boundary operator need not have discrete spectrum even when the boundary is compact. The construction of the hybrid Sobolev spaces and the definition of elliptic boundary conditions in \cite{Baer2012} therefore need to be adapted, and higher elliptic regularity requires a separate argument. To obtain a well-defined index class, we must also establish Fredholmness using the Hilbert module notion of compactness.
\medbreak
Let~$\A$ be a unital $\Cstar$-algebra, $E$ and~$F$ two bundles of finitely generated projective Hilbert $\A$-modules over a Riemannian manifold~$M$ with compact boundary~$\partial M$, and 
$$\Dirac\colon \Cinfty\brackets{M,E}\to \Cinfty\brackets{M,F}$$
a first-order $\A$-linear differential operator. We make the following two assumptions on the differential operator~$\Dirac$ (cf.\ \cite[Definition~1.4]{Baer2012} and \cite[Definition~1.13]{Ebert2016}): 
\begin{enumerate}
  \item \label{item:boundary-symmetric}
    $\Dirac$ is \textit{boundary symmetric} with respect to some vector field~$T$ of~$M$ along $\partial M$ pointing into the interior of~$M$, i.e.\ for all $x\in \partial M$ the principal symbol $\restrict{\sigma_{\Dirac}\brackets{\eta}}{x}$ is invertible for every nonzero covector~$\eta\in T_x^*M$, and
    \begin{equation}
      \restrict{\sigma_{\Dirac}\brackets{\tau}}{x}^{-1}\comp \restrict{\sigma_{\Dirac}\brackets{\xi}}{x} \in \End\brackets{E_x,E_x} 
      \quad \text{and} \quad
      \restrict{\sigma_{\Dirac}\brackets{\xi}}{x} \comp \restrict{\sigma_{\Dirac}\brackets{\tau}}{x}^{-1} \in \End\brackets{F_x,F_x}
    \end{equation}
    are skew-Hermitian for all covector fields~$\xi$ of~$M$ satisfying $\xi\brackets{T}=0$. Here~$\sigma_\Dirac$ denotes the principal symbol of~$\Dirac$, and~$\tau$ the covector field along~$\partial M$ associated to the normalized normal component of~$T$ (\cref{DefBoundarySymmetric}).
  \item \label{item:complete}
    \textit{$M$ is complete for~$\Dirac$}, i.e.\ there exists a proper smooth function~$f\colon M\to \R$ which is bounded from below such that the commutator $\sqbrackets{\Dirac,f}$ extends to a bounded operator from $\Ltwo\brackets{M,E}$ to $\Ltwo\brackets{M,F}$ (\cref{def:formal-adjoint-symbol-complete}~(\ref{item:def-complete})). 
\end{enumerate}
On a complete Riemannian manifold~$M$, a Dirac-type operator~$\Dirac$ is boundary symmetric and~$M$ is complete for~$\Dirac$ (see \cref{ex:Diractyp-operator} and \cite[Example~1.6]{Baer2012}).
Boundary symmetry implies that, in a suitable collar neighborhood of the boundary, the differential operator~$\Dirac$ takes the form
$$\Dirac=\sigma_\Dirac\brackets{\mathd t}\brackets{\partial_t+A+R_t}$$
for a suitable rest term~$R_t$ and a formally self-adjoint elliptic first-order $\A$-linear differential operator $A\colon \Cinfty\brackets{\partial M,E}\to \Cinfty\brackets{\partial M,E}$ (\cref{PropNormalForm}). Such an operator~$A$ is called an \textit{adapted boundary operator}.\medbreak
The \textit{minimal extension} of~$\Dirac$ is the closure of the densely defined unbounded operator $\Dirac_{\mathrm{cc}}\colon \Cccinfty\brackets{M,E}\to \Ltwo\brackets{M,F}$, and the \textit{maximal extension} is the adjoint of the densely defined unbounded operator $\Dirac^\dagger_{\mathrm{cc}}\colon \Cccinfty\brackets{M,F} \to \Ltwo\brackets{M,E}$. Here $\Cccinfty\brackets{M,E}$ denotes the smooth sections compactly supported in the interior of the manifold~$M$, and $\Dirac^\dagger$ denotes the formal adjoint of the differential operator~$\Dirac$ (\cref{subsec:differential-operators-preliminaries}). We denote these extensions by~$\Dmin$ and~$\Dmax$, respectively. Under these assumptions, $\dom\brackets{\Dmin}\subseteq \dom\brackets{\Dmax}$ with equality if and only if the boundary of~$M$ is empty. We define boundary conditions such that they give rise to closed extensions between the minimal and the maximal extensions
\begin{equation}
  \dom\brackets{\Dmin}\subseteq \dom\brackets{\Dirac_B}\subseteq \dom\brackets{\Dmax}.
\end{equation}
Every closed extension between~$\Dmin$ and~$\Dmax$ is of this form. In order to describe boundary conditions purely by data on the boundary, we use the restriction map~$\Rmap$. This is a bounded extension of the map~$\Rmap_0\colon \Ccinfty\brackets{M,E}\to \Cinfty\brackets{\partial M,E}$, $u\mapsto \restrict{u}{\partial M}$, to $\dom\brackets{\Dmax}$ and a suitable target Sobolev space $\Hcheck_A\brackets{\partial M,E}$ (\cref{DefHhatHcheck}). 
\begin{preprop}[Restriction map\,---\,\cref{ThmRestrictionMap}] \label{preprop:restriction-map}
  The restriction map~$\Rmap_0\colon \Ccinfty\brackets{M,E}\to \Cinfty\brackets{\partial M,E}$, $u\mapsto \restrict{u}{\partial M}$, extends to a surjective bounded operator
  \begin{equation}
    \Rmap\colon \dom\brackets{\Dmax}\To{} \Hcheck_A\brackets{\partial M,E}
  \end{equation}
  with kernel given by~$\dom\brackets{\Dmin}$. 
\end{preprop}
Here we define for $k\in \N_0$ the \textit{hybrid Sobolev space} $\Hcheck^k_A\brackets{\partial M,E}$ as the completion of the smooth sections on~$\partial M$ with respect to the $\A$-valued inner product
  \begin{equation}
    \scalarproduct{\placeholder}{\placeholder}_{\Hcheck_A^k}=\Ltwoscalarproduct{\brackets{1+A^2}^k\check{f}\brackets{A}\placeholder}{\placeholder}
  \end{equation}
  where~$\check{f}\colon \R\to \R_{> 0}$ is some smooth function which is equal to $\abs{x}$ for $x\leq -1$ and equal to $\slfrac{1}{x}$ for~$x\geq 1$. Similarly we define the $\Hhat_A^k$-spaces with respect to the function $\hat{f}\brackets{x}\coloneqq \check{f}\brackets{-x}$ instead of~$\check{f}$, and write~$\Hcheck_A$ and~$\Hhat_A$ for~$\Hcheck_A^0$ and~$\Hhat_A^0$, respectively. In the definition of the hybrid Sobolev spaces it is important to avoid projections onto certain parts of the spectrum of the adapted boundary operator, since its spectrum can be non-discrete even on a compact boundary.
\begin{proof}[Proof (sketch)]
The proof of \cref{preprop:restriction-map} follows the strategy of \textcite{Baer2012}. It splits into three steps. The first step is to define a suitable extension map
$$\Emap\colon \Cinfty\brackets{\partial M,E}\to \dom\brackets{\Dmax}$$
and show that it extends to a bounded operator with domain $\Hcheck_A\brackets{\partial M,E}$ (see \cref{DefExtensionMap} and \cref{PropExtensionMapEstimatesExtension}). Here it is crucial to use the normal form of the differential operator~$\Dirac$ in a collar of the boundary. The second step is to show that the $\Ltwo$-scalar product extends to a perfect pairing 
$$\pairing{\placeholder}{\placeholder}\colon \Hhat_A\brackets{\partial M,E}\times \Hcheck_A\brackets{\partial M,E} \to \A.$$
Together with the extension map, this pairing shows that the restriction map extends to a bounded operator from the closure of $\Ccinfty\brackets{M,E}$ with respect to the graph norm of~$\Dirac$ to $\Hcheck_A\brackets{\partial M,E}$ (see \cref{DefPerfectPairing}, \cref{LemPerfectPairing} and \cref{LemRestrictionMapEstimatesExtension}). The last step is to show that the compactly supported smooth sections are dense in $\dom\brackets{\Dmax}$ with respect to the graph norm of~$\Dirac$ (\cref{prop:smooth-compact-dense-in-domDmax}). This follows from the assumption that~$M$ is complete for~$\Dirac$ and the existence of local Friedrichs mollifiers (\cref{LemFriedrichsMollifier}).
\end{proof}
We use the hybrid Sobolev spaces and the restriction map~$\Rmap$ in \cref{preprop:restriction-map} to define (right-elliptic complementable self-adjoint) boundary conditions.
\begin{predef}[Right-elliptic complementable and self-adjoint boundary conditions] \label{def:boundary-condition}
  \phantom \newline
  \vspace{-0.5 \baselineskip}
  \begin{enumerate}
    \item \label{def:item-boundary-condition}
      An \textit{(abstract) boundary condition} for~$\Dirac$ is an $\A$-submodule $B\subseteq \Hcheck_A\brackets{\partial M,E}$ which is closed with respect to the $\Hcheck_A$-norm (\cref{DefBoundaryCondition}).
    \item \label{def:item-elliptic-boundary-condition}
      A boundary condition~$B$ is called \textit{right-elliptic} if $\Cinfty\brackets{\partial M,E} \cap B \subseteq \Hcheck^k_A\brackets{\partial M,E} \cap B$ is dense with respect to the~$\Hcheck^k_A$-norm for every $k\in \N_0$ and there exists for every $k\in \N_0$ a constant~$C$ such that 
      \begin{equation}
        \norm{\phi}_{\Hsp^{k+\slfrac{1}{2}}\brackets{\partial M}} \leq C\, \norm{\phi}_{\Hcheck_A^k\brackets{\partial M}}
      \end{equation}
      for all $\phi \in \Cinfty\brackets{\partial M,E}\cap B$ (\cref{DefEllipticBoundaryCondition}). 
    \item \label{def:item-self-adjoint-boundary-condition}
      Suppose $\Dirac$ is formally self-adjoint (in particular $E=F$). A boundary condition~$B$ is called \textit{complementable and self-adjoint} if
      \begin{equation}
        B=B^\ad\coloneqq \set[\big]{\psi \in \Hcheck_A\brackets{\partial M, E}\big\vert \pairing{\sigma_{\Dirac}\brackets{\tau}\phi}{\psi}=0 \text{ for all } \phi \in B} 
        \quad \text{and} \quad
        \brackets{B_\rho}^\ad=\brackets{B^\ad}_\rho
      \end{equation}
      for every state~$\rho$ of the $\Cstar$-algebra~$\A$. Here $\pairing{\placeholder}{\placeholder}\colon \Hhat_A\brackets{\partial M,E}\times \Hcheck_A\brackets{\partial M,E} \to \A$ is the perfect pairing used in the proof of \cref{preprop:restriction-map} and~$B_\rho$ and $\brackets{B^\ad}_\rho$ are the localized boundary conditions with respect to the state~$\rho$ (\cref{def:complementable-self-adjoint-bc}). 
  \end{enumerate}
\end{predef}
In \cref{thm:DB-self-adjoint-regular} we state that a boundary condition~$B$ gives rise to a closed extension of~$\Dmin$ which is self-adjoint and regular if~$\Dirac$ is formally self-adjoint and the boundary condition is complementable and self-adjoint. In \cref{thm:elliptic-regularity-principle} we state the elliptic estimates for right-elliptic boundary conditions as well as the higher elliptic regularity principle. In \cref{thm:Fredholm} we show that, when~$\Dirac$ is formally self-adjoint, elliptic and invertible at infinity, a right-elliptic complementable self-adjoint boundary condition compatible with the grading and Real structure gives rise to an unbounded Fredholm operator. This is the crucial property for applications in scalar curvature comparison geometry. 
\begin{prethm}[Unbounded operator~$\DB$\,---\,\cref{ThmBoundaryCondition} and \cref{thm:self-adjoint-regular-boundary}] \label{thm:DB-self-adjoint-regular}
  Every boundary condition $B\subseteq \Hcheck_A\brackets{\partial M,E}$ for~$\Dirac$ gives rise to a closed extension
  \begin{equation}
    \Dirac_B\colon \dom\brackets{\Dirac_B}\To{} \Ltwo\brackets{M,F}
  \end{equation}
  with $\dom\brackets{\Dmin}\subseteq \dom\brackets{\Dirac_B}\subseteq \dom\brackets{\Dmax}$, and every closed $\A$-linear extension between~$\Dmin$ and~$\Dmax$ is of this form. If~$\Dirac$ is formally self-adjoint and the boundary condition is complementable and self-adjoint, then~$\Dirac_B$ is self-adjoint and regular as an unbounded operator on the Hilbert $\A$-module $\Ltwo\brackets{M,E}$.  
\end{prethm}
\begin{prethm}[Elliptic regularity\,---\,\cref{ThmEllipticEstimatesEllipticBoundaryCondition} and \cref{ThmBoundaryRegularityEllipticBoundaryCondition}] \label{thm:elliptic-regularity-principle}
  Suppose the differential operator~$\Dirac$ is elliptic and let~$B\subseteq \Hcheck_A\brackets{\partial M,E}$ be a right-elliptic boundary condition for~$\Dirac$. Then there exists for every $k\in \N_0$ and every compact $K\subseteq M$ a constant~$C_{K,k}$ such that
  \begin{equation}
    \norm{u}_{\Hsp^{k+1}}
    \leq C_{K,k}\brackets{\norm{\Dirac u}_{\Hsp^k}+\norm{u}_{\Hsp^k}}
    \tag*{[\textit{elliptic estimate}]}
  \end{equation}
  for all $u\in \Ccinfty\brackets{M,E}$ with $\restrict{u}{\partial M}\in B$ and $\supp\brackets{u}\subseteq K$. Moreover, if $u\in \dom\brackets{\Dirac_B}\cap \Hloc^{k}\brackets{M,E}$ with $\Dirac_B u\in \Hloc^{k}\brackets{M,F}$, then $u\in \Hloc^{k+1}\brackets{M,E}$. 
\end{prethm}
\begin{proof}[Proof (sketch)]
  We first show the elliptic estimates for smooth sections which vanish at the boundary and are supported in a collar of the boundary (\cref{PropEllipticEstimatesZeroatBoundary}). These estimates follow from the interior elliptic estimates by using a mirror map to extend sections across the boundary as in \cite[Lemma~6.37]{Gilbarg1977} (see \cref{PropInteriorEllipticEstimate}, \cref{DefMirrorMap} and \cref{LemPropertiesMirror}). In order to show the elliptic estimates for general right-elliptic boundary conditions, we fix some $k\in \N_0$ and some compact subset $K\subseteq M$. We obtain
  \begin{equation}
    \norm{u}_{\Hsp^{k+1}} \leq \norm{\brackets{1-\chi}u}_{\Hsp^{k+1}}+\norm{\brackets{1-\Emap \Rmap}\chi u}_{\Hsp^{k+1}}+\norm{\Emap \Rmap \chi u}_{\Hsp^{k+1}}
  \end{equation}
  for every smooth section~$u$ satisfying $\restrict{u}{\partial M}\in B$ and $\supp\brackets{u}\subseteq K$. Here $\chi$ is a smooth cutoff function which is identically one close to the boundary and vanishes outside a suitable collar. We estimate the first term by the interior elliptic estimates, the second term by the elliptic estimates for smooth sections vanishing at the boundary, and the last term by the properties of the extension map~$\Emap$ and the restriction map~$\Rmap$ together with the ellipticity of~$B$. Here it is crucial that the extension and restriction maps satisfy the estimates
  \begin{equation}
    \norm{\Dirac \Emap \phi}_{\Hsp^k}+\norm{\Emap \phi}_{\Hsp^k}\leq c \norm{\phi}_{\Hcheck^k_A} \quad \text{and} \quad
    \norm{\Rmap v}_{\Hcheck_A^k} \leq C \brackets{\norm{\Dirac v}_{\Hsp^k}+\norm{v}_{\Hsp^k}}
  \end{equation}
  for all $\phi\in \Cinfty\brackets{\partial M,E}$, all $v\in \Ccinfty\brackets{M,E}$ and suitable constants~$c,C$ (see \cref{PropExtensionMapEstimatesExtension} and \cref{LemRestrictionMapEstimatesExtension}). The elliptic regularity principle follows from the elliptic estimates by a suitable smooth approximation satisfying the boundary condition (\cref{lem:approximation-by-smooth-domDB}).  
\end{proof}
Suppose~$\A$ and~$E$ carry compatible grading and Real structures, and~$\Dirac$ is odd and Real.
\begin{prethm}[Fredholm property and the index\,---\,\cref{thmFredholm}] \label{thm:Fredholm}
  Suppose the differential operator~$\Dirac$ is formally self-adjoint, elliptic, and invertible at infinity, i.e.\ there exist a compact subset $K\subseteq M$ and a constant~$C>0$ such that 
  \begin{equation}
    \Ltwoscalarproduct{\Dirac u}{\Dirac u}\geq C\Ltwoscalarproduct{u}{u}
  \end{equation}
  for all $u\in \Ccinfty\brackets{M,E}$ with $\supp\brackets{u}\cap K=\emptyset$.
  Let~$B$ be a right-elliptic complementable self-adjoint boundary condition which is compatible with the grading and the Real structure of~$E$ and~$\A$. Then the induced unbounded operator
  \begin{equation}
    \Dirac_B\colon \dom\brackets{\Dirac_B}\To{} \Ltwo\brackets{M,E}
  \end{equation}
  is Fredholm, i.e.\ $\Dirac_B\brackets{1+\Dirac_B^2}^{\slfrac{-1}{2}}$ is invertible modulo compact operators. Thus~$\Dirac_B$ has a well-defined index class $\ind\brackets{\Dirac_B}\in \KO_0\brackets{\A}$. 
\end{prethm}
\begin{proof}[Proof (sketch)]
  Since the unbounded operator~$\Dirac_B$ is self-adjoint and regular by \cref{thm:DB-self-adjoint-regular}, it admits a functional calculus for~$\Dirac_B$ 
  \begin{equation}
    \pi_{\Dirac_B}\colon \Cb\brackets{\R} \To{} \Lin_\A\brackets{\Ltwo\brackets{M,E}}.
  \end{equation}
  By the elliptic estimates in \cref{thm:elliptic-regularity-principle} and Rellich's theorem \cite{Mishchenko1980}, we obtain that $gf\brackets{\Dirac_B}$ and $f\brackets{\Dirac_B}g$ are both compact for all $f\in \Cz\brackets{\R}$ and all $g\in \Ccinfty\brackets{M,\R}$ constant along the boundary. This compactness property, together with the invertibility of~$\Dirac$ at infinity, implies that~$\Dirac_B$ is Fredholm.
\end{proof}
We next give a splitting theorem (\cref{thm:splitting_theorem}) in the spirit of \cite[Theorem~23.3]{Booss1993} and \cite[Theorem~8.17]{Baer2012}. Under suitable hypotheses, it relates the index from \cref{thm:Fredholm} to the index of a differential operator on a manifold without boundary. For related gluing formulas in higher index theory, see \cite[Theorems~9.2 and~9.6]{Hilsum2001} and \cite[Theorems~8 and~9]{Leichtnam2003}.
\begin{prethm}[Splitting theorem\,---\,\cref{thm:splitting_theorem}] \label{prethm:splitting_theorem}
  Suppose~$\Dirac$ is formally self-adjoint, elliptic and invertible at infinity. Let
  \begin{itemize}
    \item $W$ be a Riemannian manifold without boundary, and let
    \item 
      $E'\to W$ be a bundle of finitely generated projective graded Real Hilbert $\A$-modules equipped with an odd Real first-order $\A$-linear differential operator~$\Dirac'$.
  \end{itemize}
  Suppose that cutting~$W$ along a closed two-sided hypersurface~$N$ recovers~$M$, $E$ and~$\Dirac$. Let~$B$ be a right-elliptic complementable and self-adjoint boundary condition along~$N$ satisfying the compatibility conditions of \cref{thm:splitting_theorem}. Then $B\oplus\sigma_\Dirac\brackets{\tau}B$ is a right-elliptic complementable and self-adjoint boundary condition, and
  \begin{equation}
    \ind\brackets{\Dirac_{B\oplus\sigma_\Dirac\brackets{\tau}B}}
    =\ind\brackets{\Dirac'}\in\KO_0\brackets{\A}.
  \end{equation}
\end{prethm}
In the finite-rank setting, \textcite[Theorem~8.17]{Baer2012} prove their splitting theorem by comparing the index for the transmission boundary condition with that for an Atiyah--Patodi--Singer boundary condition, and then making the same comparison for general elliptic boundary conditions. In our Hilbert $\Cstar$-module setting, the adapted boundary operator need not have a spectral gap at the required cut, so this Atiyah--Patodi--Singer boundary condition may not be available. The main challenge is to prove the index equality without using an Atiyah--Patodi--Singer boundary condition.\medbreak
\begin{proof}[Proof (sketch)]
The proof has two steps. First, we construct a family of boundary conditions connecting the boundary condition in \cref{prethm:splitting_theorem} to the transmission boundary condition (\cref{lem:transmission-boundary-condition,lem:homotopy_of_boundary_conditions}). For the transmission boundary condition, the index equality follows from the unitary identification of the operators under gluing. Second, we establish homotopy invariance of the index along such families of boundary conditions (\cref{prop:homotopy-invariance}).
\end{proof}
%
%
\begin{preex}[Atiyah--Patodi--Singer boundary conditions\,---\,\cref{subsec:APS-bc}]
  Suppose that~$\Dirac$ is formally self-adjoint and admits an adapted boundary operator~$A$ such that $0\notin\spec\brackets{A}$ and~$A$ anti-commutes with $\sigma_\Dirac\brackets{\tau}$. For formally self-adjoint Dirac-type operators, an adapted boundary operator can be chosen to anti-commute with $\sigma_\Dirac\brackets{\tau}$ (see \cref{ex:Diractyp-operator}). Let $\epsilon>0$ be such that $\brackets{-\epsilon, \epsilon}\cap \spec\brackets{A}=\emptyset$, and $f_\epsilon\in \Cinfty\brackets{\R,[0,1]}$ be some smooth function such that $f_\epsilon \equiv 1$ on $\brackets{-\infty,-\epsilon}$ and $f_\epsilon\equiv 0$ on $\brackets{\epsilon, \infty}$. Then 
  \begin{equation}
    B_{\mathrm{APS}}\coloneqq \overline{f_\epsilon\brackets{A} \Cinfty\brackets{\partial M,E}}^{\norm{\placeholder}_{\Hsp^{\slfrac{1}{2}}}} \subseteq \Hcheck_A\brackets{\partial M,E}
  \end{equation}
  defines a right-elliptic complementable self-adjoint boundary condition for~$\Dirac$. Note that $B_{\mathrm{APS}}$ is independent of~$\epsilon$ and the function~$f_\epsilon$. 
\end{preex}
\begin{preex}[Chiral boundary conditions\,---\,\cref{subsec:local-chiral-bc}]
 Let~$\Dirac$ be formally self-adjoint and let $\chi$ be a smooth self-adjoint $\A$-linear involution of the bundle~$\restrict{E}{\partial M}$ such that 
  \begin{itemize}
    \item $\sigma_\Dirac\brackets{\tau}$ anti-commutes with~$\chi$ and
    \item $\sigma_\Dirac\brackets{\xi}$ commutes with~$\chi$ for all $\xi\in \restrict{T^*M}{\partial M}$ satisfying $\xi\brackets{T}=0$.
  \end{itemize}
  Then $B_\chi \coloneqq \Hsp^{\slfrac{1}{2}}\brackets{\partial M,E_1}$ defines a right-elliptic complementable self-adjoint local boundary condition for~$\Dirac$. Here~$E_1\subseteq \restrict{E}{\partial M}$ denotes the $+1$ eigenbundle of the involution~$\chi$. This boundary condition plays a crucial role in the proof of the band rigidity theorem by Cecchini and Zeidler \cite{Cecchini2024} and the scalar curvature rigidity theorem by Lott \cite{Lott2021}. In the article \cite{Tony2026b}, we combine this boundary condition with the splitting theorem to establish a band rigidity theorem for $\KO$-bands.
\end{preex}
\subsection*{AI Statement}
The results of this article were developed by the author between 2024 and the completion of this manuscript, and a substantial portion of the work first appeared in the author's PhD thesis~\cite{TonyDissertation}. The manuscript was written by the author with assistance from publicly available LLMs for typesetting and grammatical corrections. During the final preparation of the manuscript, LLMs were also used to review the mathematical arguments, and some of the suggested simplifications were incorporated into the proofs.
\subsection*{Acknowledgements}
  Funded by the European Union (ERC Starting Grant 101116001 – COMSCAL)\footnote{
    Views and opinions expressed are however those of the author(s) only and do not necessarily reflect those of the European Union or the European Research Council. Neither the European Union nor the granting authority can be held responsible for them.
    %
    %
    }
  and by the Deutsche Forschungsgemeinschaft (DFG, German Research Foundation) – Project-ID 427320536 – SFB 1442, as well as under Germany’s Excellence Strategy EXC 2044 390685587, Mathematics M\"unster: Dynamics–Geometry–Structure.
%

%

\section{Preliminaries} \label{sec:preliminaries}
In this section we give some preliminaries and fix our notation. In \cref{subsec:functional-analytic-preliminaries} we give functional analytic definitions and summarize properties concerning (self-adjoint and regular) unbounded operators on Hilbert $\Cstar$-modules, their functional calculus and the Fredholm property. For references and further background material, see \cite{Murphy1990, Lance1995,Kaad2011, Roe2017}. In \cref{subsec:differential-operators-preliminaries} we define bundles of Hilbert $\Cstar$-modules, their (fractional) Sobolev spaces and state in \cref{PropSobolevEmbeddingRellich} the Sobolev embedding theorem and Rellich's theorem for such bundles. We give a definition of first-order differential operators acting on smooth sections of bundles of Hilbert $\Cstar$-modules, and define the minimal and maximal extensions (\cref{DefMaximalExtension}) of such differential operators. Moreover, we prove an approximation result for the maximal domain using local Friedrichs mollifiers (\cref{prop:smooth-compact-dense-in-domDmax} and \cref{LemFriedrichsMollifier}). So far all definitions and statements hold for manifolds with or without boundary. In \cref{SubSec:AnalysisOnManifoldsWithoutBoundary-preliminaries} we study first-order differential operators on bundles of Hilbert $\Cstar$-modules where the underlying manifold has no boundary. We summarize the elliptic regularity principle (\cref{ThmInteriorEllipticRegularity}) and the self-adjointness of the $\Ltwo$-closure of such differential operators (\cref{ThmSelfAdRegularNoBoundary}). For the main references, see \cite{Mishchenko1980, Ebert2016, Schick2005, Troitsky2001}.
\subsection{Functional calculus for unbounded operators and Hilbert space localizations}
\label{subsec:functional-analytic-preliminaries}
Let~$\A$ be a unital \textit{$\Cstar$-algebra}. This is a unital Banach $*$-algebra~$\A$ over the complex numbers~$\C$ where the involution~$*$ is related to the norm on~$\A$ via
\begin{equation}
  \Anorm{x x^*}=\Anorm{x}^2 \quad \text{for all } x\in \A. \tag*{[$\Cstar$-identity]}
\end{equation}
We make the following elementary definitions:
\begin{itemize}
  \item 
    A self-adjoint element $a\in \A$ is called \textit{non-negative} if there exists an element $h\in \A$ such that $a=h^*h$. 
  \item A \textit{grading} on~$\A$ is a $\C$-linear $*$-automorphism~$\alpha$ on~$\A$ satisfying $\alpha^2=1$.
  \item A \textit{Real structure} on~$\A$ is a conjugate-linear $*$-automorphism~$\kappa$ on~$\A$ satisfying $\kappa^2=1$.
\end{itemize}
\noindent If~$\A$ is equipped with a grading and a Real structure, they have to be compatible with each other, i.e.\ $\kappa \alpha=\alpha \kappa$. \medbreak
\subsubsection{Hilbert $\Cstar$-modules and bounded operators}
A \textit{pre-Hilbert $\A$-module}~$E$ is a right $\A$-module equipped with a map $\scalarproduct{\placeholder}{\placeholder}_E\colon E\times E\to\A$ which is $\A$-linear in the second variable and satisfies 
\begin{equation}
\scalarproduct{u}{v}_E=\scalarproduct{v}{u}_E^*, \quad
\scalarproduct{u}{u}_E\geq0, \quad
\text{and} \quad 
\scalarproduct{u}{u}_E=0 \, \Leftrightarrow \, u=0,
\end{equation} 
for all $u,v\in E$. On a pre-Hilbert $\A$-module~$E$ we use the notation
\begin{equation}
  \abs{\placeholder}_E^2\coloneqq \scalarproduct{\placeholder}{\placeholder}_E\in \A
  \quad \text{and} \quad
  \norm{\placeholder}_E^2\coloneqq \Anorm{\scalarproduct{\placeholder}{\placeholder}_E} \in \R,
\end{equation}
where $\norm{\placeholder}$ is an $\R$-valued norm on~$E$. A pre-Hilbert $\A$-module which is complete with respect to this norm is called a \textit{Hilbert $\A$-module}. We call a Hilbert $\A$-module \textit{finitely generated and projective} if it is isomorphic as a Hilbert $\A$-module to an orthogonal direct summand of~$\A^\ell$ for some $\ell\in\N$. Moreover, a \textit{grading} and a \textit{Real structure} on~$E$ are defined similarly to those for $\Cstar$-algebras via suitable involutions. If these structures exist on~$E$ and the underlying $\Cstar$-algebra~$\A$, then they have to be compatible with each other. \medbreak
Let~$E$ and~$F$ be two Hilbert $\A$-modules. An $\A$-linear map between~$E$ and~$F$ is called an \textit{operator}. We call an operator $T\colon E\to F$ \textit{bounded} if there exists a constant~$C$ such that $\norm{Tx}\leq C \norm{x}$ for all $x\in E$. 
\begin{lem} \label{lem:norm-and-inner-product-estimates} 
  Let~$E$ and~$F$ be Hilbert $\A$-modules, let~$E_0\subseteq E$ be an $\A$-submodule, and let~$T\colon E_0\to F$ be an $\A$-linear map. Then the following conditions are equivalent. 
    \begin{enumerate} 
      \item \label{item:norm-and-inner-product-estimates-real} 
        There exists a constant~$C_1\geq0$ such that $\norm{Tx}_F\leq C_1\,\norm{x}_E$ for all~$x\in E_0$.
      \item \label{item:norm-and-inner-product-estimates-A} 
        There exists a constant~$C_2\geq0$ such that $\abs{Tx}_F^2\leq C_2\,\abs{x}_E^2$ for all~$x\in E_0$. 
    \end{enumerate} 
    Moreover, if either condition holds and~$E_0$ is dense in~$E$, then~$T$ extends uniquely to a bounded $\A$-linear map from~$E$ to~$F$. 
\end{lem} 
\begin{proof} 
  The assertion about the unique extension follows from density and completeness of~$F$. The implication~$(\ref{item:norm-and-inner-product-estimates-A})\Rightarrow(\ref{item:norm-and-inner-product-estimates-real})$ follows by taking the norm in the $\Cstar$-algebra~$\A$ and using the $\Cstar$-identity. It remains to prove the implication~$(\ref{item:norm-and-inner-product-estimates-real})\Rightarrow(\ref{item:norm-and-inner-product-estimates-A})$. Fix $x\in E_0$ and $\epsilon>0$. We define
  \begin{equation}
    a_\epsilon\coloneqq \brackets{\scalarproduct{x}{x}_E+\epsilon}^{-\slfrac{1}{2}} \quad \text{and} \quad y\coloneqq x\, a_\epsilon \in E_0,
  \end{equation}
  and obtain with $\scalarproduct{y}{y}\leq 1$
  \begin{equation}
    \abs{Tx}_F^2
    = a_\epsilon^{-1} \, \abs{Ty}^2_F \, a_\epsilon^{-1} 
    \leq a_\epsilon^{-1} \, \norm{Ty}^2_F \, a_\epsilon^{-1} 
    \leq C_1^2 a_\epsilon^{-1} \, \norm{y}^2_E \, a_\epsilon^{-1} 
    \leq C_1^2 \, \brackets{\abs{x}^2_E+\epsilon}. 
  \end{equation}
  The estimate in (\ref{item:norm-and-inner-product-estimates-A}) follows in the limit $\epsilon \to 0$. 
\end{proof}
\begin{nota}
  We denote by
  \begin{itemize}
    \item $\Lin_\A\brackets{E,F}$ the Banach space of adjointable $\A$-linear operators from $E$ to $F$ equipped with the operator norm,
    \item $\Lin_{\A}\brackets{E}$ the $\Cstar$-algebra of adjointable operators from~$E$ to~$E$,
    \item $\Kom_{\A}\brackets{E}\subseteq \Lin_{\A}\brackets{E}$ the ideal of compact operators from~$E$ to~$E$,
    \item $\Reg_{\A}\brackets{E}$ the set of all regular operators from~$E$ to~$E$,
    \item $\Ct\brackets{\R}$ the $*$-algebra of continuous complex-valued functions on~$\R$ equipped with the even-odd grading and its natural Real structure,
    \item $\Cb\brackets{\R}\subset \Ct\brackets{\R}$ the graded Real $\Cstar$-algebra of bounded functions on~$\R$, and 
    \item $\Cz\brackets{\R}\subset \Cb\brackets{\R}$ the graded Real $\Cstar$-algebra of functions on~$\R$ vanishing at infinity.
  \end{itemize}
\end{nota}
\subsubsection{Unbounded operators and their functional calculus} \label{SubSubSecUnboundedOpFuncCalc}
Let~$E$ and~$F$ be Hilbert $\A$-modules. An \textit{unbounded operator} between $E$ and~$F$ is an $\A$-linear map $T\colon \dom\brackets{T}\to F$ which is defined on some $\A$-submodule $\dom\brackets{T}\subseteq E$. If $\dom\brackets{T}\subseteq E$ is dense, we call~$T$ \textit{densely defined}. The $\A$-valued inner product $\scalarproduct{x}{y}_T\coloneqq \scalarproduct{x}{y}_E+\scalarproduct{Tx}{Ty}_F$, for $x,y\in \dom\brackets{T}$, defines the structure of a pre-Hilbert $\A$-module on the domain of~$T$. The induced $\R$-valued norm is called the \textit{graph norm} of~$T$. Sums and products of densely defined unbounded operators are defined as for unbounded operators on Hilbert spaces. However, the resulting operator need not be densely defined \cite[Chapter 9]{Lance1995}. We make the following elementary definitions: \medbreak 
\begin{defi} \label{DefAdjoint}
  Let~$T\colon \dom\brackets{T}\to F$ be a densely defined unbounded operator. The \textit{adjoint} of~$T$ is the unbounded operator
  \begin{equation}
    T^{\ad}\colon \dom\brackets{T^{\ad}}\coloneqq \set{y\in F \given \exists z\in E: \scalarproduct{Tx}{y}_F=\scalarproduct{x}{z}_E \;\forall x\in \dom\brackets{T}} \To{} E, 
  \end{equation}
  defined via $T^{\ad}y\coloneqq z$. Moreover, we call the operator~$T$   
  \begin{itemize}
    \item 
      \textit{closed} if $\dom\brackets{T}$ is complete with respect to the graph norm of~$T$.
    \item 
      \textit{closable} if there exists a closed operator $\tilde{T}\colon \dom\brackets{\tilde{T}}\to F$ which extends~$T$.
    \item 
      \textit{regular} if~$T$ is closed, $T^{\ad}$ is densely defined, and $1+T^{\ad}T$ has dense range in~$E$. 
    \item 
      \textit{self-adjoint} if $E=F$ and~$T$ is equal to its adjoint $T^{\ad}$. 
    \item 
      \textit{symmetric} if $E=F$ and $\scalarproduct{Tx}{y}_E=\scalarproduct{x}{Ty}_E$ for all $x,y\in \dom\brackets{T}$. 
  \end{itemize} 
  Moreover, if~$E=F$, we define the \textit{spectrum} of~$T$, denoted by $\spec\brackets{T}$, as the set of all $\lambda\in\C$ such that $T-\lambda\mathrm{id}_E\colon\dom\brackets{T}\to E$ is not invertible.
\end{defi}
The next lemma summarizes some basic properties \cite[see][Lemma~2.1, Lemma~2.2, and Proposition~4.1]{Kaad2011}.
\begin{lem} \label{LemBasicPropertiesRegular}
  Let~$T\colon \dom\brackets{T}\to F$ with $\dom\brackets{T}\subseteq E$ be a densely defined unbounded operator. Then the following statements hold: 
  \begin{enumerate}
    \item \label{LemBasicPropertiesRegular1}
      If the adjoint of~$T$ is densely defined, then $T$ is closable and $T^{\ad}=\brackets{\overline{T}}^{\ad}$. 
    \item \label{LemBasicPropertiesRegular2}
      If~$T$ is regular, its adjoint is regular and $T=\brackets{T^{\ad}}^{\ad}$. 
    \item \label{LemBasicPropertiesRegular3}
        If~$T$ is self-adjoint and regular, then the spectrum of~$T$ is a closed subset of~$\R$. 
  \end{enumerate}
\end{lem}
In the following proposition we state the existence of the continuous functional calculus for self-adjoint regular operators on a Hilbert $\A$-module together with its most important properties. See \cite[Theorem~10.9]{Lance1995}, \cite[Theorem~1.19]{Ebert2016} and \cite[Theorem~3.1]{Hanke2015}.
\begin{prop}[Continuous functional calculus] \label{PropFunctionalCalculus}
  Let~$T$ be a (possibly unbounded) self-adjoint regular operator on the Hilbert $\A$-module~$E$. Then there exists a map
  \begin{equation}
    \pi_T\colon \Ct\brackets{\R} \To{} \Reg_{\A}\brackets{E},\quad f \Mapsto \pi_T\brackets{f}=f\brackets{T}
  \end{equation}
  with the following properties.
  \begin{enumerate}
    \item \label{PropFunctionalCalculus1}
      $\pi_T\brackets{1}=\id_{E}$ and $\pi_T\brackets{\id}=T$.
    \item \label{PropFunctionalCalculus2}
      $f^*\brackets{T}=f\brackets{T}^{\ad}$ for all $f\in \Ct\brackets{\R}$. 
    \item \label{PropFunctionalCalculus3}
      $\brackets{f+g}\brackets{T}=\overline{f\brackets{T}+g\brackets{T}}$ and 
      $\brackets{f\cdot g}\brackets{T}=\overline{f\brackets{T}\comp g\brackets{T}}=\overline{g\brackets{T}\comp f\brackets{T}}$ 
      for all $f,g\in \Ct\brackets{\R}$.
    \item \label{PropFunctionalCalculus4}
      If $f,g\in \Ct\brackets{\R}$ with $\abs{f}\leq \abs{g}$, then $\dom\brackets{g\brackets{T}}\subseteq \dom\brackets{f\brackets{T}}$.
    \item \label{PropFunctionalCalculus5}
      Let $\brackets{f_j}$ be a sequence in $\Ct\brackets{\R}$ and $F,f\in \Ct\brackets{\R}$. Suppose $f_j$ converges to $f$ uniformly on compact subsets of~$\R$ and $\abs{f_j}\leq \abs{F}$ for all $j\in\N$. Then $f_j\brackets{T}u \to f\brackets{T}u$ for each $u\in \dom\brackets{F\brackets{T}}$. 
    \item \label{PropFunctionalCalculus6}
      $\pi_T$ restricts to a $\Cstar$-algebra homomorphism $\Cb\brackets{\R}\to \Lin_{\A}\brackets{E}$.
    \item \label{PropFunctionalCalculus7}
      $\opnorm{f\brackets{T}}=\sup_{t\in \spec\brackets{T}}\abs{f\brackets{t}}$ for all $f\in \Cb\brackets{\R}$. 
    \item \label{PropFunctionalCalculus8}
      If $f\in \Cb\brackets{\R}$ such that $g\brackets{t}=tf\brackets{t}\in \Cb\brackets{\R}$, then
      \begin{equation}
        \image\brackets{f\brackets{T}}\subseteq \dom\brackets{T}, \quad Tf\brackets{T}=g\brackets{T} \quad \text{and} \quad f\brackets{T}T=\restrict{g\brackets{T}}{\dom\brackets{T}}.
      \end{equation}
    \item \label{PropFunctionalCalculus10}
      If the $\Cstar$-algebra~$\A$ and the Hilbert $\A$-module~$E$ are equipped with a grading and a Real structure, and the operator~$T$ is odd and Real, then the map~$\pi_T$ respects these structures. Here $\Reg_{\A}\brackets{E}$ inherits the grading and the Real structure from~$E$. 
  \end{enumerate}
\end{prop}
\begin{defi}[Fredholm] \label{DefFrehdom}
  An unbounded self-adjoint regular operator~$T$ on a Hilbert $\A$-module~$E$ is called \textit{Fredholm} if the adjointable operator $T\brackets{1+T^2}^{\slfrac{-1}{2}}$ (defined via the functional calculus in \cref{PropFunctionalCalculus}) is invertible modulo compact operators. This means there exists a $G\in \Lin_{\A}\brackets{E}$ such that
  \begin{equation}
    G\comp \brackets{T\brackets{1+T^2}^{\slfrac{-1}{2}}}-\id_E, \brackets{T\brackets{1+T^2}^{\slfrac{-1}{2}}}\comp G-\id_E\in \Kom_{\A}\brackets{E}.
  \end{equation}
\end{defi}
\begin{const}[Fredholm index] \label{con:fredholm-index}
  Suppose the $\Cstar$-algebra~$\A$ and the Hilbert $\A$-module~$E$ are equipped with a grading and a Real structure, and~$E$ is countably generated. Let~$T$ be an unbounded odd Real Fredholm operator on~$E$. These data define a class in the Fredholm picture of the Real K-theory group $\KO_0\brackets{\A}$ of the Real $\Cstar$-algebra~$\A$ \cite[see][Lectures~12 and~24]{Roe2017}. Elements of $\KO_0\brackets{\A}$ are homotopy classes of Fredholm pairs~$\brackets{F,E}$ consisting of a countably generated graded Real Hilbert $\A$-module~$E$ and an odd Real operator~$F\in \Lin_{\A}\brackets{E}$ with $F-F^*,\;F^2-1\in \Kom_{\A}\brackets{E}$.\medbreak
  By \cite[Lemma 2.19]{Ebert2016}, the unbounded operator~$T$ is Fredholm if and only if the adjointable operator $T\brackets{1+T^2}^{\slfrac{-1}{2}}$ has an \textit{essential spectral gap}. This means there exists an $\epsilon>0$ such that 
  \begin{equation}
    f\brackets{T\brackets{1+T^2}^{\slfrac{-1}{2}}}\in \Kom_{\A}\brackets{E}
  \end{equation}
  for all $f\in \Ct\brackets{\R}$ supported in $\brackets{-\epsilon, \epsilon}$. For such an $\epsilon>0$ and a continuous odd function $g\colon \R\to \sqbrackets{-1,1}$ with $g\brackets{t}=\sgn(t)$ for $t\in \R\setminus\brackets{-\epsilon,\epsilon}$, we obtain a class
  \begin{equation}
    \ind\brackets{T}\coloneqq \sqbrackets{g\brackets{T\brackets{1+T^2}^{\slfrac{-1}{2}}},E}\in \KO_0\brackets{\A}
  \end{equation}
  in the zeroth Real K-theory group of the $\Cstar$-algebra~$\A$. This class is independent of the choice of~$\epsilon$ and~$g$ and is called the \textit{(Fredholm) index} of the Fredholm operator~$T$.  
\end{const}
We have the following useful lemma for a family of odd Real Fredholm operators. 
\begin{lem} \label{lem:abstract-homotopy-invariance}
  Let~$\A$ and~$E$ be as in \cref{con:fredholm-index}, and let~$\set{T_s}_{s\in \sqbrackets{0,1}}$ be a family of odd Real Fredholm operators on~$E$. For every $s\in \sqbrackets{0,1}$, we equip $\dom\brackets{T_s}$ with the graph norm of~$T_s$, and denote by $\mathfrak{B}_{\A}\brackets{\dom\brackets{T_0},E}$ the Banach space of bounded $\A$-linear maps from $\dom\brackets{T_0}$ to~$E$ equipped with the operator norm. Suppose there exists a family of bounded $\A$-linear isomorphisms $K_s\colon \dom\brackets{T_0}\to \dom\brackets{T_s}$, $s\in \sqbrackets{0,1}$, such that 
  \begin{equation}
    \begin{split}
      \sqbrackets{0,1}\To{} \mathfrak{B}_{\A}\brackets{\dom\brackets{T_0},E}, \, s\mapsto K_s \quad \text{and} \quad
      \sqbrackets{0,1}\To{} \mathfrak{B}_{\A}\brackets{\dom\brackets{T_0},E}, \, s\mapsto T_s K_s
    \end{split}
  \end{equation}
  are continuous. Then $\ind\brackets{T_0}=\ind\brackets{T_1}\in \KO_0\brackets{\A}$.
\end{lem}
\begin{proof}
  By assumption, the maps
  \begin{equation}
    \sqbrackets{0,1} \To{} \Lin_\A\brackets{E}, \quad s\Mapsto \brackets{T_s\pm i}^{-1}=K_s\brackets[\big]{\brackets{T_s\pm i}K_s}^{-1}
  \end{equation}
  are continuous, hence
  \begin{equation} \label{eq:continous_for_all_f_vanishing_at_infty}
    \sqbrackets{0,1} \To{} \Lin_\A\brackets{E}, \quad s\Mapsto f\brackets{T_s}
  \end{equation}
  is continuous for every function $f\in \Cz\brackets{\R}$. Here we used that the functions $\brackets{x\pm i}^{-1}$ generate a norm-dense $\star$-subalgebra of~$\Cz\brackets{\R}$. \medbreak
  Fix some $t\in \sqbrackets{0,1}$, fix some $\epsilon_t\in \brackets{0,1}$ such that $\brackets{-\epsilon_t,\epsilon_t}$ is an essential spectral gap for $T_t\brackets{1+T_t^2}^{-1/2}$, and let~$\phi$ be a continuous function compactly supported in $\brackets{-\epsilon_t,\epsilon_t}$ and equal to~$1$ on $\sqbrackets{-\frac{\epsilon_t}{2},\frac{\epsilon_t}{2}}$. Since $\phi\brackets{x\brackets{1+x^2}^{-1/2}}\in \Cz\brackets{\R}$, the map $s\mapsto \phi\brackets{T_s\brackets{1+T_s^2}^{-1/2}}$ is continuous, and we obtain that 
  \begin{equation}
    G\brackets{s}\coloneqq 1-\phi\brackets[\big]{T_s\brackets{1+T_s^2}^{-1/2}}+\phi\brackets[\big]{T_t\brackets{1+T_t^2}^{-1/2}}
  \end{equation}
  is invertible in a neighborhood~$U\subseteq \sqbrackets{0,1}$ of~$t$. It follows that 
  \begin{equation}
    f\brackets{T_s\brackets{1+T_s^2}^{-1/2}}=G\brackets{s}^{-1}\underbrace{\phi\brackets[\big]{T_t\brackets{1+T_t^2}^{-1/2}}}_{\text{compact operator}}f\brackets[\big]{T_s\brackets{1+T_s^2}^{-1/2}}
  \end{equation}
  is a compact operator for all functions $f\in \Ct\brackets{\R}$ supported in~$\brackets{-\frac{\epsilon_t}{2},\frac{\epsilon_t}{2}}$ and for all $s\in U$. Since $\sqbrackets{0,1}$ is compact, the family $T_s\brackets{1+T_s^2}^{-1/2}$ admits a common essential spectral gap $\brackets{-\epsilon,\epsilon}$.\medbreak
  We fix a continuous odd function $g\colon \R\to \sqbrackets{-1,1}$ such that $g\brackets{t}=\sgn\brackets{t}$ for $\abs{t}\geq \slfrac{\epsilon}{2}$, and define for $s\in \sqbrackets{0,1}$
  \begin{equation}
    H_s\coloneqq g\brackets{T_s\brackets{1+T_s^2}^{-1/2}}\in \Lin_\A\brackets{E}.
  \end{equation}
  For every $s\in \sqbrackets{0,1}$, the operator $H_s$ is odd, Real and self-adjoint, and by the choice of~$\epsilon$ and~$g$, $H_s^2-1\in \Kom_\A\brackets{E}$, hence $\brackets{H_s,E}$ defines a Fredholm pair. It remains to show that the maps 
  \begin{equation} \label{eq:have_to_show_that_continuous}
    \sqbrackets{0,1}\To{} E, \quad s\Mapsto H_s u
    \quad \text{and} \quad
    \sqbrackets{0,1}\To{} \Lin_\A\brackets{E}, s\Mapsto H_s^2-1
  \end{equation}
  are continuous for every $u\in E$, because then the family $\sqbrackets{H_s,E}$ would define a homotopy of Fredholm pairs, hence
  \begin{equation}
    \ind\brackets{T_0}=\sqbrackets{\brackets{H_0,E}}=\sqbrackets{\brackets{H_1,E}}=\ind\brackets{T_1}.
  \end{equation} \medbreak
  We define the continuous functions
  \begin{equation}
    h\brackets{x}\coloneqq g\brackets{x\brackets{1+x^2}^{-1/2}}, \quad \text{and} \quad
    r\brackets{x}\coloneqq \brackets{x+i}^{-1}
  \end{equation}
  for $x\in \R$, and obtain
  \begin{equation}
    \norm{\brackets{H_s-H_t}r\brackets{T_t}v}_E
    \leq \norm{h\brackets{T_s}\brackets{r\brackets{T_t}-r\brackets{T_s}}v}_E
    +\norm{\brackets{\brackets{hr}\brackets{T_s}-\brackets{hr}\brackets{T_t}}v}_E 
    \To{s\to t} 0
  \end{equation}
  for every $v\in E$. Here we used that $r,hr\in \Cz\brackets{\R}$ and that the map in \cref{eq:continous_for_all_f_vanishing_at_infty} is continuous for those functions. Since $r\brackets{T_t}\brackets{E}=\dom\brackets{T_t}$ is dense in~$E$ and $\opnorm{H_s}\leq1$ uniformly in~$s$, we obtain $\norm{\brackets{H_s-H_t}u}_E\to0$ as $s\to t$ for every $u\in E$. Thus the first map in \cref{eq:have_to_show_that_continuous} is continuous. The continuity of the second map in \cref{eq:have_to_show_that_continuous} follows from \cref{eq:continous_for_all_f_vanishing_at_infty}, applied to the function $f(x)=h\brackets{x}^2-1$, which is compactly supported and therefore vanishes at infinity.
\end{proof}
\subsubsection{Localization of Hilbert $\Cstar$-modules} \label{SubSubSecLocalizationHilbertModules}
Let~$E$ be a Hilbert $\A$-module with inner product $\scalarproduct{\placeholder}{\placeholder}$ and~$\rho$ a \textit{state} of the $\Cstar$-algebra~$\A$, i.e.\ a normalized positive linear functional $\A \to \C$. The \textit{Gelfand--Naimark--Segal (GNS) representation} associated to~$\rho$ \cite[Section 3.4]{Murphy1990} is defined via
\begin{equation}
  \pi_\rho\colon \A \To{} \Lin\brackets{H_\rho}, \quad \pi_\rho\brackets{a}\brackets{b+N_\rho}\coloneqq ab+N_\rho.
\end{equation}
Here~$N_\rho\coloneqq \set{a\in \A\given \rho\brackets{a^*a}=0}$ and $H_\rho$ is the Hilbert space completion of~$\A/N_\rho$ with respect to the inner product induced by the following positive semidefinite form after quotienting by its null space
$
  \scalarproduct{a+N_\rho}{b+N_\rho}_\rho \coloneqq \rho\brackets{a^*b}
$ for $a,b\in \A$.
The unit vector $x_\rho\coloneqq 1+N_\rho \in H_\rho$ is \textit{cyclic}, i.e.\ the map $\A\to H_\rho$, $a \mapsto{\pi_\rho\brackets{a}x_\rho}$, has dense image, and
\begin{equation} \label{EqPropertiesCyclicVector}
  \rho\brackets{a}=\scalarproduct{x_\rho}{a+N_\rho}_\rho \quad \text{and} \quad \pi_\rho\brackets{a}x_\rho=a+N_\rho
\end{equation}
for all $a\in \A$ \cite[Theorem~5.1.1]{Murphy1990}. 
Moreover, we have the following constructions.
\begin{const} \label{ConstLocalizationAnalytic}
  \begin{enumerate}
  \item \label{ConstLocalizationAnalytic-Localization}
    The \textit{localization} of~$E$ with respect to the state~$\rho$ is the interior tensor product
    $
      E^\rho\coloneqq E\otimes_\A H_\rho
    $
    with respect to the GNS representation of~$\rho$ \cite[Chapter 4]{Lance1995}. This is the completion of the algebraic tensor product $E\odot_\A H_\rho$ with respect to the inner product
    \begin{equation} \label{EqIotaPropertyScalarproductState}
      \scalarproduct{e\otimes x}{f\otimes y}_\rho\coloneqq \scalarproduct{x}{\pi_\rho\brackets{\scalarproduct{e}{f}}y}_\rho\in \C.
    \end{equation}
  \item \label{ConstLocalizationAnalytic-Iota}
    There exists a natural map $\iota\colon E\to E^\rho$ defined via $\iota\brackets{e}\coloneqq e\otimes x_\rho$ with dense image because~$x_\rho$ is cyclic. By \cref{EqPropertiesCyclicVector}, this map also satisfies
    \begin{equation}
      \scalarproduct{\iota\brackets{e}}{\iota\brackets{e}}_\rho=\rho\brackets{\scalarproduct{e}{e}} \quad \text{for all } e\in E.
    \end{equation}
  \item \label{ConstLocalizationAnalytic-InducedTBounded}
    For~$T\in \Lin_\A\brackets{E}$ the induced map $T^\rho\coloneqq T\otimes 1\colon E\otimes_\A H_\rho \to E\otimes_\A H_\rho$ is bounded \cite[p.~42]{Lance1995}, and therefore yields a representation of $\Cstar$-algebras $\widetilde{\pi}_\rho\colon \Lin_\A\brackets{E}\to \Lin\brackets{E^\rho}$.
  \item \label{ConstLocalizationAnalytic-InducedTUnbounded}
    Let $T\colon \dom\brackets{T}\to E$ be a densely defined unbounded operator on~$E$ such that its adjoint is densely defined. Then the \textit{localization} of~$T$ with respect to~$\rho$ \cite[Section 2.4]{Kaad2011} is the closed densely defined unbounded operator~$T^\rho$ on~$E^\rho$ defined as the closure of the unbounded operator
    \begin{equation}
      T^\rho_0\coloneqq T\odot_\A 1\colon \dom\brackets{T}\odot_\A H_\rho \To{} E\odot_\A H_\rho \subseteq E\otimes_\A H_\rho=E^\rho.
    \end{equation}
  \end{enumerate}
\end{const}
We conclude this subsection with a localization criterion due to \textcite{Kaad2011}:
\begin{thm}[{\cite[Theorem 1.1]{Kaad2011}}] \label{ThmCriterionSelfAdjointAnalytic}
  A closed symmetric densely defined unbounded operator~$T$ on a Hilbert $\A$-module~$E$ is self-adjoint and regular if and only if the localization~$T^\rho$ is self-adjoint for any state~$\rho$ of the $\Cstar$-algebra~$\A$. 
\end{thm}
\subsection{Hilbert \texorpdfstring{$\Cstar$}{C*}-module bundles, Sobolev spaces and differential operators}
\label{subsec:differential-operators-preliminaries}
%
Throughout this subsection, let~$M$ be a Riemannian manifold of dimension~$n$ with or without boundary~$\partial M$, and $\A$ a unital $\Cstar$-algebra. 
\subsubsection{Bundles of Hilbert $\A$-modules} \label{SubSubSecHilbertModulBundles}
A \textit{bundle of (finitely generated projective graded Real) Hilbert $\A$-modules} is a smooth fiber bundle $E\to M$ with typical fiber a (finitely generated projective graded Real) Hilbert $\A$-module~$P$ and structure group the group of (graded Real) unitary automorphisms of~$P$ (see \cite{Schick2005,Ebert2016,Mishchenko1980}). Note that a bundle of Hilbert $\A$-modules is equipped with a global smooth $\A$-valued inner product $\scalarproduct{\placeholder}{\placeholder}$. If $\A=\C$, we call a bundle of Hilbert $\C$-modules a \textit{bundle of Hilbert spaces}. Moreover, we denote by $E_p$ the fiber over the point $p\in M$ and by
\begin{itemize} 
  \item $\Cinfty\brackets{M,E}$ the space of smooth sections of~$E$,
  \item $\Ccinfty\brackets{M,E}$ the space of compactly supported smooth sections of~$E$,
  \item 
    $\Czinfty\brackets{M,E}$ the space of compactly supported smooth sections of~$E$ vanishing at~$\partial M$, and
  \item $\Cccinfty\brackets{M,E}$ the space of smooth sections of~$E$ with compact support in the interior of~$M$. 
\end{itemize}
Smooth means smooth up to the boundary. A \textit{metric connection} on a bundle of Hilbert $\A$-modules~$E$ is an $\A$-linear map
\begin{equation}
  \nabla\colon \Cinfty\brackets{M,E}\to \Cinfty\brackets{M,T^*M\otimes E}
\end{equation}
satisfying
\begin{equation}
  \nabla_X\brackets{uf}=\brackets{\nabla_Xu}f+u\nabla_Xf \quad \text{and} \quad \nabla_X \scalarproduct{u}{v}=\scalarproduct{\nabla_X u}{v}+\scalarproduct{u}{\nabla_X v}
\end{equation} 
for all $u,v\in\Cinfty\brackets{M,E}$, all $f\in\Cinfty\brackets{M,\A}$ and all vector fields~$X$ on~$M$.\medbreak
\subsubsection{Sobolev spaces} \label{SubSubSecSobolevSpaces}
Let~$P$ be a Hilbert $\A$-module with $\A$-valued inner product $\scalarproduct{\placeholder}{\placeholder}$ and fix some $s\in \R$. We define an $\A$-valued inner product 
\begin{equation}
  \scalarproduct{u}{v}_s\coloneqq \int_{\R^n} \brackets[\big]{1+\norm{x}^2}^s \scalarproduct{\hat{u}\brackets{x}}{\hat{v}\brackets{x}} \intmathd x 
\end{equation}
for $u,v\in \Ccinfty\brackets{\R^n,\R^n\times P}$. Here
\begin{equation}
  \hat{u}\brackets{x}\coloneqq \brackets{2\pi}^{\slfrac{-n}{2}}\int_{\R^n}e^{-i\scalarproduct{x}{y}_{\mathrm{eu}}}\,u\brackets{y}\intmathd y \quad \text{and} \quad 
  \hat{v}\brackets{x}\coloneqq \brackets{2\pi}^{\slfrac{-n}{2}}\int_{\R^n}e^{-i\scalarproduct{x}{y}_{\mathrm{eu}}}\,v\brackets{y}\intmathd y
\end{equation}
are the Fourier transforms of the smooth sections~$u$ and~$v$, respectively \cite[\S~3]{Mishchenko1980}. The \textit{fractional Sobolev space}~$\Hsp^s\brackets{\R^n,\R^n\times P}$ is the completion of the pre-Hilbert $\A$-module $\Ccinfty\brackets{\R^n,\R^n \times P}$ equipped with the inner product $\scalarproduct{\placeholder}{\placeholder}_s$. \medbreak
Let~$E\to M$ be a bundle of Hilbert $\A$-modules with typical fiber~$P$ and equipped with a metric $\A$-linear connection~$\nabla$. If the manifold~$M$ is closed we obtain the \textit{fractional Sobolev space} $\Hsp^s\brackets{M,E}$ for $s\in\R$ by a partition of unity argument and the previous construction for trivial bundles over~$\R^n$ \cite[see][]{Mishchenko1980}. In general, we define the following \textit{Sobolev spaces}. Denote by $\scalarproduct{\placeholder}{\placeholder}_p$ the $\A$-valued inner product on the fiber over a point $p\in M$, and define $\A$-valued inner products for all $k\in \N_0$ and $u,v\in \Ccinfty\brackets{M,E}$ via 
\begin{equation} \label{EqDefScalarproductsLAndH}
\Ltwoscalarproduct{u}{v}\coloneqq \int_M \scalarproduct{u}{v}_p \intmathd p \quad \text{and} \quad
\scalarproduct{u}{v}_{\Hsp^k}\coloneqq \sum_{j=0}^{k} \Ltwoscalarproduct{\nabla^ju}{\nabla^jv}.
\end{equation}
Here we consider $\nabla^j$ as a map from $\Cinfty\brackets{M,E}$ to $\Cinfty\brackets[\big]{M,\brackets{T^*M}^j\otimes E}$ and equip $\brackets{T^*M}^j\otimes E$ with the induced structure of a bundle of Hilbert $\A$-modules together with its induced $\A$-linear connection. We denote the squared $\A$-valued norm by $\abs{\placeholder}_{\Hsp^k}^2\coloneqq \scalarproduct{\placeholder}{\placeholder}_{\Hsp^k}$, and define for every $k\in \N_0$ the \textit{Sobolev space} $\Hsp^k\brackets{M,E}$ as the completion of the pre-Hilbert $\A$-module of compactly supported smooth sections equipped with the $\A$-valued inner product in \cref{EqDefScalarproductsLAndH}. For $k=0$ we define $\Ltwo\brackets{M,E}\coloneqq \Hsp^0\brackets{M,E}$ which is equal to the completion of the smooth sections of~$E$ which are compactly supported in the interior of~$M$. If the manifold~$M$ is compact, the definition of the Sobolev space $\Hsp^k\brackets{M,E}$ is independent of the connection on~$E$. For closed manifolds, this definition coincides with the definition of fractional Sobolev spaces for~$s\in \N_0$.\medbreak
Next we define \textit{local Sobolev spaces}. For the regularity statements in \cref{ThmInteriorEllipticRegularity} and \cref{ThmBoundaryRegularityEllipticBoundaryCondition} it is sufficient to define the intersection of the local Sobolev spaces with~$\Ltwo\brackets{M,E}$:
\begin{equation} \label{eq:defHloc}
  \Ltwo\brackets{M,E}\cap \Hloc^k\brackets{M,E} \coloneqq \set{u\in \Ltwo\brackets{M,E} \given g u\in \Hsp^k\brackets{M,E} \text{ for all } g\in \Ccinfty\brackets{M,\R}}.
\end{equation}
For~$u\in \Ltwo\brackets{M,E}$, we write $u\in \Hloc^k\brackets{M,E}$ instead of $u\in \Ltwo\brackets{M,E}\cap \Hloc^k\brackets{M,E}$. If the boundary of~$M$ is compact, it is sufficient to consider in \cref{eq:defHloc} functions~$g$ which are constant at the boundary of~$M$. In general, we have the inclusion $\Hsp^k\brackets{M,E} \subseteq \Ltwo\brackets{M,E}\cap \Hloc^k\brackets{M,E}$ with equality if the manifold~$M$ is compact. \medbreak 
As in the setting of finite-rank vector bundles, the Sobolev embedding theorem and Rellich's theorem still hold. The classical statements are given in \cite[Chapter~III, Theorem~2.5 and Theorem~2.15]{Lawson1989} and \cite[Chapter~III, Theorem~2.6]{Lawson1989}, and the corresponding generalizations in \cref{PropSobolevEmbeddingRellich} are due to \textcite{Mishchenko1980}. See, for example, \cite[Section~2.1]{Troitsky2001}. 
\begin{prop} \label{PropSobolevEmbeddingRellich}
  The following holds for all $k,\ell\in \N_0$:
  \begin{enumerate}
    \item \label{PropSobolevEmbedding-Item}
      If $k>\ell+\frac{n}{2}$, then there exists for every compact subset $K\subseteq M$ a constant~$C_{K,k}$ such that 
      \begin{equation}
        \norm{u}_{\Ct^\ell}\leq C_{K,k} \norm{u}_{\Hsp^k} \tag*{[\textit{Sobolev embedding}]}
      \end{equation} 
      for all $u\in \Cinfty\brackets{M,E}$ with $\supp\brackets{u}\subset K$.
    \item\label{PropRellich-Item}
        \mbox{\textup{[}\textit{Rellich's theorem}\textup{]}} Suppose~$M$ is compact and~$E$ is a bundle of finitely generated projective Hilbert $\A$-modules. If $k>\ell$, then the inclusion $\Hsp^k\brackets{M,E} \hookrightarrow \Hsp^\ell\brackets{M,E}$ is an adjointable $\A$-compact operator.
  \end{enumerate}
\end{prop}
Here the uniform~$\Ct^\ell$-norm is defined for smooth sections $u\in \Ccinfty\brackets{M,E}$ via
\begin{equation}
  \norm{u}_{\Ct^\ell}\coloneqq \sum_{j=0}^\ell \norm{\nabla^ju}_{\Lsp^\infty} 
  \quad \text{with} \quad
  \norm{u}_{\Lsp^\infty}\coloneqq \sup_{p\in M} \norm[\big]{\scalarproduct{u}{u}_p}_{\A}^{\slfrac{1}{2}}.
\end{equation} \medbreak
Suppose the boundary of the manifold~$M$ is compact. The classical arguments for the trace theorem in \cite[Chapter~I, $\S$2, Theorem~2.1]{Grubb1968} and the characterization of its kernel in \cite[$\S$5.5, Theorem~2]{Evans2010} carry over to bundles of Hilbert $\Cstar$-modules. We obtain:
\begin{lem}[Trace theorem] \label{lem:trace-theorem}
  The restriction map $\Ccinfty\brackets{M,E} \to \Cinfty\brackets{\partial M,E}$, $u\mapsto \restrict{u}{\partial M}$, extends to a bounded $\A$-linear operator
  \begin{equation}
    \Rmap_1\colon \Hsp^1\brackets{M,E} \To{} \Hsp^{\slfrac{1}{2}}\brackets{\partial M, E},
  \end{equation}
  with kernel equal to $\Hsp^1\brackets{M\!\setminus\!\partial M,E}$. 
\end{lem}
\subsubsection{$\A$-linear differential operators} \label{SubSubSecDiffOperators}
Let $E$ and~$F$ be bundles of Hilbert $\A$-modules over the manifold~$M$ with typical fibers~$P$ and~$P'$, respectively. An $\A$-linear map $\Dirac\colon \Cinfty\brackets{M,E}\to \Cinfty\brackets{M,F}$ is called an \textit{($\A$-linear) differential operator of first order} if in each coordinate system $x\colon U\to \R^n$ and for every pair of smooth local trivializations $h\colon \restrict{E}{U} \to U\times P$ and $h'\colon \restrict{F}{U} \to U\times P'$ the operator~$\Dirac$ has locally the form
\begin{equation} \label{EqDiffOpLocalForm}
  \Dirac u\brackets{x}=b\brackets{x} u\brackets{x}+\sum_{j=1}^{n}a_j\brackets{x} \partial_{x_j}u\brackets{x}
\end{equation}
for some smooth $b,a_1,\dots,a_n\colon U\to \Lin_{\A}\brackets{P,P'}$. We say the operator~$\Dirac$ has \textit{order zero} if in \cref{EqDiffOpLocalForm} all~$a_j$ vanish, and has \textit{order~$\leq\!\ell$} if it can be written as a finite sum of compositions of at most~$\ell$ first-order $\A$-linear differential operators. 
\begin{defi} \label{def:formal-adjoint-symbol-complete}
  Let~$\Dirac$ be a first-order differential operator.\nopagebreak
  \begin{enumerate}
    \item \label{item:def-formal-adjoint}
      The \textit{formal adjoint} of~$\Dirac$ is the unique first-order $\A$-linear differential operator 
      $$\Dirac^\dagger\colon \Cinfty\brackets{M,F}\To{} \Cinfty\brackets{M,E}$$
      which satisfies $\Ltwoscalarproduct{\Dirac u}{v} = \Ltwoscalarproduct{u}{\Dirac^{\dagger}v}$ for all $u \in \Cccinfty\brackets{M,E}$ and all $v \in \Cinfty\brackets{M,F}$. We call~$\Dirac$ \textit{formally self-adjoint}
      \footnote{
        For $E=F$, a first-order differential operator~$\Dirac$ is formally self-adjoint if and only if $\Dirac\colon \Cccinfty\brackets{M,E} \to \Ltwo\brackets{M,E}$ is symmetric as an unbounded operator.
      }
      if $E=F$ and $\Dirac=\Dirac^\dagger$. 
    \item \label{item:def-symbol}
      The \textit{principal symbol} of~$\Dirac$ is the unique $\A$-linear adjointable bundle map $\sigma_{\Dirac} \colon T^*M\otimes E \to F$ such that
      \begin{equation}
        \sigma_\Dirac \brackets{d_xf}u\brackets{x}= \sqbrackets{\Dirac,f}u\brackets{x}
      \end{equation}
      for all $x\in M$, $u\in \Cinfty\brackets{M,E}$ and all $f\in \Cinfty\brackets{M,\R}$. We call~$\Dirac$ \textit{elliptic} if the principal symbol $\restrict{\sigma_{\Dirac}\brackets{\xi}}{x}$ is invertible for all nonzero $\xi\in T^*_xM$ and all $x\in M$. 
    \item \label{item:def-complete}
      We call $\brackets{M,\Dirac}$ \textit{complete}, and say \textit{$M$ is complete for~$\Dirac$}, if there exists a proper smooth function~$f\colon M\to \R$ which is bounded from below such that the commutator $\sqbrackets{\Dirac,f}$ extends to a bounded operator from $\Ltwo\brackets{M,E}$ to $\Ltwo\brackets{M,F}$.
  \end{enumerate}
\end{defi}
The formal adjoint~$\Dirac^\dagger$ can be constructed explicitly using the local form of~$\Dirac$ in \cref{EqDiffOpLocalForm}, integration by parts and the fact that the local coefficients of the differential operator~$\Dirac$ are adjointable. Moreover, we obtain as in the classical case of finite-rank vector bundles \cite[cf.][Lemma 2.6]{Baer2012} the following formula:
\begin{lem} \label{LemGreensFormula}
  The differential operators~$\Dirac$ and~$\Dirac^{\dagger}$ satisfy
  \begin{equation}
    \scalarproduct{\Dirac u}{v}_{\Ltwo\brackets{M}}-\scalarproduct{u}{\Dirac^{\dagger}v}_{\Ltwo\brackets{M}}=-\scalarproduct{\sigma_{\Dirac}\brackets{\tau} \restrict{u}{\partial M}}{\restrict{v}{\partial M}}_{\Ltwo\brackets{\partial M}} \tag*{[Green's formula]}
  \end{equation}
  for all $u\in \Ccinfty\brackets{M,E}$ and all $v\in \Ccinfty\brackets{M,F}$. Here~$\tau$ denotes the covector field associated to the inward-pointing unit normal vector field along the boundary of~$M$. 
\end{lem}
We continue with some functional analytic results for (first-order) $\A$-linear differential operators. Suppose~$E$ and~$F$ are equipped with $\A$-linear metric connections. There exist (a priori) several closed extensions associated to a first-order $\A$-linear differential operator. These include the minimal and maximal extensions in \cref{DefMaximalExtension}. They play a crucial role in the theory of boundary value problems. If the manifold~$M$ is compact, then there exist the following bounded Sobolev extensions:
\begin{prop}[{\cite[Lemma 3.2]{Mishchenko1980}}] \label{PropExtensionDiffOperator}
  Let $\ell\in \N_0$, $\mathcal{P}\colon \Cinfty\brackets{M,E}\to \Cinfty\brackets{M,F}$ be an $\A$-linear differential operator of order~$\leq\!\ell$ and suppose the manifold~$M$ is compact. Then~$\mathcal{P}$ extends for all $k\in \N_0$ to a bounded operator 
  \begin{equation}
    \mathcal{P}\colon \Hsp^{k+\ell}\brackets{M,E}\To{} \Hsp^k\brackets{M,F}.
  \end{equation}
\end{prop}
Let $\Dirac\colon \Cinfty\brackets{M,E} \to \Cinfty\brackets{M,F}$ be a first-order $\A$-linear differential operator and denote its formal adjoint by~$\Dirac^\dagger$. The minimal and maximal extensions of~$\Dirac$ are defined as follows:
\begin{defi}[Minimal and maximal extensions] \label{DefMaximalExtension}
  We define densely defined unbounded operators $\Dirac_{cc}\colon \Cccinfty\brackets{M,E}\to \Ltwo\brackets{M,F}$ and $\Dirac^{\dagger}_{cc}\colon \Cccinfty\brackets{M,F} \to \Ltwo\brackets{M,E}$ by restricting~$\Dirac$ and~$\Dirac^\dagger$ accordingly. The \textit{minimal} and \textit{maximal extensions} of~$\Dirac$,
  \begin{equation}
    \begin{split}
      &\Dmin\coloneqq \overline{\Dirac}_{cc}\colon \dom\brackets{\Dmin}\To{} \Ltwo\brackets{M,F} \quad \text{and} \\
      &\Dmax\coloneqq \brackets{\Dirac^\dagger_{cc}}^{\ad}\colon \dom\brackets{\Dmax} \To{} \Ltwo\brackets{M,F},
    \end{split}
  \end{equation}
  are defined as the closure of~$\Dirac_{cc}$ and the adjoint of~$\Dirac^{\dagger}_{cc}$, respectively (see \cref{DefAdjoint}). 
\end{defi}
Note that~$\Dirac_{cc}\colon \Cccinfty\brackets{M,E}\to \Ltwo\brackets{M,F}$ is closable since its adjoint is densely defined by the existence of the formal adjoint~$\Dirac^\dagger$. If the manifold~$M$ is compact\footnote{The upper row in \cref{FigOverviewInclusions} also holds for non-compact manifolds.}, the definitions of~$\Dmin$ and~$\Dmax$ yield immediately
\begin{equation}
  \begin{tikzcd}[remember picture, row sep=1em, column sep=1em] \label{FigOverviewInclusions}
    \dom\brackets{\Dmin} &\subseteq& \dom\brackets{\overline{\Dirac}_{\mathrm{c}}} &\subseteq& \dom\brackets{\Dmax}\\
    \Hsp^1\brackets{M\!\setminus\!\partial M,E} &\subseteq& \Hsp^1\brackets{M,E}. && \\
\end{tikzcd}
\begin{tikzpicture}[overlay,remember picture]
\path (\tikzcdmatrixname-1-1) to node[midway,sloped]{$\supseteq$}
(\tikzcdmatrixname-2-1);
\path (\tikzcdmatrixname-1-3) to node[midway,sloped]{$\supseteq$}
(\tikzcdmatrixname-2-3);
\end{tikzpicture}
\vspace{-\baselineskip}
\end{equation}
Here we write $\Dirac_{\mathrm c}\colon\Ccinfty\brackets{M,E}\to\Ltwo\brackets{M,F}$ for the restriction of~$\Dirac$ to compactly supported smooth sections. The vertical inclusions in \cref{FigOverviewInclusions} hold by \cref{PropExtensionDiffOperator}. We will see in \cref{prop:smooth-compact-dense-in-domDmax} that $\overline{\Dirac}_{\mathrm{c}}$ coincides with the maximal extension of~$\Dirac$ if the manifold~$M$ is complete for~$\Dirac$. Moreover, if the manifold is closed and the differential operator~$\Dirac$ is elliptic, all Hilbert $\A$-modules in \cref{FigOverviewInclusions} coincide (\cref{ThmInteriorEllipticRegularity}). \medbreak
\begin{prop} \label{prop:smooth-compact-dense-in-domDmax}
  Suppose~$\brackets{M,\Dirac}$ is complete. Then $\Ccinfty\brackets{M,E}$ is dense in $\dom\brackets{\Dmax}$ with respect to the graph norm of~$\Dirac$. In particular, if the boundary of~$M$ is empty, then $\dom\brackets{\Dmin}=\dom\brackets{\Dmax}$.
\end{prop}
We prove \cref{prop:smooth-compact-dense-in-domDmax} in two steps. In the first step we show that every $u\in \dom\brackets{\Dmax}$ can be approximated in the graph norm of~$\Dirac$ by compactly supported sections in the maximal domain of~$\Dirac$ (see \cref{lem:approximation-by-compactly-supported-sections}). In the second step we show that such sections can be approximated by compactly supported smooth sections (see \cref{lem:Ccinfty-dense-in-Dmaxk}). The second step proves the stronger statement that every compactly supported section $u\in \dom\brackets{\Dmax}\cap \Hsp^k\brackets{M,E}$ with $\Dmax u\in \Hsp^k\brackets{M,F}$ can be approximated by compactly supported smooth sections in the $\Hsp^k$-graph norm of~$\Dirac$ (see \cref{DefDomDmaxHk}). This will be important for the higher elliptic regularity principle in \cref{ThmInteriorEllipticRegularity} and \cref{ThmBoundaryRegularityEllipticBoundaryCondition}. The proof of \cref{lem:Ccinfty-dense-in-Dmaxk} is based on the existence of Friedrichs mollifiers on $\R^n$ and the half-space $\mathbb{H}^n$ (\cref{LemFriedrichsMollifier}). 
\begin{lem} \label{lem:gju-in-domDmax}
  Let~$u\in \dom\brackets{\Dmax}$ and let~$g\in \Cinfty\brackets{M,\R}$ be a bounded smooth function such that $\sqbrackets{\Dirac,g}$ extends to a bounded operator $\Ltwo\brackets{M,E}\to \Ltwo\brackets{M,F}$. Then $gu\in \dom\brackets{\Dmax}$. 
\end{lem}
\begin{proof}
  Let~$u\in \dom\brackets{\Dmax}$ and let~$g\in \Cinfty\brackets{M,\R}$ be a bounded smooth function. By the definitions of the maximal domain and the adjoint operator (\cref{DefMaximalExtension} and \cref{DefAdjoint}), there exists $w\in \Ltwo\brackets{M,F}$ such that $\Ltwoscalarproduct{\Dirac^\dagger_{\mathrm{cc}} v}{u}=\Ltwoscalarproduct{v}{w}$ for all $v\in \Cccinfty\brackets{M,F}$. We obtain by the properties of the principal symbol in \cref{def:formal-adjoint-symbol-complete}~(\ref{item:def-symbol})
  \begin{equation}
    \Ltwoscalarproduct[\big]{v}{g w-\sigma_{\Dirac^\dagger}\brackets{\mathd g}^\dagger u}
    =\Ltwoscalarproduct[\big]{\Dirac^\dagger_{\mathrm{cc}}\brackets{gv}-\sigma_{\Dirac^\dagger}\brackets{\mathd g}v}{u}
    =\Ltwoscalarproduct{\Dirac^\dagger_{\mathrm{cc}}v}{gu}
  \end{equation}
  for all $v\in \Cccinfty\brackets{M,F}$, hence $gu\in \dom\brackets{\brackets{\Dirac^\dagger_{\mathrm{cc}}}^{\mathrm{ad}}}=\dom\brackets{\Dmax}$. Note that $gw\in \Ltwo\brackets{M,F}$ since~$g$ is bounded, and that $\sigma_{\Dirac^\dagger}\brackets{\mathd g}^\dagger u\in \Ltwo\brackets{M,F}$ since $\sigma_{\Dirac^\dagger}\brackets{\mathd g}^\dagger=\sqbrackets{\Dirac^\dagger,g}^\dagger=-\sqbrackets{\Dirac,g}$ extends to a bounded operator $\Ltwo\brackets{M,E}\to \Ltwo\brackets{M,F}$ by assumption. 
\end{proof}
\begin{lem} \label{lem:approximation-by-compactly-supported-sections}
  Suppose~$\brackets{M,\Dirac}$ is complete. Then there exists a sequence of smooth functions $\brackets{g_j}_{j\in\N}\subseteq \Ccinfty\brackets{M,\R}$ such that for every $u\in \dom\brackets{\Dmax}$ the sequence $\brackets{g_j u}\subseteq \dom\brackets{\Dmax}$ converges to~$u$ in the graph norm of~$\Dirac$.
\end{lem}
\begin{proof}
  Let $f\colon M\to \R$ be a smooth function as in \cref{def:formal-adjoint-symbol-complete}~(\ref{item:def-complete}) together with a constant~$C$ such that 
  $\norm{\sigma_\Dirac\brackets{\mathd f}}_{\Ltwo\to\Ltwo}=\norm{\sqbrackets{\Dirac,f}}_{\Ltwo\to\Ltwo}\leq C$. We fix some smooth function $\eta\colon \R\to \sqbrackets{0,1}$ with $\supp\brackets{\eta}\subset \brackets{-\infty, 2}$ and $\eta\equiv 1$ on $(-\infty,1]$, and define for $j\in\N$ a smooth function
  \begin{equation}
    g_j\colon M\To{} \R, \quad p\Mapsto \eta\brackets[\big]{\slfrac{f\brackets{p}}{j}}.
  \end{equation}
  Since~$f$ is proper and bounded from below, $g_j$ is compactly supported. We obtain
  \begin{equation}
    \Ltwonorm{\sqbrackets{\Dirac,g_j}u}
    =\Ltwonorm{\sigma_\Dirac\brackets{\mathd g_j}u}
    \leq \slfrac{1}{j} \norm{\eta'}_\infty \Ltwonorm{\sigma_\Dirac\brackets{\mathd f} u}
    \leq \slfrac{C}{j} \norm{\eta'}_\infty \Ltwonorm{u}
  \end{equation}
  for all smooth sections $u\in \Ccinfty\brackets{M,E}$. In particular, the commutator $\sqbrackets{\Dirac,g_j}$ extends to a bounded operator $\Ltwo\brackets{M,E}\to \Ltwo\brackets{M,F}$ and $\sqbrackets{\Dmax,g_j}=\sqbrackets{\Dirac,g_j}$ on $\dom\brackets{\Dmax}$. Note that the commutator $\sqbrackets{\Dmax,g_j}$ is well-defined by \cref{lem:gju-in-domDmax}. We obtain for $u\in \dom\brackets{\Dmax}$ 
  \begin{equation}
    \begin{split}
      2^{\slfrac{-1}{2}}\norm{g_j u-u}_\Dirac 
      &\leq \Ltwonorm{\sqbrackets{\Dmax,g_j}u}+\Ltwonorm{g_j\Dmax u-\Dmax u}+\Ltwonorm{g_ju-u}\\
      &\leq \slfrac{C}{j} \norm{\eta'}_\infty \Ltwonorm{u}+\Ltwonorm{g_j\Dmax u-\Dmax u}+\Ltwonorm{g_ju-u} \To{j\to\infty} 0,
    \end{split}
  \end{equation}
  and the lemma is proved. 
\end{proof}
\begin{defi} \label{DefDomDmaxHk}
  For~$k\in \N_0$, we define a Hilbert $\A$-module
  \begin{equation}
    \dom\brackets{\Dmax;k} \coloneqq \set[\big]{u\in \dom\brackets{\Dmax}\cap \Hsp^k\brackets{M,E} \given \Dmax u\in \Hsp^k\brackets{M,F}}
  \end{equation}
  with the $\A$-valued inner product given by $\scalarproduct{\placeholder}{\placeholder}_{\Dmax,\Hsp^k}\coloneqq \scalarproduct{\Dmax \placeholder}{\Dmax \placeholder}_{\Hsp^k}+\scalarproduct{\placeholder}{\placeholder}_{\Hsp^k}$, and denote the induced $\A$-valued and $\R$-valued norms by $\abs{\placeholder}_{\Dirac, \Hsp^k}$ and $\norm{\placeholder}_{\Dirac, \Hsp^k}$, respectively. We call this the $\Hsp^k$-graph norm of~$\Dirac$.
\end{defi}
\begin{rem} \label{rem:higher-Dmax-space-closed}
  The space $\dom\brackets{\Dmax;k}$ is complete with respect to the graph norm $\norm{\placeholder}_{\Dirac, \Hsp^k}$, hence it indeed defines a Hilbert $\A$-module: Fix some $k\in \N_0$ and let $\brackets{u_j}\subset \dom\brackets{\Dmax;k}$ be a Cauchy sequence with respect to $\norm{\placeholder}_{\Dirac, \Hsp^k}$. Then~$\brackets{u_j}$ is Cauchy in~$\Hsp^k$ and Cauchy in $\dom\brackets{\Dmax}$, hence converges to some $u\in \dom\brackets{\Dmax}\cap \Hsp^k\brackets{M,E}$ with respect to the norms~$\norm{\placeholder}_{\Hsp^k}$ and~$\norm{\placeholder}_{\Dirac}$. Moreover, $\brackets{\Dmax u_j}$ is Cauchy in $\Hsp^k$, hence converges to some $v\in \Hsp^k\brackets{M,F}$. Since~$\Dmax\colon \dom\brackets{\Dmax}\to \Ltwo\brackets{M,F}$ is a closed unbounded operator, we obtain $\Dmax u=v\in \Hsp^k\brackets{M,F}$, hence $u\in \dom\brackets{\Dmax;k}$. 
\end{rem}
%
%
\begin{lem} \label{lem:Ccinfty-dense-in-Dmaxk}
  Let $k\in\N_0$, and let $u\in \dom\brackets{\Dmax;k}$ be compactly supported. Then there exists for every open relatively compact subset~$U$ with $\supp\brackets{u}\subseteq U$ a sequence $\brackets{u_j}\subset \Ccinfty\brackets{M,E}$ supported within~$U$ converging to~$u$ in the $\norm{\placeholder}_{\Dirac,\Hsp^k}$-norm. 
\end{lem}
\begin{lem}[Existence of (local) Friedrichs mollifiers] \label{LemFriedrichsMollifier}
  Let~$U$ be either~$\R^n$ or~$\mathbb H^n\coloneqq\set{x\in\R^n\given x_1\geq0}$ equipped with its Euclidean metric, and let~$E=U\times P$ and~$F=U\times Q$ be trivial bundles of Hilbert $\A$-modules equipped with their trivial $\A$-linear connections. Then there exists a family of bounded operators~$\mathcal F_\epsilon\colon\Ltwo\brackets{U,E}\to\Ltwo\brackets{U,E}$, $\epsilon>0$, satisfying the following properties for every $k\in\N_0$:
  \begin{enumerate}
    \item \label{LemFriedrichsMollifier1}
      $\mathcal{F}_\epsilon u$ is smooth
      with support contained in an $\epsilon$-neighborhood of $\supp \brackets{u}$ 
      for all $u\in \Ltwo\brackets{U,E}$.
    \item \label{LemFriedrichsMollifier2}
      $\mathcal F_\epsilon$ restricts to a bounded operator $\Hsp^k\brackets{U,E}\to\Hsp^k\brackets{U,E}$ whose operator norm is uniformly bounded for $\epsilon\in(0,1]$.
    \item \label{LemFriedrichsMollifier3}
      $\norm[\normalsize]{\mathcal F_\epsilon u-u}_{\Hsp^k} \to 0$ for $\epsilon \to 0$ for all $u\in \Hsp^k\brackets{U,E}$.
    \item \label{LemFriedrichsMollifier4}
      {\normalfont{[Friedrichs' lemma]}}
      Let~$\mathcal{P}\colon \Cinfty\brackets{U,E}\to \Cinfty\brackets{U,F}$ be a first-order $\A$-linear differential operator. Then, for every compact subset~$K\subseteq U$, there exist constants
      $C_{K,k}>0$ and $\epsilon_K>0$ such that
      \[
        \norm{\sqbrackets{\mathcal{P},\mathcal{F}_\epsilon}u}_{\Hsp^k}
        \leq C_{K,k}\norm{u}_{\Hsp^k}
      \]
      for all $u\in\Hsp^k\brackets{U,E}$ with $\supp\brackets{u}\subseteq K$ and all $\epsilon\in(0,\epsilon_K]$. Moreover, $\norm{\sqbrackets{\mathcal{P},\mathcal{F}_\epsilon}u}_{\Hsp^k}\rightarrow 0$ for $\epsilon\to 0$ for every compactly supported section $u\in\Hsp^k\brackets{U,E}$.
  \end{enumerate}
\end{lem}
\begin{proof}
  Let $g\in\Ccinfty\brackets{\R^n,\R}$ satisfy $g\geq0$, $\supp\brackets{g}\subset\Ball_1\brackets{0}$, and $\int_{\R^n}g\brackets{x}\intmathd x=1$. Set $g_\delta\brackets{x}\coloneqq \delta^{-n}g\brackets{x/\delta}$. For $\epsilon>0$, define
  \begin{equation}
    \brackets{\mathcal{F}_\epsilon u}\brackets{x}
    \coloneqq
    \int_{\R^n}
    u\brackets{x+\brackets{\epsilon/2,0,\dots,0}-y}
    g_{\epsilon/2}\brackets{y}\intmathd y
  \end{equation}
  initially for $u\in\Ccinfty\brackets{U,E}$, and analogously for sections of~$F$. This is well-defined up to the boundary, since
  $x_1+\epsilon/2-y_1\geq0$ whenever $x\in\mathbb{H}^n$ and $y\in\supp\brackets{g_{\epsilon/2}}$. Moreover, the support is contained in the
  $\epsilon$-neighborhood of $\supp\brackets{u}$ in these coordinates. The map~$\mathcal{F}_\epsilon$ extends to a bounded operator $\mathcal{F}_\epsilon\colon \Ltwo\brackets{U,E}\to\Ltwo\brackets{U,E}$ satisfying properties~(\ref{LemFriedrichsMollifier1})--(\ref{LemFriedrichsMollifier4}). These follow by standard mollifier arguments; see \cite[Section~17.1]{Hoermander2007} for the case without boundary and \cite[Theorem~2.4, Lemma~3.1 and Corollary~3.2]{Blouza2001} for the case with boundary.
\end{proof}
\begin{rem} \label{RemFriedrichsMollifierLocalVsGlobal}
  Global Friedrichs mollifiers can be constructed by patching local mollifiers with a partition of unity \cite[Proof of Lemma~10.2.5]{Higson2000}. In the Hilbert-space setting, approximation in the graph norm as in \cref{lem:Ccinfty-dense-in-Dmaxk} can be obtained from uniform commutator bounds using the sequential Banach--Alaoglu and Banach--Saks theorems \cite[see proof of][Proposition~1.16]{Ebert2016}. In the general setting of bundles of Hilbert $\Cstar$-modules, these convergence theorems are not available. Therefore, for the approximation result in \cref{lem:Ccinfty-dense-in-Dmaxk}, we use the local mollifiers from \cref{LemFriedrichsMollifier}. The strong commutator convergence in part~(\ref{LemFriedrichsMollifier4}), together with the approximation property in part~(\ref{LemFriedrichsMollifier3}), yields convergence directly in the $\Hsp^k$-graph norm.
\end{rem}
\begin{proof}[Proof of \cref{lem:Ccinfty-dense-in-Dmaxk}]
  Let $k\in\N_0$, let $u\in\dom\brackets{\Dmax;k}$ be compactly supported, and let~$U$ be an open relatively compact subset with $\supp\brackets{u}\subseteq U$. We choose finitely many coordinate charts~$U_\ell\subseteq U$ covering $\supp\brackets{u}$, each diffeomorphic to~$\R^n$ or~$\mathbb{H}^n$, together with functions $\chi_\ell\in\Ccinfty\brackets{U_\ell,\sqbrackets{0,1}}$ such that $\sum_\ell\chi_\ell=1$ on a neighborhood of $\supp\brackets{u}$. For every~$\ell$ we pick a Friedrichs mollifier~$\mathcal{F}^\ell_\epsilon$ on~$U_\ell$ as in \cref{LemFriedrichsMollifier}. 
  We define for~$j\in \N$ a smooth section $u_j \coloneqq \sum_\ell \mathcal{F}^\ell_{\slfrac{1}{j}} \chi_\ell \, u\in \Ccinfty\brackets{M,E}$. Here we extend $\mathcal{F}^\ell_{\slfrac{1}{j}} \chi_\ell \, u$ by zero to~$M$. Since $\chi_\ell \, u\in \Hsp^k\brackets{U_\ell,E}$ and $\mathcal{F}^\ell_{\slfrac{1}{j}} \chi_\ell \, u$ is compactly supported in~$U_\ell$, $u_j$ is well-defined and supported in~$U$. We obtain
  \begin{equation} \label{EqConvergenceApproxmation}
    \begin{split}
      &\norm{u_j-u}_{\Dirac, \Hsp^k} 
      \leq \sum_\ell \norm[\big]{\mathcal{F}^\ell_{\slfrac{1}{j}} \chi_\ell \, u-\chi_\ell \, u}_{\Dirac, \Hsp^k} \\
      &\quad\quad \leq \sqrt{2} \sum_\ell \brackets[\Big]{\norm[\big]{\mathcal{F}^\ell_{\slfrac{1}{j}} \Dirac \chi_\ell \, u\!-\!\Dirac \chi_\ell \, u}_{\Hsp^k}\!+\!\norm[\big]{\sqbrackets[\big]{\Dirac,\mathcal{F}^\ell_{\slfrac{1}{j}}} \chi_\ell \, u}_{\Hsp^k}
      \!+\!\norm[\big]{\mathcal{F}^\ell_{\slfrac{1}{j}} \chi_\ell \, u\!-\!\chi_\ell \, u}_{\Hsp^k}}
    \end{split}
  \end{equation}
  for all~$j\in \N$. Since $\Dirac \chi_\ell \, u=\sqbrackets{\Dirac, \chi_\ell}u+\chi_\ell \Dirac u\in \Hsp^k\brackets{M,F}$ by assumption, all terms on the right-hand side of \cref{EqConvergenceApproxmation} converge to zero for $j\to \infty$ by \cref{LemFriedrichsMollifier}~(\ref{LemFriedrichsMollifier3}) and~(\ref{LemFriedrichsMollifier4}), hence the lemma and also \cref{prop:smooth-compact-dense-in-domDmax} are proved. 
\end{proof}
\subsubsection{Localization of bundles of Hilbert $\Cstar$-modules} \label{SubSubSecSelfAdjRegularLocalizationHilbertModuleBundles}
In this subsection we explain the localization principle for bundles of Hilbert $\A$-modules and $\A$-linear differential operators following the construction in \cite{Ebert2016}. \medbreak
Let~$E\to M$ be a bundle of Hilbert $\A$-modules with typical fiber~$P$, and~$\rho$ a state of the $\Cstar$-algebra~$\A$. Then there exists a $U\brackets{P}$-principal bundle $Q\to M$ such that $E\cong Q\times_{U\brackets{P}} P$, and the $\Cstar$-algebra representation in \cref{ConstLocalizationAnalytic}~(\ref{ConstLocalizationAnalytic-InducedTBounded}) restricts to a continuous group homomorphism $U\brackets{P}\to U\brackets{P^\rho}$. We obtain a bundle of Hilbert spaces
\begin{equation}
  E^\rho\coloneqq Q\times_{U\brackets{P}} P^\rho,
\end{equation}
called the \textit{localization} of~$E$ (with respect to~$\rho$). The connection on~$E$ induces a connection on~$E^\rho$, hence the Sobolev spaces $\Hsp^k\brackets{M,E^\rho}$ in \cref{SubSubSecSobolevSpaces} are well-defined.\medbreak
Let~$\Dirac\colon \Cinfty\brackets{M,E}\to \Cinfty\brackets{M,E}$ be a first-order differential operator on~$E$. By composing the functions $b,a_1,\dots,a_n\colon U\to \Lin_\A\brackets{P}$ in the local expressions of~$\Dirac$ in \cref{EqDiffOpLocalForm} with $\widetilde{\pi}_\rho\colon \Lin_\A\brackets{P}\to \Lin\brackets{P^\rho}$, we obtain a first-order differential operator
\begin{equation}
  \Dirac_\rho\colon \Cinfty\brackets{M,E^\rho}\to \Cinfty\brackets{M,E^\rho}
\end{equation}
on the bundle of Hilbert spaces~$E^\rho$. It is called the \textit{localization} of~$\Dirac$ with respect to~$\rho$. The map $\iota\colon P\to P^\rho$ in \cref{ConstLocalizationAnalytic}~(\ref{ConstLocalizationAnalytic-Iota}) induces a bundle map $\iota\colon E \to E^\rho$ which satisfies
\begin{equation} \label{EqPropertiesIota}
  \norm{\iota\brackets{u}}^2_{\Hsp^k\brackets{M,E^\rho}}=\rho\brackets[\big]{\abs{u}^2_{\Hsp^k\brackets{M,E}}} 
  \quad \text{and} \quad 
  \iota\brackets{\Dirac u}=\Dirac_\rho \brackets{\iota\brackets{u}}
\end{equation}
for all $k\in \N_0$ and all $u\in \Ccinfty\brackets{M,E}$. \medbreak
\subsection{Analysis on manifolds without boundary}
\label{SubSec:AnalysisOnManifoldsWithoutBoundary-preliminaries}
Throughout this subsection let~$M$ be a manifold without boundary, $\A$ a unital $\Cstar$-algebra, $E$ and~$F$ bundles of Hilbert $\A$-modules over the manifold~$M$, and $\Dirac\colon \Cinfty\brackets{M,E} \to \Cinfty\brackets{M,F}$ a first-order $\A$-linear differential operator. The results summarized in this subsection are well known and can be found, for example, in \cite{Troitsky2001} and \cite{Ebert2016}.
\begin{prop} \label{PropInteriorEllipticEstimate}
  Let~$k\in \N_0$ and suppose the differential operator~$\Dirac$ is elliptic. Then there exists for every compact subset $K\subseteq M$ a constant~$C_{K,k}$ such that 
  \begin{equation}
    \norm{u}_{\Hsp^{k+1}}\leq C_{K,k} \brackets{\norm{\Dirac u}_{\Hsp^k}+\norm{u}_{\Hsp^k}} \tag*{[\textit{interior elliptic estimate}]}
  \end{equation}
  for all $u\in \Cinfty\brackets{M,E}$ with support contained in~$K$.
\end{prop}
\begin{proof}
  The proof of the classical Gårding inequality, the elliptic estimate for $k=0$, given in \cite[\nopp 10.4.4]{Higson2000} carries over to the setting of Hilbert $\Cstar$-module coefficients. The asserted estimate follows by induction on~$k$. 
\end{proof}
\begin{rem} \label{rem:interior-elliptic-regularity-A-valued}
  Fix some $k\in \N_0$, some compact subset $K\subseteq M$ and suppose~$\Dirac$ is elliptic. Applying \cref{lem:norm-and-inner-product-estimates} to the identity map from smooth sections supported in~$K$, equipped with the $\Hsp^k$-graph inner product of~$\Dirac$, into $\Hsp^{k+1}\brackets{M,E}$ yields a constant~$\widetilde{C}_{K,k}\geq0$ such that
  \begin{equation}
    \abs{u}^2_{\Hsp^{k+1}}\leq \widetilde{C}_{K,k} \brackets{\abs{\Dirac u}_{\Hsp^k}^2+\abs{u}_{\Hsp^k}^2}
  \end{equation}
  for all $u\in \Cinfty\brackets{M,E}$ with support contained in~$K$. 
\end{rem}
\begin{thm}[Interior elliptic regularity] \label{ThmInteriorEllipticRegularity}
  Suppose the differential operator~$\Dirac$ is elliptic. Then the following holds for all~$k\in \N_0$:
  \begin{equation}
    u\in \dom\brackets{\Dmax} \cap \Hloc^k\brackets{M,E} \quad \text{and} \quad 
    \Dmax u \in \Hloc^k\brackets{M,F} 
    \quad \Longrightarrow \quad u\in\Hloc^{k+1}\brackets{M,E}.
  \end{equation}
  In particular, if the manifold~$M$ is closed, then $\dom\brackets{\Dmax}=\dom\brackets{\Dmin}=\Hsp^1\brackets{M,E}$. 
\end{thm}
\begin{proof}
  Let $u\in \dom\brackets{\Dmax}\cap \Hloc^k\brackets{M,E}$ with $\Dmax u \in \Hloc^k\brackets{M,F}$ and fix some $g\in \Ccinfty\brackets{M,\R}$. We have to show that $g u\in \Hsp^{k+1}\brackets{M,E}$. By \cref{lem:gju-in-domDmax} we have 
  \begin{equation}
    gu\in \dom\brackets{\Dmax;k} \quad \text{and} \quad \Dmax\brackets{gu}=\sqbrackets{\Dirac,g}u+g\Dmax u\in \Hsp^k\brackets{M,F}.  
  \end{equation}
  Here we used that $\sqbrackets{\Dirac,g}$ extends to $\Hsp^k\brackets{M,E}\to \Hsp^k\brackets{M,F}$ since~$g$ is compactly supported and that $\sqbrackets{\Dmax ,g}u=\sqbrackets{\Dirac,g}u$. We obtain that for some fixed relatively compact open subset~$U$ containing $\supp\brackets{g}$, there exists by \cref{lem:Ccinfty-dense-in-Dmaxk} a sequence $\brackets{u_j}\subset \Cinfty\brackets{M,E}$ supported in~$U$ such that $\brackets{u_j}$ converges to $g u$ in the $\norm{\placeholder}_{\Dirac, \Hsp^k}$-norm. By the elliptic estimate in \cref{PropInteriorEllipticEstimate} with $K=\overline{U}$, we obtain
  \begin{equation}
    \norm{u_i-u_j}_{\Hsp^{k+1}} \leq 2\, C_{K,k} \norm{u_i-u_j}_{\Dirac, \Hsp^k}
  \end{equation}
  for all $i,j\in \N$. It follows that $\brackets{u_j}$ is a Cauchy sequence with respect to the $\Hsp^{k+1}$-norm, hence it converges to some $w\in\Hsp^{k+1}\brackets{M,E}$. Since $u_j\to gu$ in $\Ltwo\brackets{M,E}$ and the inclusion $\Hsp^{k+1}\brackets{M,E}\hookrightarrow\Ltwo\brackets{M,E}$ is continuous, uniqueness of the $\Ltwo$-limit gives $gu=w\in\Hsp^{k+1}\brackets{M,E}$, and the theorem is proved.
\end{proof}
\begin{thm}[{\cite[Theorem 1.14]{Ebert2016}}] \label{ThmSelfAdRegularNoBoundary}
  Suppose~$E$ is either a bundle of finitely generated projective Hilbert $\A$-modules or a bundle of Hilbert spaces. If $\brackets{M,\Dirac}$ is complete and~$\Dirac$ is formally self-adjoint, then the $\Ltwo$-closure of
  \begin{equation}
    \Dirac\colon \Ccinfty\brackets{M,E} \To{} \Ltwo\brackets{M,E}
  \end{equation}
  is self-adjoint and regular.
\end{thm}
\begin{proof}
  If $\A=\C$ and~$E$ is a finite-rank vector bundle, then \cref{ThmSelfAdRegularNoBoundary} is classical and due to \textcite{Chernoff1973} and \textcite{Wolf1972}. As demonstrated in \cite[Proposition~1.16]{Ebert2016}, the proof given by \textcite[Proposition 10.2.10]{Higson2000} carries over to bundles of Hilbert spaces. If~$E$ is a bundle of finitely generated projective Hilbert $\A$-modules, \textcite{Ebert2016} proved the statement in \cref{ThmSelfAdRegularNoBoundary} using the localization criterion of \textcite{Kaad2011} stated in \cref{ThmCriterionSelfAdjointAnalytic} together with the localization principle for bundles of Hilbert $\A$-modules in \cref{SubSubSecSelfAdjRegularLocalizationHilbertModuleBundles}. Note that this proof takes advantage of the fact that the fibers of~$E$ are finitely generated and projective \cite[Lemma~1.18]{Ebert2016}. 
\end{proof}
\begin{rem}[Fractional Sobolev spaces and differential operators] 
  \label{rem:fractional-Sobolev-spaces}
  Suppose the manifold~$M$ is closed and~$E$ is either a bundle of finitely generated projective Hilbert~$\A$-modules or, when~$\A=\C$, a bundle of Hilbert spaces. Let $A\colon \Cinfty\brackets{M,E}\to \Cinfty\brackets{M,E}$ be an elliptic formally self-adjoint first-order $\A$-linear differential operator. By \cref{ThmSelfAdRegularNoBoundary} the $\Ltwo$-closure of~$A$ is self-adjoint and regular. We define for $s\in \R$ an $\A$-valued inner product 
  \begin{equation} \label{EqFractionalInnerProduct}
    \scalarproduct{u}{v}_{\Hsp^s}\coloneqq \Ltwoscalarproduct{\brackets{1+A^2}^su}{v}
  \end{equation}
  for $u,v\in \Cinfty\brackets{M,E}$. Note that by the properties of the functional calculus in \cref{PropFunctionalCalculus} together with elliptic regularity in \cref{ThmInteriorEllipticRegularity}
  \begin{equation} \label{eq:polynomial_growth}
    \Cinfty\brackets{M,E}\subseteq \dom\brackets{f\brackets{A}} \quad \text{and} \quad
    f\brackets{A}\Cinfty\brackets{M,E}\subseteq \Cinfty\brackets{M,E}
  \end{equation}
  for all $f\in \Ct\brackets{\R}$ with at most polynomial growth. Therefore, the inner product in \cref{EqFractionalInnerProduct} is well-defined via the functional calculus. \par
  The completion of this pre-Hilbert $\A$-module is canonically isomorphic to the fractional Sobolev space $\Hsp^s\brackets{M,E}$ defined in \cref{SubSubSecSobolevSpaces}. For $s\in\N_0$ this follows immediately from \cref{PropExtensionDiffOperator} and \cref{PropInteriorEllipticEstimate}. The identification for arbitrary $s\in\R$ follows from the calculus of complex powers of elliptic operators with $\Cstar$-algebra coefficients \cite[Section~6]{Carey1999}. For the classical Sobolev interpolation theorem, see \cite[Chapter~III, Theorem~2.10]{Lawson1989}. In this situation, we equip the Sobolev spaces $\Hsp^s\brackets{M,E}$ with the $\A$-valued inner product defined in \cref{EqFractionalInnerProduct}.
\end{rem}
%
%
\section{Analytic foundations for manifolds with boundary} \label{sec:Analytic-foundations}
In this section we give the analytic groundwork to define abstract boundary conditions in \cref{sec:boundary-value-problems}. The main results of this section are the properties of the restriction map in \cref{ThmRestrictionMap} and the elliptic estimates for smooth sections vanishing at the boundary in \cref{PropEllipticEstimatesZeroatBoundary}. In \cref{SubSecBoundarySymmetricDiffOp} and \cref{SubSecHybridSobolevSpaces} we study boundary symmetric differential operators (\cref{DefBoundarySymmetric}) and the hybrid Sobolev spaces (\cref{DefHhatHcheck}), respectively. We give a proof of \cref{ThmRestrictionMap} in \cref{SubSecEmapRmap} using the extension map in \cref{DefExtensionMap}. In \cref{SubSubSecEllipticRegularitySectionsVanishingBoundary} we prove the elliptic estimates for smooth sections vanishing at the boundary (\cref{PropEllipticEstimatesZeroatBoundary}). \medbreak
We mainly follow the approach of \textcite{Baer2012} and adapt the definitions and proofs to apply to first-order differential operators acting on smooth sections of bundles of finitely generated projective Hilbert $\A$-modules. The main difficulty is that the spectrum of the adapted boundary operator is not necessarily discrete as in \cite{Baer2012}. However, in our setting the adapted boundary operator still admits a continuous functional calculus as in \cref{PropFunctionalCalculus} (see \cref{rem:A-must-be-self-adjoint-regular}) and we can use analytic arguments similar to those in \cite{Baer2012}.  Throughout this section we assume the following setup.
\begin{setup} \label{setup:general}
  Let $\brackets{M,g}$ be a Riemannian manifold of dimension~$n$ with compact boundary~$\partial M$, $\A$ a unital $\Cstar$-algebra, $E$ and~$F$ bundles of finitely generated projective Hilbert $\A$-modules or, when~$\A=\C$, bundles of Hilbert spaces over~$M$, both equipped with $\A$-linear metric connections, and 
  \begin{equation}
    \Dirac\colon \Cinfty\brackets{M,E} \To{} \Cinfty\brackets{M,F} 
  \end{equation} 
  a first-order~$\A$-linear differential operator such that~$M$ is complete for~$\Dirac$.
\end{setup}
If the boundary of~$M$ is empty, the minimal and maximal extensions of~$\Dirac$ coincide by \cref{prop:smooth-compact-dense-in-domDmax}. For a nonempty boundary, they need not coincide. A boundary condition~$B$ for the differential operator~$\Dirac$ will be defined such that it yields a closed extension~$\DB$ of the differential operator~$\Dirac$ satisfying 
\begin{equation}
  \dom\brackets{\Dmin}\subseteq \dom\brackets{\DB}\subseteq \dom\brackets{\Dmax}
\end{equation}
(see \cref{DefBoundaryCondition} and \cref{ThmBoundaryCondition}). Since boundary conditions should be defined purely by data on the boundary of~$M$, we will define them using the restriction map $\Rmap\colon \dom\brackets{\Dmax}\to \Hcheck_A\brackets{\partial M,E}$. Here $\Hcheck_A\brackets{\partial M,E}$ is a suitable Hilbert $\A$-module such that the restriction map~$\Rmap$ is surjective and bounded with respect to the graph norm of~$\Dirac$, with kernel $\dom\brackets{\Dmin}$. Then an abstract boundary condition will be defined as a closed $\A$-submodule of $\Hcheck_A\brackets{\partial M,E}$ (\cref{DefBoundaryCondition}). To obtain such a restriction map, we assume that the first-order $\A$-linear differential operator~$\Dirac$ is boundary symmetric:
\begin{defi}[Boundary symmetric {{\cite[compare][Definition~1.4]{Baer2012}}}] \label{DefBoundarySymmetric}
  Let~$T$ be a smooth inward-pointing vector field along~$\partial M$, and let~$\tau$ be the covector field along~$\partial M$ associated to the normalized normal component of~$T$. We call the differential operator~$\Dirac$ \textit{boundary symmetric} (with respect to~$T$) if for all $x\in \partial M$ the principal symbol $\restrict{\sigma_{\Dirac}\brackets{\eta}}{x}$ is invertible for every nonzero $\eta\in T_x^*M$, and
  \begin{equation}
    \restrict{\sigma_{\Dirac}\brackets{\tau}}{x}^{-1}\comp \restrict{\sigma_{\Dirac}\brackets{\xi}}{x} \in \End\brackets{E_x,E_x} 
    \quad \text{and} \quad
    \restrict{\sigma_{\Dirac}\brackets{\xi}}{x} \comp \restrict{\sigma_{\Dirac}\brackets{\tau}}{x}^{-1} \in \End\brackets{F_x,F_x}
  \end{equation}
  are skew-Hermitian for all covector fields~$\xi$ of~$M$ satisfying $\xi\brackets{T}=0$. 
\end{defi}
If the $\A$-linear differential operator~$\Dirac$ is boundary symmetric, it has the following normal form in a suitable collar of the boundary
\begin{equation}
  \Dirac=\sigma_\Dirac\brackets{\mathd t}\brackets{\partial_t+A+R_t}.
\end{equation}
Here~$A$ is some elliptic formally self-adjoint first-order $\A$-linear differential operator at the boundary, which is called \textit{adapted to~$\Dirac$}, and~$R_t$ a suitable rest term (see \cref{PropNormalForm} and \cref{DefAdaptedBoundaryOperator}). It is crucial for the analytic calculations that the $\Ltwo$-closure of~$A$ admits a functional calculus as in \cref{PropFunctionalCalculus}, hence the $\Ltwo$-closure of~$A$ has to be self-adjoint and regular. This requires that the fibers of the bundle~$E$ are either finitely generated projective Hilbert $\A$-modules or, when~$\A=\C$, Hilbert spaces (see \cref{ThmSelfAdRegularNoBoundary}). We obtain the following main theorem of this section: 
\begin{thm} \label{ThmRestrictionMap}
  Let~$\Dirac$ be boundary symmetric with respect to a vector field~$T$ along~$\partial M$ pointing into the interior of~$M$, and~$A$ an adapted boundary operator as in \cref{DefAdaptedBoundaryOperator}. Then the restriction map $\Ccinfty\brackets{M, E} \to \Cinfty\brackets{\partial M, E}$, $u\mapsto \restrict{u}{\partial M}$, extends to a surjective bounded operator
  \begin{equation}
    \Rmap\colon \dom\brackets{\Dmax} \To{} \Hcheck_A\brackets{\partial M, E}
  \end{equation}
  with kernel equal to $\dom\brackets{\Dmin}$. Moreover, 
  \begin{equation}
    \Ltwoscalarproduct[\big]{\Dmax \, u}{v}-\Ltwoscalarproduct[\big]{u}{\brackets{\Dirac^\dagger}_{\mathrm{max}}\, v}
    =-\pairing{\sigma_\Dirac\brackets{\tau}\Rmap u}{\Rmap v}
  \end{equation}
  for all $u\in \dom\brackets{\Dmax}$ and all $v\in \dom\brackets{\brackets{\Dirac^\dagger}_{\mathrm{max}}}$. 
\end{thm} 
Here $\Hcheck_A\brackets{\partial M, E}$ is the hybrid Sobolev space (\cref{DefHhatHcheck}) which behaves like $\Hsp^{\slfrac{1}{2}}\brackets{\partial M,E}$ on one side of the spectrum of~$A$ and like $\Hsp^{\slfrac{-1}{2}}\brackets{\partial M,E}$ on the other side of the spectrum of~$A$, and 
\begin{equation}
  \pairing{\sigma_\Dirac\brackets{\tau}\placeholder}{\placeholder}
  \colon
  \Hcheck_A\brackets{\partial M,E}
  \times\Hcheck_{\tilde{A}}\brackets{\partial M,F}
  \To{}\A
\end{equation}
is the perfect pairing induced by $\scalarproduct{\placeholder}{\placeholder}_{\Ltwo}$ (see \cref{DefPerfectPairing}, \cref{LemPerfectPairing} and \cref{LemGreensformulaExtension}~(\ref{LemGreensformulaExtension1})). Here~$\tilde{A}$ is an adapted boundary operator for the formal adjoint of~$\Dirac$. The proof of \cref{ThmRestrictionMap} is completed in \cref{lem:surjective-bounded-extension-kernel-Dmin} and \cref{LemGreensformulaExtension}. 
\begin{rem} \label{rem:A-must-be-self-adjoint-regular}
  We assume in \cref{setup:general} that~$E$ is either a bundle of finitely generated projective Hilbert $\A$-modules or, when~$\A=\C$, a bundle of Hilbert spaces. We focus on these two cases since we need that the $\Ltwo$-closure of a boundary operator~$A$ adapted to~$\Dirac$ is self-adjoint and regular (see \cref{ThmSelfAdRegularNoBoundary}) in order to have the functional calculus as in \cref{PropFunctionalCalculus} available. We are mostly interested in the case where~$E$ is a bundle of finitely generated projective Hilbert $\A$-modules. However, the case where $\A=\C$ and~$E$ is a bundle of Hilbert spaces is crucial in the proof of \cref{thm:self-adjoint-regular-boundary}. There we use a localization principle, as in \cite{Ebert2016}, to show that for a suitable boundary condition the induced closed unbounded operator is self-adjoint and regular.
\end{rem}
\subsection{Boundary symmetric differential operators} \label{SubSecBoundarySymmetricDiffOp}
We fix the following setup. 
\begin{setup} \label{setup:collar}
  Let~$T$ be a smooth inward-pointing vector field along~$\partial M$, and let~$\tau$ be the covector field along~$\partial M$ associated to the normalized normal component of~$T$. We fix a neighborhood~$U$ of~$\partial M$ in~$M$ together with a constant $r\in\brackets{0,1}$ and \textit{adapted} coordinates $\Psi=\brackets{\psi,t}\colon U \to Z_{[0,r)}\coloneqq \partial M \times [0,r)$, i.e.\
  \begin{equation}
    \begin{split}
      &\partial M=t^{-1}\brackets{0},\qquad 
      \restrict{\psi}{\partial M}=\id_{\partial M},\qquad 
      \mathd\Psi\brackets{T}=\tau\brackets{T}\,\partial_t,\\ 
      &\tau=\mathd t\text{ along }\partial M,\text{ and}\qquad 
      \Psi_*\brackets{\mathd\mathrm{vol}_g}=\mathd\mathrm{vol}_{g_{\partial M}}\otimes\mathd t.
    \end{split}
  \end{equation}
  \cite[see][Lemma 2.4]{Baer2012}. We use parallel transport along the $\A$-linear metric connection on~$E$, and obtain an identification of~$E$ restricted to~$Z_{[0,r)}$ with the pullback of~$\restrict{E}{\partial M}$ along the projection $\pr_1\colon Z_{[0,r)}\to \partial M$ as Hilbert $\A$-module bundles. We make the analogous identification for~$F$. \par
  Shrinking~$r$ if necessary, we assume that~$\Psi$ is the restriction of an adapted collar chart $\widetilde\Psi\colon\widetilde U\to \partial M\times[0,\widetilde r)$ for some~$\widetilde r>r$. We set $Z_{[0,r]}\coloneqq\partial M\times[0,r]$ and view it as a closed sub-collar of~$M$.
\end{setup} 
\begin{prop}[Normal form] \label{PropNormalForm}
  Suppose~$\Dirac$ is boundary symmetric with respect to~$T$. Then there exist $r\in \brackets{0,1}$, a formally self-adjoint elliptic $\A$-linear differential operator~$A$ of first order,
  \begin{equation} 
    A \colon \Cinfty\brackets{\partial M, E} \To{} \Cinfty\brackets{\partial M, E},
  \end{equation}
  and a family of $\A$-linear differential operators~$R_t$ of order~$\leq\!1$ depending smoothly on $t\in [0,r)$,
  \begin{equation}
    R_t\colon \Cinfty\brackets{\partial M, E} \To{} \Cinfty\brackets{\partial M, E},
  \end{equation}
  such that~$R_0$ is of zero order and the following statements hold: 
  \begin{enumerate}
    \item \label{PropNormalForm1}
      The $\A$-linear differential operator~$\Dirac$ is elliptic on the collar~$Z_{[0,r)}$ and takes the form
      \begin{equation} \label{EqNormalFormD}
        \Dirac=\sigma_{\Dirac}\brackets{\mathd t}\brackets{\partial_t+A+R_t}
      \end{equation}
      with respect to the adapted coordinates $\Psi=\brackets{\psi,t}$.
    \item \label{PropNormalForm2}
      For every $k\in \N_0$, there exist constants~$c,C$ such that 
      \begin{align} \label{EqEstimateRt}
        &\abs{R_t \phi}^2_{\Hsp^k\brackets{\partial M}}\leq c \brackets[\big]{t^2\abs{A\phi}^2_{\Hsp^k\brackets{\partial M}}+\abs{\phi}^2_{\Hsp^k\brackets{\partial M}}} \quad \text{and}\\ \label{EqEstimateD0}
        &C^{-1} \abs{u}^2_{\Dirac_0,\Hsp^k}\leq \abs{u}^2_{\Dirac,\Hsp^k} \leq C \abs{u}^2_{\Dirac_0,\Hsp^k}, 
      \end{align}
      for all $t \in [0,r)$, all $\phi \in \Cinfty\brackets{\partial M, E}$ and all $u\in \Ccinfty\brackets{Z_{[0,r)}, E}$. Here $\abs{\placeholder}_{\Dirac,\Hsp^k}$ and $\abs{\placeholder}_{\Dirac_0,\Hsp^k}$ are defined as in \cref{DefDomDmaxHk}, and $\Dirac_0\coloneqq \sigma_\Dirac\brackets{\tau}\brackets{\partial_t+A}$.
    \end{enumerate}
\end{prop}
\begin{proof}
  Since~$\Dirac$ is boundary symmetric, the principal symbol is invertible along the boundary of~$M$ and therefore also on the collar~$Z_{[0,r)}$, hence $\Dirac$ is elliptic on~$Z_{[0,r)}$ (for~$r$ sufficiently small). We fix an elliptic first-order $\A$-linear differential operator $A\colon \Cinfty\brackets{\partial M, E}\to \Cinfty\brackets{\partial M,E}$ with principal symbol given by 
  \begin{equation} \label{EqPrincipleSymbolA}
    \restrict{\sigma_A\brackets{\xi}}{x}=\restrict{\sigma_{\Dirac}\brackets{\tau}}{x}^{-1}\comp \restrict{\sigma_{\Dirac}\brackets{\xi}}{x}
  \end{equation}
  for all $\xi\in T^*_x\partial M\cong \set{\eta\in T^*_xM\given \eta\brackets{T}=0}$ and all $x\in \partial M$. Since the principal symbol of~$A$ in \cref{EqPrincipleSymbolA} is skew-Hermitian (see \cref{DefBoundarySymmetric}), we can choose~$A$ to be formally self-adjoint. As in the proof of \cite[Lemma 4.1]{Baer2012} there exists a family of $\A$-linear differential operators $R_t\colon \Cinfty\brackets{\partial M,E}\to \Cinfty\brackets{\partial M,E}$ of order~$\leq\!1$ which depends smoothly on $t\in [0,r)$, with $R_0$ of order zero, such that~$\Dirac$ takes the normal form given in \cref{EqNormalFormD}.\medbreak 
  It remains to show the estimates in \cref{EqEstimateRt} and~(\ref{EqEstimateD0}). We fix some $k\in \N_0$ and start with \cref{EqEstimateRt}. Since the family~$R_t$ depends smoothly on $t\in [0,r)$, we can write $R_t=t\widetilde{R}_t+R_0$ for a suitable family of $\A$-linear differential operators~$\widetilde{R}_t$ of order~$\leq\!1$ depending smoothly on~$t\in [0,r)$. Note that the operator norm of $\widetilde{R}_t$, considered as an operator from $\Hsp^{k+1}\brackets{\partial M,E}\to \Hsp^k\brackets{\partial M,E}$, is uniformly bounded in~$t\in [0,r)$. Using the uniform bounds for~$\widetilde{R}_t$ and the $\A$-valued elliptic estimate in \cref{rem:interior-elliptic-regularity-A-valued} for~$A$ on the closed manifold~$\partial M$, we obtain
  \begin{equation}
    \abs{R_t \phi}^2_{\Hsp^k}
    \lesssim t^2\, \abs{\widetilde{R}_t\phi }^2_{\Hsp^{k}\brackets{\partial M}}+\abs{\phi }^2_{\Hsp^{k}\brackets{\partial M}}
    \lesssim t^2\, \abs{\phi}_{\Hsp^{k+1}\brackets{\partial M}}^2 + \abs{\phi }^2_{\Hsp^{k}\brackets{\partial M}}
    \lesssim t^2\, \abs{A\phi}_{\Hsp^{k}\brackets{\partial M}}^2 + \abs{\phi }^2_{\Hsp^{k}\brackets{\partial M}}
  \end{equation}
  for all $\phi \in \Cinfty\brackets{\partial M,E}$ and all $t\in [0,r)$. Here $\lesssim$ denotes $\leq$ modulo a constant independent of~$t$ and independent of the smooth section~$\phi$. \medbreak
  Next we prove the estimates in \cref{EqEstimateD0} for $k=0$. By the normal form of~$\Dirac$ in \cref{EqNormalFormD} and the definition of~$\Dirac_0$, we have
  \begin{equation} \label{EqProofDoEstimate0}
    \Dirac-\sigma_\Dirac \brackets{\mathd t}\sigma_\Dirac\brackets{\tau}^{-1}\Dirac_0=\sigma_\Dirac\brackets{\mathd t}R_t.
  \end{equation}
  We fix a smooth section~$u\in \Ccinfty\brackets{Z_{[0,r)},E}$, denote its restriction to~$\partial M \times \set{t}$ by~$u_t$, and denote by~$\lesssim$ the inequality~$\leq$ modulo a constant which is independent of~$u$ and~$r$. Since $\sigma_\Dirac \brackets{\mathd t}$ is a zero-order differential operator, we obtain
  \begin{equation} \label{EqProofDoEstimate1}
    \begin{split}
      \abs{\sigma_\Dirac\brackets{\mathd t}R_t u}^2_{\Ltwo\brackets{Z_{[0,r)}}} 
      \lesssim \int_0^r \abs{R_t u_t}_{\Ltwo\brackets{\partial M}}^2 \intmathd t
      \lesssim \int_0^r \abs{A\brackets{tu_t}}_{\Ltwo\brackets{\partial M}}^2 \intmathd t +\abs{u}^2_{\Ltwo\brackets{Z_{[0,r)}}}.
    \end{split}
  \end{equation} 
  Here we used in the last step \cref{EqEstimateRt} for $k=0$. Next, we investigate the first term in \cref{EqProofDoEstimate1}. Note that for every $v\in \Cinfty\brackets{Z_{[0,r)},E}$ 
  \begin{equation} \label{EqProofDoEstimate2}
    \begin{split}
      \abs[\big]{\brackets{\partial_t+A}v_t}_{\Ltwo\brackets{\partial M}}^2
      &=\scalarproduct[\big]{\brackets{\partial_t+A}v_t}{\brackets{\partial_t+A}v_t}_{\Ltwo\brackets{\partial M}}\\
      &=\abs{\partial_t v_t}_{\Ltwo\brackets{\partial M}}^2+\abs{Av_t}_{\Ltwo\brackets{\partial M}}^2+\partial_t\scalarproduct{A v_t}{v_t}_{\Ltwo\brackets{\partial M}}
    \end{split}
  \end{equation}
  for all $t\in [0,r)$ with $v_t$ the restriction of~$v$ to $\partial M \times \set{t}$. Here we used $\partial_t\scalarproduct{Av_t}{v_t}_{\Ltwo\brackets{\partial M}}=\scalarproduct{\partial_tv_t}{Av_t}_{\Ltwo\brackets{\partial M}}+\scalarproduct{Av_t}{\partial_tv_t}_{\Ltwo\brackets{\partial M}}$ since~$A$ and~$\partial_t$ commute and~$A$ is formally self-adjoint. Inserting $v=tu$ into \cref{EqProofDoEstimate2} and integrating over~$t\in [0,r)$ yields
  \begin{equation} \label{EqProofDoEstimate3}
    \begin{split}
      \int_0^r \abs{A\brackets{tu_t}}_{\Ltwo\brackets{\partial M}}^2 \intmathd t
      &\leq \abs{\brackets{\partial_t+A}\brackets{tu}}_{\Ltwo\brackets{Z_{[0,r)}}}^2 \\
      &\lesssim \abs{t \brackets{\partial_t+A}u}_{\Ltwo\brackets{Z_{[0,r)}}}^2+\abs{u}_{\Ltwo\brackets{Z_{[0,r)}}}^2\\
      &\lesssim \abs{t \Dirac_0u}_{\Ltwo\brackets{Z_{[0,r)}}}^2\!+\!\abs{tu}_{\Ltwo\brackets{Z_{[0,r)}}}^2\!+\!\abs{u}_{\Ltwo\brackets{Z_{[0,r)}}}^2.
    \end{split}
  \end{equation}
  In the first step we used that~$tu$ is compactly supported in $Z_{[0,r)}$ and vanishes at the boundary. Therefore, the integral over $t\in [0,r)$ of the last term in \cref{EqProofDoEstimate2} vanishes. In the last step, we replace $\partial_t+A$ by $\sigma_\Dirac\brackets{\tau}^{-1} \Dirac_0$ and use that~$\sigma_\Dirac\brackets{\tau}^{-1}$ has zero order and commutes with~$t$. \medbreak
  Putting together \cref{EqProofDoEstimate0}, (\ref{EqProofDoEstimate1}) and~(\ref{EqProofDoEstimate3}), we obtain
  \begin{equation} \label{EqProofDoEstimate4}
    \abs[\big]{\Dirac u-\sigma_\Dirac \brackets{\mathd t}\sigma_\Dirac\brackets{\tau}^{-1}\Dirac_0 u}_{\Ltwo}^2
    \lesssim \abs{t \Dirac_0u}_{\Ltwo}^2+\abs{tu}_{\Ltwo}^2+\abs{u}_{\Ltwo}^2.
  \end{equation}
  Since~$r\leq 1$, \cref{EqProofDoEstimate4} yields 
  \begin{equation}
    \abs{u}_{\Dirac}^2
    \lesssim \abs[\big]{\brackets[\big]{\Dirac-\sigma_\Dirac \brackets{\mathd t}\sigma_\Dirac\brackets{\tau}^{-1}\Dirac_0} u}^2_{\Ltwo}+\abs[\big]{\sigma_\Dirac \brackets{\mathd t}\sigma_\Dirac\brackets{\tau}^{-1}\Dirac_0 u}^2_{\Ltwo}+\abs{u}^2_{\Ltwo}
    \lesssim \abs{u}_{\Dirac_0}^2
  \end{equation}
  and the second estimate in \cref{EqEstimateD0} is proved for~$k=0$. Moreover, by \cref{EqProofDoEstimate4}, there exist constants~$C_1,C_2,C_3$, which are independent of~$u$ and~$r$, such that
  \begin{equation} \label{EqProofDoEstimate5}
    \begin{split}
      \Ltwoabs{\Dirac_0 u}^2 
      \leq C_1\abs[\big]{\sigma_\Dirac \brackets{\mathd t}\sigma_\Dirac\brackets{\tau}^{-1}\Dirac_0 u}^2_{\Ltwo}
      &\leq C_2\, \abs[\big]{\brackets[\big]{\Dirac-\sigma_\Dirac \brackets{\mathd t}\sigma_\Dirac\brackets{\tau}^{-1}\Dirac_0}u}^2_{\Ltwo}\!+\! C_2\,\Ltwoabs{\Dirac u}^2\\
      &\leq C_3\brackets[\big]{r^2\Ltwoabs{\Dirac_0 u}^2+\Ltwoabs{\Dirac u}^2+\Ltwoabs{u}^2}.
    \end{split}
  \end{equation}
  For $r\in (0,1)$ such that $C_3^{-1}-r^2>0$, we obtain by reordering the terms in \cref{EqProofDoEstimate5} 
  \begin{equation}
    \brackets{C_3^{-1}-r^2}\Ltwoabs{\Dirac_0u}^2\leq \brackets[\big]{\Ltwoabs{\Dirac u}^2+\Ltwoabs{u}^2}
  \end{equation}
  for all~$u\in \Ccinfty\brackets{Z_{[0,r)},E}$. This proves the estimate in \cref{EqEstimateD0} for~$k=0$. \medbreak
  The estimates in \cref{EqEstimateD0} for higher Sobolev graph norms on~$Z_{[0,r)}$ follow by induction on~$k$, using a partition of unity and commuting~$\Dirac_0$ and~$\Dirac$ with covariant derivatives in all collar directions, including the normal direction. At each induction step~$k\geq1$, these commutators have order at most one, so their $\A$-valued squared $\Hsp^{k-1}$-norms are bounded by a constant times $\abs{u}_{\Hsp^k}^2$, which is already controlled by the corresponding squared graph norm. This concludes the estimate in \cref{EqEstimateD0} and the proposition is proved.
\end{proof}
\begin{defi} \label{DefAdaptedBoundaryOperator}
  Let~$\Dirac$ be boundary symmetric with respect to~$T$. We call a differential operator~$A$ as in \cref{PropNormalForm} \textit{adapted} to~$\Dirac$ and say it is an \textit{adapted boundary operator} for~$\Dirac$.
\end{defi}
\begin{ex}[Dirac-type operators] \label{ex:Diractyp-operator}
  We say that the first-order differential operator~$\Dirac$ is of \textit{Dirac type} \cite[see][Example~4.3~(a)]{Baer2012} if its principal symbol satisfies the Clifford relations 
  \begin{equation}
    \begin{split}
      \sigma_\Dirac\brackets{\xi}^\dagger \sigma_\Dirac\brackets{\eta}+\sigma_\Dirac\brackets{\eta}^\dagger \sigma_\Dirac\brackets{\xi}=2\scalarproduct{\eta}{\xi} \quad \text{and} \quad 
      \sigma_\Dirac\brackets{\xi} \sigma_\Dirac\brackets{\eta}^\dagger+\sigma_\Dirac\brackets{\eta} \sigma_\Dirac\brackets{\xi}^\dagger=2\scalarproduct{\eta}{\xi}
    \end{split}
  \end{equation}
  for all $x\in M$ and all $\xi,\eta\in T^*_xM$. Dirac-type operators are boundary symmetric with respect to the interior normal vector field~$T$ along the boundary of~$M$. If~$\Dirac$ is formally self-adjoint and of Dirac type, then there exists an adapted boundary operator which anti-commutes with $\sigma_\Dirac\brackets{\tau}$ \cite[Lemma~3.2]{Baer2016}. This will be useful when we study the Atiyah--Patodi--Singer boundary condition in \cref{subsec:APS-bc}. A rich class of Dirac-type operators is given by Dirac operators induced by some $\A$-linear Dirac bundle \cite[cf.][Definition~2.1]{Tony2025a}. An example is the $\ComplexCl$-linear spin Dirac operator twisted by the Mishchenko--Fomenko bundle of a connected spin manifold \cite[cf.][Section~2]{Tony2025b}.
\end{ex}
\subsection{Hybrid Sobolev spaces and perfect pairings} \label{SubSecHybridSobolevSpaces}
We fix the identifications in a collar neighborhood of the boundary of~$M$ as in \cref{setup:collar}, suppose that~$\Dirac$ is boundary symmetric with respect to~$T$ and fix a first-order elliptic differential operator~$A$ adapted to~$\Dirac$. Moreover, we fix a smooth function $\check{f}\colon \R \to \R_{>0}$ such that 
\begin{equation} \label{EqChoicefCheckHat}
  \check{f}\brackets{x}=
  \begin{cases}
    \abs{x}                     & \text{for }   x\leq  -1 \\
    \frac{1}{x}           & \text{for }   x\geq  1
  \end{cases}
\end{equation}
for all $x\in \R$, and define $\hat{f} \colon \R \to \R_{>0}$ via $\hat{f}\brackets{x}\coloneqq \check{f}\brackets{-x}$.
\begin{defi}[Hybrid Sobolev spaces] \label{DefHhatHcheck}
  For~$k\in \Z$, we define the Hilbert $\A$-modules $\Hcheck^k_A\brackets{\partial M, E}$ and $\Hhat^k_A\brackets{\partial M,E}$ as the completions of the pre-Hilbert $\A$-module $\Cinfty\brackets{\partial M,E}$ equipped with the $\A$-valued inner products
  \begin{equation} \label{EqDefHhatHcheckAValuedScalarpoduct}
    \begin{split}
      &\scalarproduct{u}{v}_{\Hcheck^k_A}\coloneqq \scalarproduct[\big]{\check{f}\brackets{A}u}{v}_{\Hsp^k}=\Ltwoscalarproduct[\big]{\brackets{1+A^2}^k\check{f}\brackets{A}u}{v} \quad \text{and}\\
      &\scalarproduct{u}{v}_{\Hhat^k_A}\coloneqq \scalarproduct[\big]{\hat{f}\brackets{A}u}{v}_{\Hsp^k}= \Ltwoscalarproduct[\big]{\brackets{1+A^2}^k\hat{f}\brackets{A}u}{v},
    \end{split}
  \end{equation}
  respectively. Moreover, we define $\Hcheck_A\brackets{\partial M,E}\coloneqq \Hcheck^0_A\brackets{\partial M,E}$ and $\Hhat_A\brackets{\partial M,E}\coloneqq \Hhat^0_A\brackets{\partial M,E}$. 
\end{defi}
\begin{rem}
  The inner products in \cref{EqDefHhatHcheckAValuedScalarpoduct} are well-defined by the considerations in \cref{eq:polynomial_growth} in \cref{rem:fractional-Sobolev-spaces}. 
\end{rem}
\begin{rem} \label{RemHybridSobolevSpcaesInclusions}
  For~$k=0$, the hybrid Sobolev spaces generalize the spaces~$\Hcheck$ and~$\Hhat$ of \textcite[Section~5]{Baer2012}. For a fixed~$k\in \Z$, there exist constants~$C_1,C_2$ such that
  \begin{equation}
    C_1 \brackets{1+x^2}^{k-\slfrac{1}{2}}\leq 
    \left\{
      \begin{aligned}
        &\brackets{1+x^2}^k \check{f}\brackets{x} \\
        &\brackets{1+x^2}^k \\
        &\brackets{1+x^2}^k \hat{f}\brackets{x} 
      \end{aligned}
    \right\}
    \leq C_2 \brackets{1+x^2}^{k+\slfrac{1}{2}}
  \end{equation}
  for all~$x\in \R$. We obtain by the properties of the functional calculus in \cref{PropFunctionalCalculus} the following continuous embeddings for all $k\in \Z$:
  \begin{equation}
      \begin{tikzcd}[column sep=3em, row sep=0.3em]
        &\Hcheck^k_A\brackets{\partial M,E} \arrow[dr, hookleftarrow, start anchor=east, end anchor=north west]&&               \\
        \dots \quad \Hsp^{k-\slfrac{1}{2}}\brackets{\partial M,E}
          \arrow[ur, hookleftarrow, start anchor=north east, end anchor=west] 
          \arrow[r, hookleftarrow, start anchor=east] 
          \arrow[dr, hookleftarrow, start anchor=south east, end anchor=west]
        &\Hsp^k\brackets{\partial M,E} \arrow[r, hookleftarrow, start anchor=east, end anchor=west]
        &\Hsp^{k+\slfrac{1}{2}}\brackets{\partial M,E} \quad \dots&\\
        &\Hhat^k_A\brackets{\partial M,E} \arrow[ur, hookleftarrow, start anchor=east, end anchor=south west]&&         
      \end{tikzcd}
  \end{equation}
  Moreover, we have for every $k\in \Z$ as subspaces of $\Hsp^{k-\slfrac{1}{2}}\brackets{\partial M,E}$
  \begin{equation} \label{eq:hybrid-intersection}
    \Hcheck_A^k\brackets{\partial M,E}\cap\Hhat_A^k\brackets{\partial M,E}=\Hsp^{k+\slfrac{1}{2}}\brackets{\partial M,E}.
  \end{equation}
\end{rem}
\begin{lem} \label{LemHhatIndependentOfA}
  The equivalence classes of the norms induced by the $\A$-valued inner products $\scalarproduct{\placeholder}{\placeholder}_{\Hcheck^k_A}$ and $\scalarproduct{\placeholder}{\placeholder}_{\Hhat^k_A}$ in \cref{EqDefHhatHcheckAValuedScalarpoduct} are independent of the choice of the function~$\check{f}$.
\end{lem}
\begin{proof}
  Fix some~$k\in \Z$ and let $\check{g}\colon \R\to \R_{>0}$ be a smooth function satisfying \cref{EqChoicefCheckHat}. Since $\check{f}=\check{g}$ on $\R\setminus \brackets{-1,1}$, and $\check{g}$ is pointwise strictly positive, there exists a constant~$C$ such that $\check{f}\leq C \check{g}$. By the properties of the functional calculus in \cref{PropFunctionalCalculus}, we obtain
  \begin{equation}
    \Anorm[\big]{\Ltwoscalarproduct[\big]{\brackets{1+A^2}^k\check{f}\brackets{A}u}{u}}
    \leq C \Anorm[\big]{\Ltwoscalarproduct[\big]{\brackets{1+A^2}^k\check{g}\brackets{A}u}{u}}
  \end{equation}
  for all $u\in \Cinfty\brackets{\partial M, E}$. By the same considerations, we obtain the corresponding estimate in the other direction and both estimates for the $\Hhat^k_A$-norm.
\end{proof}
\begin{defi} \label{DefPerfectPairing}
  Let $\mathcal{H}_1$ and $\mathcal{H}_2$ be two Hilbert $\A$-modules and $\pairing{\placeholder}{\placeholder}\colon \mathcal{H}_1\times \mathcal{H}_2 \to \A$ a bi-additive map such that $\pairing{u}{va}=\pairing{u}{v}a$ and $\pairing{ua}{v}=a^*\pairing{u}{v}$ for all $u\in \mathcal{H}_1$, $v\in \mathcal{H}_2$ and all $a\in \A$. We call $\pairing{\placeholder}{\placeholder}$ a \textit{perfect pairing} if there exist constants $C_1,C_2$ and $C_3$ such that
  \begin{enumerate}
    \item[(\mylabel{DefPerfectPairingEq1}{1})] $\displaystyle \Anorm{\pairing{u}{v}}\leq C_1 \norm{u}_{\mathcal{H}_1} \norm{v}_{\mathcal{H}_2}$,
    \item[(\mylabel{DefPerfectPairingEq2}{2})] 
      $\displaystyle \norm{u}_{\mathcal{H}_1}\leq C_2\sup_{w\in \mathcal{H}_2\setminus\set{0}} \frac{\Anorm{\pairing{u}{w}}}{\norm{w}_{\mathcal{H}_2}}$
      \hspace{0.2cm}and\hspace{0.2cm}
      $\displaystyle \norm{v}_{\mathcal{H}_2}\leq C_3\sup_{w\in \mathcal{H}_1\setminus\set{0}} \frac{\Anorm{\pairing{w}{v}}}{\norm{w}_{\mathcal{H}_1}}$
  \end{enumerate}
  for all $u\in \mathcal{H}_1$ and all $v\in \mathcal{H}_2$. 
\end{defi}
\begin{lem} \label{LemPerfectPairing}
      For every $k\in \Z$, the $\A$-valued inner product $\scalarproduct{\placeholder}{\placeholder}_{\Hsp^k}$ induces a perfect pairing
      \begin{equation}
        \pairing{\placeholder}{\placeholder}_k\colon \Hhat^k_A\brackets{\partial M,E} \times \Hcheck^k_A\brackets{\partial M,E} \To{} \A.
      \end{equation}
      %
\end{lem}
\begin{proof}
  Fix~$k\in \Z$ and let~$g_0,g\colon \R \to \R$ be compactly supported smooth functions such that $\restrict{g_0}{\sqbrackets{-1,1}}\equiv 1$ and $\check{f}\hat{f}\equiv \brackets{1+g}^2$. Note that such a function~$g$ exists by the choice of the functions~$\hat{f}$ and~$\check{f}$ and moreover
  the support of~$g$ is contained in $\sqbrackets{-1,1}$. We fix arbitrary $u,v\in \Cinfty\brackets{\partial M,E}$ and obtain
  \begin{equation} \label{EqProofPerfectPairingHatCheck1}
  \begin{split}
    \Anorm{\scalarproduct{u}{v}_{\Hsp^k}}
    &=\Anorm{\scalarproduct{\brackets{\hat{f}^{\slfrac{1}{2}}\brackets{A} \check{f}^{\slfrac{1}{2}}\brackets{A}-g\brackets{A}}u}{v}_{\Hsp^k}} \\
    &\leq \Anorm{\scalarproduct{\hat{f}^{\slfrac{1}{2}}\brackets{A}u}{\check{f}^{\slfrac{1}{2}}\brackets{A}v}_{\Hsp^k}}+\Anorm[\Big]{\scalarproduct[\Big]{g\brackets{A}u}{g_0\brackets{A}v}_{\Hsp^k}} \\
    &\leq \norm[\big]{\hat{f}^{\slfrac{1}{2}}\brackets{A}u}_{\Hsp^k} \norm[\big]{\check{f}^{\slfrac{1}{2}}\brackets{A}v}_{\Hsp^k}+\norm{g\brackets{A}u}_{\Hsp^k} \norm{g_0\brackets{A}v}_{\Hsp^k}\\
    &=\norm{u}_{\Hhat_A^k} \norm{v}_{\Hcheck_A^k}+\norm{g\brackets{A}u}_{\Hsp^k} \norm{g_0\brackets{A}v}_{\Hsp^k}.
  \end{split}
\end{equation}
  Here we used in the first step $\check{f}\hat{f}\equiv (1+g)^2$, in the second step \cref{EqFractionalInnerProduct}, the triangle inequality,
$\restrict{g_0}{\sqbrackets{-1,1}}\equiv1$ and $\supp\brackets{g}\subseteq \sqbrackets{-1,1}$, in the third step the Cauchy--Schwarz inequality in the Hilbert $\A$-module $\Hsp^k\brackets{\partial M, E}$, and in the last step that $\check{f}^{\slfrac{1}{2}}\brackets{A}$ and $\hat{f}^{\slfrac{1}{2}}\brackets{A}$ are self-adjoint (\cref{PropFunctionalCalculus}) and commute with $\brackets{1+A^2}^k$. Since~$g$ and~$g_0$ are compactly supported, and~$\hat{f}$ and~$\check{f}$ are pointwise strictly positive, there exists a constant~$C$ such that $g^2\leq C\hat{f} $ and $g_0^2\leq C\check{f}$. We obtain
  \begin{equation} \label{EqProofPerfectPairingHatCheck2}
  \begin{split}
    \norm{g\brackets{A}u}_{\Hsp^k}^2 \norm{g_0\brackets{A}v}_{\Hsp^k}^2
    &=\Anorm{\scalarproduct{g^2\brackets{A}u}{u}_{\Hsp^k}} \Anorm{\scalarproduct{g_0^2\brackets{A}v}{v}_{\Hsp^k}} \\
    &\leq C^2 \Anorm[\big]{\scalarproduct[\big]{\hat{f}\brackets{A}u}{u}_{\Hsp^k}} \Anorm[\big]{\scalarproduct[\big]{\check{f}\brackets{A}v}{v}_{\Hsp^k}} \\
    &= C^2 \norm{u}_{\Hhat^k_A}^2 \norm{v}_{\Hcheck^k_A}^2, 
  \end{split}
\end{equation}
  which, together with \cref{EqProofPerfectPairingHatCheck1}, yields
  \begin{equation} \label{EqProofPerfectPairingHatCheck3}
    \Anorm{\scalarproduct{u}{v}_{\Hsp^k}}
    \leq\brackets{1+C} \norm{u}_{\Hhat^k_A} \norm{v}_{\Hcheck^k_A}.
  \end{equation}
  Since the constant~$C$ is independent of the sections~$u$ and~$v$, we obtain that the $\A$-valued $\Hsp^k$-inner product extends to a bi-additive map
  \begin{equation} 
    \pairing{\placeholder}{\placeholder}_k\colon \Hhat^k_A\brackets{\partial M,E}\times \Hcheck^k_A\brackets{\partial M,E} \To{} \A
  \end{equation}
  which is $\A$-antilinear in the first factor, $\A$-linear in the second factor and satisfies inequality~(\ref{DefPerfectPairingEq1}) in \cref{DefPerfectPairing}. It remains to show the estimates in~(\ref{DefPerfectPairingEq2}) in \cref{DefPerfectPairing}. The proofs of the two estimates are similar, so we show that there exists a constant~$C_2$ such that 
  \begin{equation} \label{EqProofPerfectPairingHatCheckHaveToShow}
  \norm{u}_{\Hhat^k_A}\leq C_2\sup \set[\Bigg]{\frac{\Anorm{\pairing{u}{w}_k}}{\norm{w}_{\Hcheck^k_A}} \given w\in \Hcheck^k_A\brackets{\partial M,E}\setminus\set{0}}
\end{equation}
for all $u\in \Hhat^k_A\brackets{\partial M,E}$. We fix an arbitrary non-trivial $u\in \Cinfty\brackets{\partial M,E}$ and define $v\coloneqq \hat{f}\brackets{A}u$. By the choice of~$v$ and the definition of the $\Hhat^k_A$-norm, we obtain
\begin{equation} \label{EqProofPerfectPairingHatCheck4}
  \Anorm{\scalarproduct{u}{v}_{\Hsp^k}}=\Anorm[\big]{\scalarproduct[\big]{u}{\hat{f}\brackets{A}u}_{\Hsp^k}}=\norm{u}_{\Hhat^k_A}^2.
\end{equation}
Moreover, since the function~$g$ is compactly supported, there exists a constant~$C$ such that $\hat{f}\check{f}=(1+g)^2\leq 1+C$, and we obtain
\begin{equation} \label{EqProofPerfectPairingHatCheck5}
  \begin{split}
    \norm{v}_{\Hcheck^k_A}^2
    =\Anorm[\big]{\scalarproduct[\big]{\check{f}\brackets{A}\hat{f}^2\brackets{A}u}{u}_{\Hsp^k}}
    &\leq \brackets{1+C}\norm{u}_{\Hhat^k_A}^2.
  \end{split}
\end{equation}
Combining \cref{EqProofPerfectPairingHatCheck4} with \cref{EqProofPerfectPairingHatCheck5} yields
\begin{equation}
  \norm{u}_{\Hhat^k_A} \leq \brackets{1+C}^{\slfrac{1}{2}} \frac{\Anorm{\pairing{u}{v}_k}}{\norm{v}_{\Hcheck^k_A}}
  \leq \brackets{1+C}^{\slfrac{1}{2}} \sup \set[\Bigg]{\frac{\Anorm{\pairing{u}{w}_k}}{\norm{w}_{\Hcheck^k_A}} \given w\in \Hcheck^k_A\brackets{\partial M,E}\setminus\set{0}},
\end{equation}
  and the estimate in \cref{EqProofPerfectPairingHatCheckHaveToShow} is proved.
\end{proof}
\begin{rem} \label{rem:perfect_pairing_Hs}
  As in \cref{LemPerfectPairing}, the $\Ltwo$-inner product induces a perfect pairing $\Hsp^{s}\brackets{\partial M,E}\times \Hsp^{-s} \brackets{\partial M,E}\to \A$ for every $s\in \R$. 
\end{rem}
\subsection{The extension and the restriction map} \label{SubSecEmapRmap}
In this subsection, we prove \cref{ThmRestrictionMap}. As a main tool we use the extension map in \cref{DefExtensionMap}. For the higher regularity principle of right-elliptic boundary conditions in \cref{SubSecEllipticBoundaryConditionsRegularity} we need the hybrid Sobolev spaces for $k\geq 1$. We therefore also establish estimates for the norms of the higher hybrid Sobolev spaces~$\Hcheck_A^k\brackets{\partial M,E}$ even if this is not necessary for the proof of \cref{ThmRestrictionMap}. \medbreak
Let~$\Dirac$ be boundary symmetric, $Z_{[0,r)}$ a collar of the boundary together with the identifications in \cref{setup:collar} with $r>0$ sufficiently small such that \cref{PropNormalForm} holds, $A$ an adapted boundary operator for~$\Dirac$ as in \cref{DefAdaptedBoundaryOperator}, and~$\check{f}\colon \R\to \R$ a smooth function as in \cref{EqChoicefCheckHat}. 
Fix some smooth cutoff function $\chi\colon [0,r) \to \sqbrackets{0,1}$ satisfying
\begin{equation} \label{EqDefCutOffFunctionChi}
  \chi\brackets{t}=
  \begin{cases}
    1 & \text{for } t\leq \slfrac{r}{3} \\
    0 & \text{for } t\geq \slfrac{2r}{3}.
  \end{cases}
\end{equation}
We start with the definition of the extension map and study some of its properties. 
\begin{defi} \label{DefExtensionMap}
The \textit{extension map} is defined via
\begin{equation}
  \begin{split}
    \Emap\colon \Cinfty\brackets{\partial M, E} \To{} \Ccinfty\brackets{M, E}, \quad \brackets{\Emap \phi}\brackets{x,t} \coloneqq \chi \brackets{t} \brackets[\big]{e^{-t\abs{A}}\phi}\brackets{x} \in E_{\brackets{x,t}}.
  \end{split}
\end{equation}  
\end{defi}
Here $e^{-t\abs{A}}\phi$ is defined via the functional calculus for the self-adjoint and regular unbounded operator $A\colon \Hsp^1\brackets{\partial M,E}\to \Ltwo\brackets{\partial M,E}$ (see \cref{ThmSelfAdRegularNoBoundary} and \cref{PropFunctionalCalculus}). By the choice of the cutoff function~$\chi$ and the identification $\Psi\colon U \to Z_{[0,r)}$, we obtain that $\Emap \phi$ defines a smooth section of~$E$ compactly supported in~$Z_{[0,r)}$. Therefore, the extension map is well-defined and satisfies the following properties:
\begin{prop} \label{PropExtensionMapEstimatesExtension}
  Let $k\in \N_0$. There exist constants~$c$ and $C$ such that 
  \begin{enumerate}
    \item \label{PropExtensionMap1}
      $\norm{\Emap \phi}_{\Hsp^k\brackets{M}} \leq c \norm{\phi}_{\Hsp^{k-\slfrac{1}{2}}\brackets{\partial{M}}}$ and
    \item \label{PropExtensionMap2}
      $\norm{\Emap \phi}_{\Dirac, \Hsp^k} \leq C \norm{\phi}_{\Hcheck^k_A}$
  \end{enumerate}
  for all $\phi \in \Cinfty\brackets{\partial M, E}$. In particular, the extension map in \cref{DefExtensionMap} extends to bounded operators $\Hsp^{k-\slfrac{1}{2}}\brackets{\partial M, E} \to \Hsp^k\brackets{M,E}$ and
  \begin{equation}
    \Emap \colon \Hcheck^k_A\brackets{\partial M, E} \To{} \dom\brackets{\Dmax;k}.
  \end{equation}
\end{prop}
\begin{proof}
  Fix some $k\in \N_0$. We split the proof into three steps. In step~$(0)$, we show an estimate for the norm $\abs{u}_{\Hsp^k\brackets{Z_{[0,r]}}}$ in terms of $\abs{\placeholder}_{\Hsp^k\brackets{\partial M}}$ for smooth sections~$u$ on $Z_{[0,r]}$. In steps~(\ref{PropExtensionMap1}) and~(\ref{PropExtensionMap2}), we show the two estimates in the proposition.\medbreak
  \textit{Step~$(0)$.} For a fixed~$u\in \Cinfty\brackets{Z_{[0,r]},E}$, we have 
  \begin{equation} \label{EqProofIntformula1}
    \abs{u}^2_{\Hsp^k\brackets{Z_{[0,r]}}}
    =\sum_{\ell=0}^k \abs{\nabla^\ell u}^2_{\Ltwo\brackets{Z_{[0,r]}}}
    =\int_{Z_{[0,r]}} \sum_{\ell=0}^k \abs{\nabla^\ell u}_p^2 \intmathd p.
  \end{equation}
  For the following estimates, we use the product metric $\mathd t^2+g_{\partial M}$ on the collar, since the corresponding Sobolev norms are equivalent to those of the original metric on the fixed compact collar. For $p=(x,t)$, we choose a local orthonormal frame $e_1,\dots,e_{n-1}$ on~$\partial M$ synchronous at~$x$ and extend it independently of~$t$. Then $e_1,\dots,e_{n-1},\partial_t$ is a local orthonormal frame synchronous at~$p$. 
  We denote by $\alpha=\brackets{\alpha_1,\dots,\alpha_\ell}\in \set{e_1,\dots,e_{n-1},\partial_t}^\ell$ some multi-index, and define $\abs{\alpha}\coloneqq\ell$ and $\nabla^\alpha\coloneqq \nabla_{\alpha_1} \dots \nabla_{\alpha_\ell}$. We write~$\beta\in\set{e_1,\dots,e_{n-1}}^\ell$ for a tangential multi-index, with~$\abs{\beta}$ and~$\nabla^\beta$ defined analogously. There exist constants~$C_p'$ and~$C_p$, independent of the section~$u$, such that at the point~$p$
  \begin{equation} \label{EqProofIntformula2}
    \sum_{\ell=0}^k \abs{\nabla^\ell u}_p^2
    \leq C_p'\sum_{\abs{\alpha}\leq k} \abs{\nabla^\alpha u}_p^2
    \leq C_p \sum_{j=0}^k \sum_{\abs{\beta}\leq k-j} \abs[\big]{\nabla^\beta \partial_t^j u}^2_p.
  \end{equation}
  Here we change the order of the covariant derivatives in the term~$\nabla^\alpha$ and pick up some curvature terms of the bundle~$E$. These terms as well as their covariant derivatives can be bounded by a constant independent of the chosen local frame. Inserting \cref{EqProofIntformula2} into \cref{EqProofIntformula1} yields for $C_1\coloneqq \max_{p\in Z_{[0,r]}} C_p$ and suitable constants~$C_2$ and~$C_3$
  \begin{equation} \label{EqProofIntformula3}
    \begin{split}
      \abs{u}^2_{\Hsp^k\brackets{Z_{[0,r]}}}
      \leq C_1 \int_{Z_{[0,r)}} \sum_{j=0}^k \sum_{\abs{\beta}\leq k-j} \abs[\big]{\nabla^\beta \partial_t^j u}^2_p \intmathd p
      &\leq C_2\sum_{j=0}^k \int_0^r \abs[\big]{\brackets[\big]{\partial_t^j u}_t}^2_{\Hsp^{k-j}\brackets{\partial M}} \intmathd t\\
      &\leq C_3 \sum_{j=0}^k \sum_{\ell=0}^{k-j} \int_0^r \abs[\big]{\brackets[\big]{A^\ell\partial_t^j u}_t}^2_{\Ltwo\brackets{\partial M}} \intmathd t.
    \end{split}
  \end{equation}
  Here $\brackets{\placeholder}_t$ denotes the restriction of a smooth section on~$Z_{[0,r]}$ to the slice $\partial M\times \set{t}$. In the second step of \cref{EqProofIntformula3}, we used the identifications on the collar~$Z_{[0,r]}$ in \cref{setup:collar}, and in the last step the elliptic estimates in \cref{PropInteriorEllipticEstimate} for the elliptic differential operator~$A$. \medbreak
  \textit{Step~(\ref{PropExtensionMap1}).} Fix $\phi\in \Cinfty\brackets{\partial M,E}$. We obtain by the definition of the extension map in \cref{DefExtensionMap}, \cref{EqProofIntformula3} and $\partial_t^j e^{-t\abs{A}}=\brackets{-1}^j \abs{A}^j e^{-t\abs{A}}$
  \begin{equation} \label{EqProofIntformula4}
    \begin{split}
      \abs{\Emap \phi}^2_{\Hsp^k\brackets{M}} 
      \leq C_3' \abs[\big]{\chi\brackets{t} e^{-t\abs{A}}\phi}^2_{\Hsp^k\brackets{Z_{[0,r]}}} 
      &\leq C_3 \sum_{j=0}^k \sum_{\ell=0}^{k-j} \int_0^r \abs[\big]{A^\ell\partial_t^j e^{-t\abs{A}}\phi}^2_{\Ltwo\brackets{\partial M}} \intmathd t\\
      &\leq \brackets{k+1}\,C_3 \sum_{j=0}^k \int_0^r \scalarproduct[\big]{A^{2j} e^{-2t\abs{A}}\phi}{\phi}_{\Ltwo\brackets{\partial M}} \intmathd t
    \end{split}
  \end{equation}
  for suitable constants~$C_3'$ and~$C_3$ independent of~$\phi$. Here we also used that multiplication by~$\chi\brackets{t}$, followed by extension by zero, defines a bounded operator from $\Hsp^k\brackets{Z_{[0,r]},E}$ to $\Hsp^k\brackets{M,E}$, and that~$A$ is formally self-adjoint. Let~$C_4$ be a constant such that $\frac{x^{2j}}{2\abs{x}}\brackets{1-e^{-2r\abs{x}}} \leq C_4\brackets{1+x^2}^{k-\slfrac{1}{2}}$ for all $x\in \R$ and $j\in \set{0,\dots,k}$. Here and below, the factor $\frac{1-e^{-2r\abs{x}}}{2\abs{x}}$ is extended continuously to $x=0$ by the value~$r$. We obtain
  \begin{equation} \label{EqProofIntformula5}
    \begin{split}
      \int_0^r \scalarproduct[\big]{A^{2j} e^{-2t\abs{A}}\phi}{\phi}_{\Ltwo\brackets{\partial M}}\intmathd t
      &=\scalarproduct[\Big]{A^{2j} \int_0^r e^{-2t\abs{A}} \intmathd t \,\phi}{\phi}_{\Ltwo\brackets{\partial M}}\\
      &=\scalarproduct[\Big]{\frac{A^{2j}}{2\abs{A}}\brackets{1-e^{-2r\abs{A}}}\phi}{\phi}_{\Ltwo\brackets{\partial M}}\\
      &\leq C_4 \scalarproduct[\big]{\brackets{1+A^2}^{k-\slfrac{1}{2}}\phi}{\phi}_{\Ltwo\brackets{\partial M}}
    \end{split}
  \end{equation}
  for all $j\in \set{0,\dots,k}$. Here we used the properties of the functional calculus in \cref{PropFunctionalCalculus}. We insert \cref{EqProofIntformula5} into \cref{EqProofIntformula4} and obtain for $c^2\coloneqq \brackets{k+1}^2 C_3C_4$
  \begin{equation} \label{EqProofIntformula6}
    \abs{\Emap \phi}^2_{\Hsp^k\brackets{M}}\leq \brackets{k+1}^2\,C_3\,C_4 \scalarproduct[\big]{\brackets{1+A^2}^{k-\slfrac{1}{2}}\phi}{\phi}_{\Ltwo\brackets{\partial M}} = c^2 \abs{\phi}^2_{\Hsp^{k-\slfrac{1}{2}}\brackets{\partial M}}.
  \end{equation}
  The first estimate in the proposition follows by taking $\A$-norms and square roots in \cref{EqProofIntformula6}. \medbreak
  \textit{Step~(\ref{PropExtensionMap2}).} Fix $\phi\in \Cinfty\brackets{\partial M, E}$ and write $\lesssim$ for $\leq$ modulo a constant which is independent of the section~$\phi$. By \cref{PropNormalForm}~(\ref{PropNormalForm2}), we obtain
  \begin{equation} \label{EqProofIntformula7}
    \abs{\Emap\phi}^2_{\Dirac, \Hsp^k}\lesssim \abs{\Emap\phi}^2_{\Dirac_0, \Hsp^k}= \abs{\Dirac_0 \Emap \phi}_{\Hsp^k\brackets{M}}^2+\abs{\Emap \phi}_{\Hsp^k\brackets{M}}^2
  \end{equation}
  for $\Dirac_0=\sigma_\Dirac\brackets{\tau}\brackets{\partial_t+A}$. Moreover, we have by the definition of the extension map (see \cref{DefExtensionMap})
  \begin{equation} \label{EqProofIntformula8}
    \begin{split}
      \Dirac_0\brackets{\Emap \phi}
      &=\sigma_\Dirac\brackets{\tau}\brackets{\partial_t+A}\chi\brackets{t}e^{-t\abs{A}}\phi\\
      &=\chi\brackets{t}\sigma_\Dirac\brackets{\tau}\brackets{\partial_t+A}e^{-t\abs{A}}\phi+\chi'\brackets{t}\sigma_\Dirac\brackets{\tau} e^{-t\abs{A}}\phi.
    \end{split}
  \end{equation}
  Inserting \cref{EqProofIntformula8} into \cref{EqProofIntformula7} and using that multiplication by $\chi\brackets{t}\sigma_\Dirac\brackets{\tau}$ and $\chi'\brackets{t}\sigma_\Dirac\brackets{\tau}$, followed by extension by zero, defines bounded maps from $\Hsp^k\brackets{Z_{[0,r]},E}$ to $\Hsp^k\brackets{M,F}$ yields
  \begin{equation} \label{EqProofIntformula9}
    \abs{\Emap \phi}^2_{\Dirac, \Hsp^k}
    \lesssim \abs[\big]{\brackets{\partial_t+A}e^{-t\abs{A}}\phi}^2_{\Hsp^k\brackets{Z_{[0,r]}}}+\abs[\big]{e^{-t\abs{A}} \phi}^2_{\Hsp^k\brackets{Z_{[0,r]}}}.
  \end{equation}
  By the estimates in the proof of step~(1) and $\Hcheck^k_A\brackets{\partial M, E} \subseteq \Hsp^{k-\slfrac{1}{2}}\brackets{\partial M, E}$ (see \cref{RemHybridSobolevSpcaesInclusions}), the second term in \cref{EqProofIntformula9} can be estimated via
  \begin{equation} \label{EqProofIntformula10}
    \abs[\big]{e^{-t\abs{A}} \phi}^2_{\Hsp^k\brackets{Z_{[0,r]}}} 
    \lesssim \abs[\normalsize]{\phi}^2_{\Hsp^{k-\slfrac{1}{2}}\brackets{\partial M}}
    \lesssim \abs{\phi}_{\Hcheck^k_A}^2.
  \end{equation}
  It remains to estimate the first term in \cref{EqProofIntformula9}. By the formula in \cref{EqProofIntformula3}, we proceed as in step~(1) and obtain
  \begin{equation} \label{EqProofIntformula11}
    \begin{split}
      \abs[\big]{\brackets{\partial_t+A}e^{-t\abs{A}}\phi}^2_{\Hsp^k\brackets{Z_{[0,r]}}}
      &\lesssim \sum_{j=0}^k \sum_{\ell=0}^{k-j} \int_0^r \abs[\big]{\brackets{A-\abs{A}}A^\ell \partial_t^je^{-t\abs{A}}\phi}^2_{\Ltwo\brackets{\partial M}} \intmathd t\\
      &\leq \brackets{k+1} \sum_{j=0}^k \scalarproduct[\Big]{\frac{A^{2j}\brackets{A-\abs{A}}^2}{2\abs{A}}\brackets[\big]{1-e^{-2r\abs{A}}}\phi}{\phi}_{\Ltwo\brackets{\partial M}}.
    \end{split}
  \end{equation}
  The asymptotic behavior of the function 
  \begin{equation} \label{EqProofIntformula12}
    f\colon \R \To{} \R, \quad x\Mapsto \brackets{k+1}\sum_{j=0}^k \frac{x^{2j}\brackets{x-\abs{x}}^2}{2\abs{x}}\brackets[\Big]{1-e^{-2r\abs{x}}} 
  \end{equation}
  is dominated by the asymptotic behavior of the function $(1+x^2)^k\check{f}\brackets{x}$. Since $(1+x^2)^k\check{f}\brackets{x}$ is strictly positive for every $x\in \R$, there exists a constant~$C_5$ such that $f\brackets{x} \leq C_5\brackets{1+x^2}^k\check{f}\brackets{x}$ for all $x\in\R$. Then \cref{EqProofIntformula11} yields
  \begin{equation} \label{EqProofIntformula13}
    \abs[\big]{\brackets{\partial_t+A}e^{-t\abs{A}}\phi}^2_{\Hsp^k\brackets{Z_{[0,r]}}}
    \lesssim \scalarproduct{(1+A^2)^k\check{f}\brackets{A}\phi}{\phi}_{\Ltwo\brackets{\partial M}}
    = \abs{\phi}_{\Hcheck^k_A}^2,
  \end{equation}
  hence estimate~(\ref{PropExtensionMap2}) in the proposition is proved. 
\end{proof}
\begin{lem} \label{LemRestrictionMapEstimatesExtension}
  For every $k\in \N_0$, there exists a constant~$C$ such that
  \begin{equation}
    \norm{\restrict{u}{\partial M}}_{\Hcheck^k_A} \leq C \brackets[\big]{\norm{\Dirac u}_{\Hsp^k} + \norm{u}_{\Hsp^k}}
  \end{equation}
  for all~$u\in \Ccinfty\brackets{M,E}$.
\end{lem}
\begin{proof}
  Fix~$k\in \N_0$. By \cref{LemPerfectPairing}, there exists a constant~$C_1$ such that 
  \begin{equation} \label{EqProofExtensionRestrictionMap1}
    \norm{\restrict{u}{\partial M}}_{\Hcheck^k_A}\leq C_1\sup \set[\Bigg]{\frac{\Anorm{\pairing{\phi}{\restrict{u}{\partial M}}_k}}{\norm{\phi}_{\Hhat^k_A}} \given \phi \in \Hhat^k_A\brackets{\partial M,E}\setminus \set{0}}
  \end{equation}
  for all $u\in \Ccinfty\brackets{M,E}$. Therefore, we have to show that there exists a constant~$C_2$ such that
  \begin{equation} \label{EqProofExtensionRestrictionMap2}
  \Anorm{\pairing{\phi}{\restrict{u}{\partial M}}_k}
  \leq C_2 \norm{u}_{\Dirac,\Hsp^k}
  \norm{\phi}_{\Hhat^k_A}
\end{equation}
  for all $u\in \Ccinfty\brackets{M,E}$ and all $\phi \in \Hhat^k_A\brackets{\partial M,E}$. Since $\Cinfty\brackets{\partial M,E}$ is dense in $\Hhat^k_A\brackets{\partial M,E}$, it is sufficient to show \cref{EqProofExtensionRestrictionMap2} for all $u\in \Ccinfty\brackets{M,E}$, all $\phi \in \Cinfty\brackets{\partial M,E}$ and the perfect pairing~$\pairing{\placeholder}{\placeholder}_k$ replaced by~$\scalarproduct{\placeholder}{\placeholder}_{\Hsp^k\brackets{\partial M}}$. \medbreak
  We fix~$u\in \Ccinfty\brackets{M,E}$, $\phi \in \Cinfty\brackets{\partial M,E}$ and write~$\lesssim$ for~$\leq$ modulo a constant independent of~$u$ and~$\phi$. We apply Green's formula for $\Dirac^\dagger$ (\cref{LemGreensFormula}) to the smooth sections 
  \begin{equation}
    \brackets[\big]{\sigma_\Dirac\brackets{\mathd t}^{-1}}^\dagger \chi\brackets{t}\Emap \brackets{1+A^2}^{\slfrac{k}{2}}\phi\in \Ccinfty\brackets{M,F}, 
    \quad \brackets{1+A^2}^{\slfrac{k}{2}}\chi\brackets{t}u \in \Ccinfty\brackets{M,E},
  \end{equation}
  and obtain
  \begin{equation} \label{EqProofExtensionRestrictionMap3}
  \begin{split}
    \scalarproduct[\big]{\phi}{\restrict{u}{\partial M}}_{\Hsp^k\brackets{\partial M}}
    &=\scalarproduct[\Big]{\brackets{1+A^2}^{\slfrac{k}{2}}\phi}{\brackets{1+A^2}^{\slfrac{k}{2}}\restrict{u}{\partial M}}_{\Ltwo\brackets{\partial M}}\\
    &=-\scalarproduct[\Big]{\brackets{\sigma_\Dirac\brackets{\mathd t}^{-1}}^\dagger \chi\brackets{t} \Emap \brackets{1+A^2}^{\slfrac{k}{2}}\phi}{\Dirac \brackets{1+A^2}^{\slfrac{k}{2}}\chi\brackets{t}u}_{\Ltwo\brackets{M}}\\
    &\quad\quad+\scalarproduct[\Big]{\Dirac^\dagger \brackets{\sigma_\Dirac\brackets{\mathd t}^{-1}}^\dagger \chi\brackets{t} \Emap \brackets{1+A^2}^{\slfrac{k}{2}}\phi}{\brackets{1+A^2}^{\slfrac{k}{2}}\chi\brackets{t}u}_{\Ltwo\brackets{M}}.
  \end{split}
\end{equation}
  Note that $\brackets{1+A^2}^{\slfrac{k}{2}}$ commutes with the restriction map. We define an $\A$-linear first-order differential operator
  \begin{equation} \label{EqProofExtensionRestrictionMap4}
    \mathcal{B}\coloneqq \brackets[\big]{\sigma_\Dirac\brackets{\mathd t}^{-1}\Dirac}^\dagger\colon \Cinfty\brackets{Z_{[0,r)},E} \to \Cinfty\brackets{Z_{[0,r)},E}.
  \end{equation}
  Taking the $\A$-norm of \cref{EqProofExtensionRestrictionMap3} and using the triangle inequality and the Cauchy--Schwarz inequality yields
  \begin{equation} \label{EqProofExtensionRestrictionMap5}
      \Anorm[\big]{\scalarproduct{\phi}{\restrict{u}{\partial M}}_{\Hsp^k\brackets{\partial M}}}
      \lesssim \norm[\big]{\brackets{1+A^2}^{\slfrac{k}{2}}\chi\brackets{t}u}_{\Dirac} \norm[\big]{\Emap \brackets{1+A^2}^{\slfrac{k}{2}}\phi}_{\mathcal{B}}.
  \end{equation}
  Since $\abs{\placeholder}_{\Dirac,\Hsp^k}$ and $\abs{\placeholder}_{\Dirac_0,\Hsp^k}$ are equivalent by \cref{PropNormalForm}~(\ref{PropNormalForm2}), we obtain that $\abs{\placeholder}_{\Dirac,\Hsp^k}$ is also equivalent to the $\Hsp^k$-graph norm of~$\brackets{\partial_t+A}$. We obtain for the first factor in \cref{EqProofExtensionRestrictionMap5} 
  \begin{equation} \label{EqProofExtensionRestrictionMap6}
    \norm[\big]{\brackets{1\!+\!A^2}^{\slfrac{k}{2}}\chi\brackets{t}u}_{\Dirac}^2
    \lesssim \norm[\big]{\brackets{\partial_t\!+\!A} \brackets{1\!+\!A^2}^{\slfrac{k}{2}}\chi\brackets{t}u}^2_{\Ltwo}+\norm[\big]{\brackets{1\!+\!A^2}^{\slfrac{k}{2}}\chi\brackets{t}u}^2_{\Ltwo}
    \lesssim \norm{u}_{\Dirac, \Hsp^k}^2.
  \end{equation}
  Before we continue with the second factor in \cref{EqProofExtensionRestrictionMap5}, we study some properties of the $\A$-linear differential operator~$\mathcal{B}$. Its principal symbol is given by 
  \begin{equation} \label{EqProofExtensionRestrictionMap7}
    \sigma_{\mathcal{B}}\brackets{\mathd t}
    =-\brackets[\big]{\sigma_{\sigma_\Dirac\brackets{\mathd t}^{-1}\Dirac }\brackets{\mathd t}}^\dagger
    =-\brackets{\sigma_\Dirac\brackets{\mathd t}^{-1}\comp \sigma_{\Dirac}\brackets{\mathd t}}^{\dagger}
    =-1
  \end{equation}
  over $Z_{[0,r)}$. In particular, $\restrict{\sigma_{\mathcal{B}}\brackets{\tau}}{x}$ is invertible for all $x\in \partial M$. Similar considerations yield that~$\mathcal{B}$ is boundary symmetric and satisfies
  \begin{equation} \label{EqProofExtensionRestrictionMap8}
    \mathcal{B}
    =\brackets[\big]{\sigma_\Dirac\brackets{\mathd t}^{-1}\Dirac}^\dagger
    =\brackets{-\partial_t+A+R_t^\dagger}
    \overset{\text{ eq.(\ref{EqProofExtensionRestrictionMap7}) }}{=}
    \sigma_{\mathcal{B}}\brackets{\mathd t} \brackets[\big]{\partial_t-A-R_t^\dagger}
  \end{equation}
  on~$Z_{[0,r)}$. Here we used in the second step that the differential operator~$\Dirac$ has, in the collar $Z_{[0,r)}$, the form $\Dirac=\sigma_\Dirac\brackets{\mathd t}\brackets{\partial_t+A+R_t}$. In particular, $-A$ is an adapted boundary operator for~$\mathcal B$. Since $\abs{-A}=\abs{A}$, the extension map for~$\mathcal B$ with cutoff~$\chi$ is~$\Emap$. Applying \cref{PropExtensionMapEstimatesExtension}~(\ref{PropExtensionMap2}) gives
  \begin{equation} \label{EqProofExtensionRestrictionMap9}
    \norm[\big]{\Emap \brackets{1+A^2}^{\slfrac{k}{2}}\phi}_{\mathcal B}
    \lesssim
    \norm[\big]{\brackets{1+A^2}^{\slfrac{k}{2}}\phi}_{\Hcheck_{-A}}
    =
    \norm{\phi}_{\Hhat^k_A}.
  \end{equation}
  Putting together \cref{EqProofExtensionRestrictionMap5}, (\ref{EqProofExtensionRestrictionMap6}) and (\ref{EqProofExtensionRestrictionMap9}) yields
  \begin{equation}
    \Anorm[\big]{\scalarproduct{\phi}{\restrict{u}{\partial M}}_{\Hsp^k\brackets{\partial M}}}
    \lesssim \norm[\big]{\phi}_{\Hhat^k_{A}} \, \norm{u}_{\Dirac, \Hsp^k},
  \end{equation}
  and the estimate in \cref{LemRestrictionMapEstimatesExtension} is proved. 
\end{proof}
\begin{lem} \label{lem:surjective-bounded-extension-kernel-Dmin}
  The restriction map extends to a surjective bounded operator $\Rmap\colon \dom\brackets{\Dmax} \to \Hcheck_A\brackets{\partial M, E}$ with kernel given by $\dom\brackets{\Dmin}$. 
\end{lem}
\begin{proof}
  Since $\Ccinfty\brackets{M,E}$ is dense in~$\dom\brackets{\Dmax}$ by \cref{prop:smooth-compact-dense-in-domDmax}, the restriction map extends by \cref{LemRestrictionMapEstimatesExtension} to a bounded operator $\Rmap\colon \dom\brackets{\Dmax} \to \Hcheck_A\brackets{\partial M, E}$. By \cref{PropExtensionMapEstimatesExtension} for $k=0$, we obtain $\Rmap \Emap \phi=\phi$ for all $\phi\in \Hcheck_A\brackets{\partial M,E}$, hence~$\Rmap$ is surjective. It remains to show that the kernel of $\Rmap\colon \dom\brackets{\Dmax}\to \Hcheck_A\brackets{\partial M,E}$ is contained in $\dom\brackets{\Dmin}$. Let~$u\in \dom\brackets{\Dmax}$ with $\Rmap u=0$ and fix some smooth cutoff function~$\chi\colon M\to \R$ induced by a map as in \cref{EqDefCutOffFunctionChi}. We write $u=\chi u+\brackets{1-\chi}u$ and analyze both summands separately. \medbreak
  Since $\brackets{1-\chi}u$ is supported in $M\setminus Z_{[0,\slfrac{r}{3})}$, we can approximate $\brackets{1-\chi}u$ in the graph norm of~$\Dirac$ by smooth sections compactly supported in $M\setminus Z_{[0,\slfrac{r}{6}]}$ by \cref{lem:approximation-by-compactly-supported-sections} and \cref{lem:Ccinfty-dense-in-Dmaxk}, hence ${\brackets{1-\chi}u}\in \dom\brackets{\Dmin}$. \medbreak
  
  Since $\chi u\in\dom\brackets{\Dmax}$ with $\Rmap\brackets{\chi u}=0$, we choose by \cref{lem:Ccinfty-dense-in-Dmaxk} a sequence $\brackets{v_j}\subset\Ccinfty\brackets{Z_{[0,r)},E}$ supported in a fixed compact subset of~$Z_{[0,r)}$ and converging to~$\chi u$ in the graph norm of~$\Dirac$. Define
  \begin{equation}
    u_j\coloneqq v_j-\Emap\Rmap v_j.
  \end{equation}
  Then $u_j\in\Czinfty\brackets{Z_{[0,r)},E}$, their supports lie in a fixed compact subset of~$Z_{[0,r)}$, and $u_j\to\chi u$ in the graph norm, since~$\Rmap v_j\to0$ and~$\Emap$ is bounded. Let~$\Rmap_1$ denote the trace map on the closed collar $Z_{[0,r]}$ given by \cref{lem:trace-theorem}. Each~$u_j$ belongs to~$\Hsp^1\brackets{Z_{[0,r]},E}$ and has zero trace on both boundary slices, since it vanishes at~$t=0$ and near~$t=r$. It follows that
  \begin{equation}
    u_j\in\ker\brackets{\Rmap_1}
    \overset{\text{ Lem.\ \ref{lem:trace-theorem} }}{=}
    \overline{\Cccinfty\brackets{Z_{[0,r]},E}}
      ^{\norm{\placeholder}_{\Hsp^1}}
    \overset{\text{ Prop.\ \ref{PropExtensionDiffOperator} }}{\subseteq}
    \overline{\Cccinfty\brackets{Z_{[0,r]},E}}
      ^{\norm{\placeholder}_{\Dirac}}
    \subseteq\dom\brackets{\Dmin}.
  \end{equation}
  Since~$\Dmin$ is closed and~$u_j\to\chi u$ in the graph norm of~$\Dirac$, we conclude that $\chi u\in\dom\brackets{\Dmin}$. Together with $\brackets{1-\chi}u\in\dom\brackets{\Dmin}$, this gives $u\in\dom\brackets{\Dmin}$, and the lemma is proved.
\end{proof}
\begin{lem} \label{LemGreensformulaExtension}
  The following statements hold.
  \begin{enumerate}
    \item \label{LemGreensformulaExtension1}
      For every $k\in \N_0$, the map $\sigma_\Dirac\brackets{\tau}\colon \Cinfty\brackets{\partial M,E} \to \Cinfty\brackets{\partial M,F}$ extends to a bounded isomorphism $\Hcheck^k_A\brackets{\partial M, E} \to \Hhat^k_{\tilde{A}}\brackets{\partial M,F}$.
    \item \label{LemGreensformulaExtension2}
      The formula 
      \begin{equation}
        \Ltwoscalarproduct[\big]{\Dmax \, u}{v}
        -\Ltwoscalarproduct[\big]{u}{\brackets{\Dirac^\dagger}_{\mathrm{max}}\, v}
        =-\pairing{\sigma_\Dirac\brackets{\tau}\Rmap u}{\Rmap v} \quad \tag*{[Green's formula]}
      \end{equation}
    holds for all $u\in \dom\brackets{\Dmax}$ and all $v\in \dom\brackets[\big]{\brackets{\Dirac^\dagger}_{\mathrm{max}}}$.
  \end{enumerate}
  Here~$\tilde{A}$ is an adapted boundary operator for~$\Dirac^\dagger$, and $\pairing{\placeholder}{\placeholder}\colon \Hhat_{\tilde{A}}\brackets{\partial M, F}\times \Hcheck_{\tilde{A}}\brackets{\partial M, F} \to \A$ denotes the perfect pairing given in \cref{LemPerfectPairing}. 
\end{lem}
\begin{proof}
  We start with the proof of part~(\ref{LemGreensformulaExtension1}). Note that by the same considerations as in the proof of \cref{LemRestrictionMapEstimatesExtension}, the first-order differential operator $-\tilde{A}$ is an adapted boundary operator for $\mathcal{B}\coloneqq \Dirac \sigma_{\Dirac}\brackets{\mathd t}^{-1}$. Fix some~$k \in \N_0$. We obtain by \cref{LemRestrictionMapEstimatesExtension} for the operator~$\mathcal{B}$, the triangle inequality in~$\A$, and \cref{PropExtensionMapEstimatesExtension}~(\ref{PropExtensionMap2}) for the operator~$\Dirac$
  \begin{equation}
    \begin{split}
      \norm{\sigma_{\Dirac}\brackets{\tau}\phi}_{\Hhat^k_{\tilde{A}}}^2
      =\norm{\Rmap\sigma_{\Dirac}\brackets{\mathd t}\Emap \phi}_{\Hcheck^k_{-\tilde{A}}}^2
      \lesssim \norm{\sigma_\Dirac\brackets{\mathd t} \Emap \phi}_{\mathcal{B},\Hsp^k}^2
      \lesssim \norm{\Emap \phi}^2_{\Dirac,\Hsp^k}
      \lesssim \norm{\phi}_{\Hcheck^k_A}^2
    \end{split}
  \end{equation}
  for all $\phi\in \Cinfty\brackets{\partial M,E}$. Here we denote by $\lesssim$ the estimate $\leq$ modulo a constant independent of the section~$\phi$. This shows that the map $\sigma_\Dirac\brackets{\tau}\colon \Cinfty\brackets{\partial M,E}\to \Hhat^k_{\tilde{A}}\brackets{\partial M,F}$ extends to the Sobolev space $\Hcheck^k_A\brackets{\partial M, E}$. Using the extension operator associated to~$\mathcal{B}$, the same estimates show that~$\sigma_\Dirac\brackets{\tau}^{-1}$ extends to a bounded inverse.\medbreak
  It remains to show part~(\ref{LemGreensformulaExtension2}). The asserted formula holds for all $u\in \Ccinfty\brackets{M,E}$ and all $v\in \Ccinfty\brackets{M,F}$ by \cref{LemGreensFormula}. Since $\Ccinfty\brackets{M,E}\subseteq \dom\brackets{\Dmax}$ and $\Ccinfty\brackets{M,F}\subseteq \dom\brackets{\brackets{\Dirac^\dagger}_{\mathrm{max}}}$ are dense with respect to the graph norms of~$\Dirac$ and~$\Dirac^\dagger$, respectively (see \cref{prop:smooth-compact-dense-in-domDmax}), Green's formula holds for all $u\in \dom\brackets{\Dmax}$ and all $v\in \dom\brackets{\brackets{\Dirac^\dagger}_{\mathrm{max}}}$. To see this we fix some~$v\in \Ccinfty\brackets{M,F}$ and a sequence $\brackets{u_j}\subset \Ccinfty\brackets{M,E}$ converging in the graph norm of~$\Dirac$ to some $u\in \dom\brackets{\Dmax}$. Then Green's formula holds for the sections~$u_j$ and~$v$ for all $j\in \N$. By convergence in the graph norm, part~(\ref{LemGreensformulaExtension1}) of this lemma, and \cref{LemPerfectPairing}, we have
  \begin{equation}
    \begin{split}
      &\Ltwoscalarproduct{\Dirac u_j}{v}\To{} \Ltwoscalarproduct{\Dmax u}{v}, \quad 
      \Ltwoscalarproduct{u_j}{\Dirac^\dagger v}\To{} \Ltwoscalarproduct{u}{\Dirac^\dagger v} \quad \text{and}\\
      &\scalarproduct{\sigma_\Dirac\brackets{\tau}\Rmap u_j}{\Rmap v}_{\Ltwo\brackets{\partial M}} \To{j\to \infty} \pairing{\sigma_\Dirac \brackets{\tau} \Rmap u}{\Rmap v}
    \end{split}
  \end{equation}
  in the $\Cstar$-algebra $\A$. Repeating this process for some $v\in \dom\brackets{\brackets{\Dirac^\dagger}_{\mathrm{max}}}$ proves Green's formula in full generality, hence the lemma is proved.
\end{proof}
Lemma~\ref{lem:surjective-bounded-extension-kernel-Dmin} together with \cref{LemGreensformulaExtension} completes the proof of \cref{ThmRestrictionMap}.
\subsection{Elliptic estimates for smooth sections vanishing at the boundary}
\label{SubSubSecEllipticRegularitySectionsVanishingBoundary}
In this subsection, we prove the elliptic estimates for smooth sections vanishing at the boundary of~$M$. This generalizes \cref{PropInteriorEllipticEstimate} to manifolds with boundary and will be the crucial step for the elliptic estimates for general right-elliptic boundary conditions in \cref{SubSecEllipticBoundaryConditionsRegularity}.
\begin{prop} \label{PropEllipticEstimatesZeroatBoundary}
  For every $k\in \N_0$ there exists a constant~$C$ such that
  \begin{equation}
    \norm{u}_{\Hsp^{k+1}}\leq C \brackets{\norm{\Dirac u}_{\Hsp^k}+ \norm{u}_{\Hsp^k}} \tag*{[\textit{elliptic estimate}]}
  \end{equation}
  for all $u\in \Czinfty\brackets{Z_{[0,r)},E}$. 
\end{prop}
To prove the elliptic estimate for compactly supported smooth sections vanishing at the boundary, we reduce the problem to the interior case. For each $k\in \N_0$, we define a mirror map~$\mathcal{M}_k$ which extends smooth sections of $E\to Z_{[0,r)}$ to $k$ times continuously differentiable sections of some bundle $\widetilde{E}\to \partial M\times \R$. See \cite[Lemma 6.37]{Gilbarg1977} for the construction of the mirror map.
\medbreak
Let~$Z_\infty\coloneqq \partial M \times \R \supset Z_{[0,r)}$, and define bundles $\widetilde{E}$ and~$\widetilde{F}$ over $Z_\infty$ by pulling back the corresponding bundles over $\partial M$ via the projection $\pr_1\colon Z_\infty=\partial M \times \R \to \partial M$. The first-order differential operator $\Dirac_0=\sigma_\Dirac\brackets{\tau}\brackets{\partial_t+A}$ extends to a first-order $\A$-linear elliptic differential operator mapping smooth sections of $\widetilde{E}$ to smooth sections of~$\widetilde{F}$. The manifold~$Z_\infty$ is complete for this operator.
\begin{defi} \label{DefMirrorMap}
  We define for $k\in \N_0$ the \textit{mirror map}~$\mathcal{M}_k$ via
  \begin{equation} \label{EqDefMirrorMap}
  \begin{split}
    &\mathcal{M}_k\colon \Ccinfty\brackets{Z_{[0,r)},E} \To{} \Ct_{\mathrm{c}}^{k}\brackets{Z_\infty,\widetilde{E}}, \\
    &\brackets{\mathcal{M}_ku}\brackets{x,t} \coloneqq
    \begin{cases}
        u\brackets{x,t}
        &\text{for } t\geq0, \\[4pt]
        \sum_{j=1}^{k+1}c_j u\brackets{x,\slfrac{-t}{j}}
        &\text{for } t<0.
    \end{cases}
  \end{split}
  \end{equation}
  Here we first extend the compactly supported smooth section~$u$ by zero for~$t\geq r$ and use this extension on the right-hand side of \cref{EqDefMirrorMap}. Moreover, the constants $c_1,\dots,c_{k+1}\in \R$ satisfy the system of equations
  \begin{equation} \label{EqCoefficientsMirrorMapSystemEq}
    \sum_{j=1}^{k+1} \brackets{\slfrac{-1}{j}}^i\,c_j =1, \quad \quad i=0,\dots,k.
  \end{equation}
\end{defi}
\begin{lem} \label{LemPropertiesMirror}
  Let $k,\ell \in \N_0$ and $\ell \leq k$. Then the mirror map
  $\mathcal{M}_k\colon \Ccinfty\brackets{Z_{[0,r)},E} \to \Hsp^\ell\brackets{Z_\infty,\widetilde{E}}$
  is well-defined and extends to a bounded map with domain $\Hsp^\ell\brackets{Z_{[0,r)},E}$. Moreover, there exists a constant~$C$ such that
  \begin{equation} \label{eq:Mirror-map-D0}
    \norm{\sqbrackets{\Dirac_0, \mathcal{M}_k}u}_{\Hsp^{\ell}\brackets{Z_\infty}} 
    \leq C \brackets[\big]{\norm{\Dirac_0 u}_{\Hsp^{\ell}\brackets{Z_{[0,r)}}}+\norm{u}_{\Hsp^{\ell}\brackets{Z_{[0,r)}}}}
  \end{equation}
  for all $u\in\Czinfty\brackets{Z_{[0,r)},E}$. Here $\Dirac_0=\sigma_\Dirac\brackets{\tau}\brackets{\partial_t+A}$ as in \cref{PropNormalForm}. We use the same formula to define the mirror map on sections of~$F$.
\end{lem}
\begin{proof}
  Fix some $k,\ell\in\N_0$ with $\ell\leq k$. For $u\in\Ccinfty\brackets{Z_{[0,r)},E}$, $\mathcal M_k u$ is smooth on $Z_\infty\setminus\brackets{\partial M\times\set{0}}$ and compactly supported in~$Z_\infty$. We use the product metric $\mathd t^2+g_{\partial M}$ and the pullback connection on~$\widetilde E$. \medbreak
  Around some point $\brackets{x,0}\in\partial M\times\set{0}$, we fix a local orthonormal frame $e_1,\dots,e_{n-1},\partial_t$ of $TZ_\infty$, with the tangential frame pulled back from~$\partial M$. Fix some $q\in\set{0,\dots,k}$, some multi-index $\alpha=\brackets{\alpha_1,\dots,\alpha_q}\in\set{e_1,\dots,e_{n-1},\partial_t}^q$, and define $\nabla^\alpha\coloneqq\nabla_{\alpha_1}\dots\nabla_{\alpha_q}$. By definition of the mirror map in \cref{EqDefMirrorMap}, we obtain
  \begin{equation}
    \brackets{\nabla^\alpha \mathcal{M}_k u}\brackets{x,0}=
    \sum_{j=1}^{k+1} c_j\brackets{\slfrac{-1}{j}}^{\abs{\alpha}_t} \brackets{\nabla^\alpha u}\brackets{x,0}
    =\brackets{\nabla^\alpha u}\brackets{x,0},
  \end{equation}
  where $\abs{\alpha}_t\coloneqq \#\set{j\in \set{1,\dots,q}\given \alpha_j=\partial_t}$. It follows that $\mathcal{M}_k u$ is $k$ times continuously differentiable on $\partial M \times \set{0}$, hence $\mathcal{M}_k$ is well-defined. \medbreak 
  There exists a constant~$C_1$ such that
  \begin{equation}
    \begin{split}
      \norm{\mathcal{M}_k u}^2_{\Hsp^\ell\brackets{Z_\infty}}
      &\leq C_1\brackets[\Big]{
        \brackets{k+1}\!\sum_{j=1}^{k+1}\!c_j^2
        \Anorm[\Big]{
          \sum_{i=0}^\ell
          \int_{\partial M}\!\int_{-\infty}^0
          \abs[\big]{\brackets{\nabla^i u}
            \brackets{x,\slfrac{-t}{j}}}_{\brackets{x,\slfrac{-t}{j}}}^2
          \intmathd t\intmathd x
        }
        +\norm{u}^2_{\Hsp^\ell\brackets{Z_{[0,r)}}}
      }\\
      &\leq C_1\brackets[\Big]{
        1+\brackets{k+1}\sum_{j=1}^{k+1}j c_j^2
      }\norm{u}^2_{\Hsp^\ell\brackets{Z_{[0,r)}}}
    \end{split}
  \end{equation}
    for all $u\in \Ccinfty\brackets{Z_{[0,r)},E}$, hence the mirror map extends to a bounded operator from $\Hsp^\ell\brackets{Z_{[0,r)},E}$ to $\Hsp^\ell\brackets{Z_\infty,\widetilde{E}}$. In the first step, we used the definition of the mirror map, the chain rule, the bounds $\abs{\brackets{-1/j}^q}\leq1$, and the comparison of Sobolev norms. In the second step, we made the change of variables $s\coloneqq\slfrac{-t}{j}$. \medbreak 
    It remains to show \cref{eq:Mirror-map-D0}. Fix some $u\in \Czinfty\brackets{Z_{[0,r)},E}$. We write~$\lesssim$ for~$\leq$ modulo a constant which is independent of the section~$u$. The commutator of~$\Dirac_0$ and~$\mathcal{M}_k$ vanishes on~$Z_{[0,r)}$ by definition of~$\mathcal{M}_k$. At a point~$\brackets{x,t}\in Z_{\brackets{-\infty,0}}$, we have by definition of~$\Dirac_0$ and~$\mathcal{M}_k$
    \begineqarrayst
      \text{\textbullet} \hspace{0.5em} \brackets{\Dirac_0\mathcal{M}_k u}\brackets{x,t}
        &=&\displaystyle\sigma_\Dirac\brackets{\tau}\brackets{\partial_t+A}\sum_{j=1}^{k+1}c_j u\brackets{x,\slfrac{-t}{j}}\\
        &=&\displaystyle\sum_{j=1}^{k+1} c_j \sigma_\Dirac\brackets{\tau} \sqbrackets[\big]{\slfrac{-1}{j}\brackets{\partial_tu}\brackets{x,\slfrac{-t}{j}}+\brackets{Au}\brackets{x,\slfrac{-t}{j}}} \quad \text{and} \\
        \text{\textbullet} \hspace{0.5em} \brackets{\mathcal{M}_k \Dirac_0 u}\brackets{x,t}
        &=& \displaystyle \sum_{j=1}^{k+1} c_j \sigma_\Dirac\brackets{\tau} \brackets[\big]{\brackets{\partial_tu}\brackets{x,\slfrac{-t}{j}}+\brackets{Au}\brackets{x,\slfrac{-t}{j}}},
    \endeqarray
    hence the commutator is given by
    \begin{equation} \label{EqProofMirrorMapProperties1}
      \sqbrackets{\Dirac_0,\mathcal{M}_k}u\brackets{x,t}=\brackets{\Dirac_0\mathcal{M}_k-\mathcal{M}_k\Dirac_0}u\brackets{x,t}
      =-\sum_{j=1}^{k+1} c_j \sigma_\Dirac\brackets{\tau} \brackets{\slfrac{1}{j}+1}\brackets{\partial_t u}\brackets{x,\slfrac{-t}{j}}.
    \end{equation}
    We take the $\Hsp^\ell$-norm of the commutator in \cref{EqProofMirrorMapProperties1}, make a change of variables in the $t$-direction, and obtain 
    \begin{equation} \label{EqProofMirrorMapProperties2}
      \begin{split}
        \norm{\sqbrackets{\Dirac_0,\mathcal{M}_k}u}^2_{\Hsp^\ell\brackets{Z_\infty}}
      \lesssim \norm{\partial_tu}^2_{\Hsp^\ell\brackets{Z_{[0,r)}}}
      \overset{(\star)}{\lesssim} \norm{\Dirac_0u}^2_{\Hsp^\ell\brackets{Z_{[0,r)}}}+\norm{u}^2_{\Hsp^\ell\brackets{Z_{[0,r)}}}.
      \end{split}
    \end{equation} \medbreak
    We show~($\star$) in \cref{EqProofMirrorMapProperties2} by induction on~$\ell$. Let us start with $\ell=0$. By the same considerations as in \cref{EqProofDoEstimate2}, we obtain 
    \begin{equation} \label{EqProofMirrorMapProperties4}
      \begin{split}
        \abs{\brackets{\partial_t+A}u_t}_{\Ltwo\brackets{\partial M}}^2   
        \geq \abs{Au_t}_{\Ltwo\brackets{\partial M}}^2
        +\partial_t\scalarproduct{Au_t}{u_t}_{\Ltwo\brackets{\partial M}}.
      \end{split}
    \end{equation}
    Here we used $\scalarproduct{A\partial_t u_t}{u_t}_{\Ltwo\brackets{\partial M}}=\scalarproduct{\partial_t u_t}{A u_t}_{\Ltwo\brackets{\partial M}}$ which holds since~$A$ is independent of~$t$ and self-adjoint. We integrate \cref{EqProofMirrorMapProperties4} over $t\in [0,r]$, use that~$u$ is compactly supported in $Z_{[0,r)}$ and vanishes at $t=0$, and obtain by $\partial_t=\sigma_\Dirac\brackets{\tau}^{-1} \Dirac_0-A$
    \begin{equation} \label{EqProofMirrorMapProperties5}
      \begin{split}
        \norm{\partial_tu}^2_{\Ltwo\brackets{Z_{[0,r)}}}
        \lesssim \norm{\Dirac_0u}^2_{\Ltwo\brackets{Z_{[0,r)}}}+\norm{Au}^2_{\Ltwo\brackets{Z_{[0,r)}}}
        &\lesssim \norm{\Dirac_0u}^2_{\Ltwo\brackets{Z_{[0,r)}}}+\norm{\brackets{\partial_t+A}u}^2_{\Ltwo\brackets{Z_{[0,r)}}} \\
        &\lesssim \norm{\Dirac_0u}^2_{\Ltwo\brackets{Z_{[0,r)}}}.
      \end{split}
    \end{equation} \medbreak
    For the induction step~$\ell\mapsto\ell+1$, we apply the induction hypothesis to tangential covariant derivatives of~$u$, which still vanish at the boundary, and commute as in the proof of \cref{PropNormalForm}~(\ref{PropNormalForm2}). This controls the tangential derivatives of~$\partial_tu$. The additional normal derivative is controlled using
    \begin{equation}
      \partial_t^2u
      =\sigma_\Dirac\brackets{\tau}^{-1}\partial_t\Dirac_0u
      -A\partial_tu,
    \end{equation}
    since the coefficients are independent of~$t$. The term~$A\partial_tu$ is controlled by the tangential estimates just obtained. This completes the induction and proves the lemma.
\end{proof}
\begin{proof}[Proof of \cref{PropEllipticEstimatesZeroatBoundary}]
  Fix some $k\in \N_0$ and some $u\in \Czinfty\brackets{Z_{[0,r)},E}$. We denote by $\lesssim$ the estimate $\leq$ modulo a constant which is independent of the section~$u$.
  %
  We obtain by the interior elliptic estimate in \cref{PropInteriorEllipticEstimate} for the differential operator~$\Dirac_0$ and $K=\partial M\times \sqbrackets{-\brackets{k+2}r,r}$, \cref{LemPropertiesMirror} and \cref{PropNormalForm}~(\ref{PropNormalForm2})
  %
  \begingroup
    \renewcommand{\arraystretch}{1.5} 
    \setlength{\tabcolsep}{0.5pt}   
  \begin{longtable}{>{$}l<{$} >{$}c<{$} >{$}l<{$}}
    \norm{u}_{\Hsp^{k+1}\brackets{Z_{[0,r)}}}
    &\lesssim& 
    \norm{\mathcal{M}_{k\mkern0.5mu{+}\mkern0.5mu1}u}_{\Hsp^{k+1}\brackets{Z_\infty}} \\ \nopagebreak
    &\overset{\text{Prop.\ \ref{PropInteriorEllipticEstimate}}}{\lesssim}&
    \norm{\mathcal{M}_{k\mkern0.5mu{+}\mkern0.5mu1}\Dirac_0u}_{\Hsp^{k}\brackets{Z_\infty}}\!+\!\norm{\mathcal{M}_{k\mkern0.5mu{+}\mkern0.5mu1}u}_{\Hsp^k\brackets{Z_\infty}} 
    \!+\!\norm{\sqbrackets{\Dirac_0,\mathcal{M}_{k\mkern0.5mu{+}\mkern0.5mu1}}u}_{\Hsp^{k}\brackets{Z_\infty}} \\
    &\overset{\text{Lem.\ \ref{LemPropertiesMirror}}}{\lesssim}& 
    \norm{\Dirac_0u}_{\Hsp^{k}\brackets{Z_{[0,r)}}}+\norm{u}_{\Hsp^k\brackets{Z_{[0,r)}}}\\ \nopagebreak
    &\overset{\text{Prop.\ \ref{PropNormalForm}(\ref{PropNormalForm2})}}{\lesssim}& 
    \norm{\Dirac u}_{\Hsp^{k}\brackets{Z_{[0,r)}}}+\norm{u}_{\Hsp^k\brackets{Z_{[0,r)}}}.
  \end{longtable}
  \endgroup
  \noindent In the third step it is crucial that the section~$u$ vanishes at $t=0$ in order to use \cref{eq:Mirror-map-D0} in \cref{LemPropertiesMirror}. 
\end{proof}

%
\section{Boundary value problems} \label{sec:boundary-value-problems}
In this section we define abstract boundary conditions (\cref{DefBoundaryCondition}) and show that such boundary conditions give rise to closed unbounded operators lying between the minimal and maximal extensions of the corresponding differential operator (\cref{ThmBoundaryCondition}). In \cref{SubSecEllipticBoundaryConditionsRegularity} we define right-elliptic boundary conditions (\cref{DefEllipticBoundaryCondition}) and show the elliptic estimates (\cref{ThmEllipticEstimatesEllipticBoundaryCondition}) for smooth sections satisfying the boundary condition as well as the higher elliptic regularity principle (\cref{ThmBoundaryRegularityEllipticBoundaryCondition}). In \cref{SubSecSelfAdjBoundaryConditions} we define complementable and self-adjoint boundary conditions and show that the closed unbounded operator induced by such a boundary condition is self-adjoint and regular (\cref{thm:self-adjoint-regular-boundary}). \medbreak
We mainly follow the approach of \textcite{Baer2012} and use the analysis developed in \cref{sec:Analytic-foundations}. The first difference in our setting is that the spectrum of the adapted boundary operator need not be discrete. Consequently, the definition of an elliptic boundary condition in \cite[Definition~7.5]{Baer2012}, as well as the proof of the higher elliptic regularity principle, must be modified (\cref{DefEllipticBoundaryCondition} and \cref{ThmBoundaryRegularityEllipticBoundaryCondition}). The second difference is that a closed densely defined unbounded operator on a Hilbert $\Cstar$-module need not be regular, in contrast to the Hilbert space case. This motivates the definition of complementable boundary conditions (\cref{def:complementable-self-adjoint-bc}). \medbreak
Throughout this section we assume the following setup:
\begin{setup} \label{setup:general-and-collar}
  Let~$M$ be a Riemannian manifold with compact boundary~$\partial M$ and $\Dirac\colon \Cinfty\brackets{M,E} \to \Cinfty\brackets{M,F}$ an $\A$-linear differential operator as in \cref{setup:general}. Moreover, suppose that $\brackets{M,\Dirac}$ is complete and that~$\Dirac$ is boundary symmetric with respect to some vector field~$T$ along~$\partial M$ pointing into the interior of~$M$. We fix a collar of the boundary of~$M$ together with the identifications as in \cref{setup:collar}, and fix an adapted boundary operator~$A$ (see \cref{DefAdaptedBoundaryOperator} and \cref{PropNormalForm}).
\end{setup}
\subsection{Abstract boundary conditions}
In this subsection, we introduce abstract boundary conditions (\cref{DefBoundaryCondition}) and show that they classify all closed extensions of a boundary symmetric first-order differential operator lying between the minimal and maximal extensions (\cref{ThmBoundaryCondition}).
\begin{defi}[Boundary condition] \label{DefBoundaryCondition}
  An \textit{(abstract) boundary condition} for~$\Dirac$ is an $\A$-submodule~$B$ of the hybrid Sobolev space $\Hcheck_A\brackets{\partial M, E}$ which is closed with respect to the $\Hcheck_A$-norm.
\end{defi}
\begin{thm} \label{ThmBoundaryCondition}
  Every boundary condition $B\subseteq \Hcheck_A\brackets{\partial M, E}$ for~$\Dirac$ yields a closed extension
  \begin{equation}
    \DB\colon \dom\brackets{\DB}\coloneqq \set{u\in \dom\brackets{\Dmax}\vert \Rmap u\in B} \To{} \Ltwo\brackets{M, F}
  \end{equation}
  of $\Dmin\colon \dom\brackets{\Dmin}\to \Ltwo\brackets{M,F}$. Moreover, every closed $\A$-linear operator~$\widetilde{\Dirac}$ satisfying $\Dmin\subseteq \widetilde{\Dirac} \subseteq \Dmax$ is of this form.
\end{thm}
\begin{proof}
  Let~$B\subseteq \Hcheck_A\brackets{\partial M,E}$ be a boundary condition for~$\Dirac$. Using the restriction map $\Rmap\colon \dom\brackets{\Dmax}\to \Hcheck_A\brackets{\partial M,E}$ given in \cref{ThmRestrictionMap}, we define an unbounded operator
  \begin{equation}
    \DB\colon \dom\brackets{\DB}\coloneqq \Rmap^{-1}\brackets{B}\To{}\Ltwo\brackets{M,F}, \quad u\Mapsto \Dmax \, u.
  \end{equation}
  To see that this operator is closed, let $\brackets{u_j}\subset \dom\brackets{\DB}$ be a sequence such that 
  \begin{equation}
    u_j \To{j\to \infty} u\in \Ltwo\brackets{M,E} \quad \text{and} \quad \DB u_j\To{j\to \infty} w\in \Ltwo\brackets{M,F}.
  \end{equation}
  We have to show that $u\in \dom\brackets{\DB}$ and $\DB u=w$. Since $\Dmax$ is closed and $\dom\brackets{\DB}\subseteq \dom\brackets{\Dmax}$, we obtain $u\in \dom\brackets{\Dmax}$ and $\Dmax \, u=w$. Moreover, by \cref{ThmRestrictionMap}
  \begin{equation}
    \norm{\Rmap u_j-\Rmap u}_{\Hcheck_A}\lesssim \norm{u_j-u}_\Dirac\To{j\to \infty} 0,
  \end{equation} 
  hence $\Rmap u_j \to \Rmap u\in \Hcheck_A\brackets{\partial M,E}$ for $j\to \infty$. But since $\Rmap u_j\in B$ for all $j\in \N$ and $B\subseteq \Hcheck_A\brackets{\partial M,E}$ is closed, $\Rmap u\in B$, hence $u\in \dom\brackets{\DB}$. By $\DB u=\Dmax \, u=w$, the unbounded operator $\DB$ is closed.\medbreak
  For the converse, we follow the argument in \cite[Proposition~7.2]{Baer2012}. Let $\widetilde{\Dirac}\colon \dom\brackets{\widetilde{\Dirac}}\to\Ltwo\brackets{M,F}$ be a closed operator satisfying $\Dmin\subseteq\widetilde{\Dirac}\subseteq\Dmax$. We claim that
  \begin{equation}
    \dom\brackets{\widetilde{\Dirac}}=\set{u\in \dom\brackets{\Dmax}\given \Rmap u\in B} \quad \text{for} \quad B\coloneqq \Rmap\brackets{\dom\brackets{\widetilde{\Dirac}}}.
  \end{equation}
  The inclusion~$\subseteq$ holds by definition of~$B$. To see the other inclusion, let $u\in \dom\brackets{\Dmax}$ with $\Rmap u\in B$. Then there exists a $v\in \dom\brackets{\widetilde{\Dirac}}$ such that $\Rmap u=\Rmap v$, hence $u-v\in \dom\brackets{\Dmin}\subseteq \dom\brackets{\widetilde{\Dirac}}$ by \cref{ThmRestrictionMap} and $u\in \dom\brackets{\widetilde{\Dirac}}$.\medbreak
  It remains to show that~$B$ indeed defines a boundary condition in the sense of \cref{DefBoundaryCondition}, hence that $B\subseteq \Hcheck_A\brackets{\partial M,E}$ is closed with respect to the $\Hcheck_A$-norm. Let $\brackets{\phi_j}\subset B$ be a Cauchy sequence in $ \Hcheck_A\brackets{\partial M,E}$. Then $\brackets{\Emap \phi_j}\subset \dom\brackets{\widetilde{\Dirac}}$ is also a Cauchy sequence with respect to the graph norm of~$\Dirac$ by $\norm{\Emap \phi}_{\Dirac}\lesssim \norm{\phi}_{\Hcheck_A}$ for all $\phi \in \Hcheck_A\brackets{\partial M,E}$ (see \cref{PropExtensionMapEstimatesExtension}). Let
  \begin{equation}
    \Emap \phi_j \To{j\to \infty} u\in \Ltwo\brackets{M,E} \quad \text{and} \quad 
    \Dmax \Emap \phi_j\To{j\to \infty} w\in \Ltwo\brackets{M,F}.
  \end{equation}
  Since the unbounded operator~$\widetilde{\Dirac}$ is closed, $u\in \dom\brackets{\widetilde{\Dirac}}$.
  In particular, $\Rmap u\in B$. We obtain
  \begin{equation}
    \norm{\phi_j-\Rmap u}_{\Hcheck_A}=\norm{\Rmap\brackets{\Emap \phi_j-u}}_{\Hcheck_A}\lesssim \norm{\Emap \phi_j-u}_\Dirac \To{j\to \infty} 0,
  \end{equation}
  hence~$B\subseteq \Hcheck_A\brackets{\partial M,E}$ is closed with respect to the $\Hcheck_A$-norm. 
\end{proof}
\subsection{Elliptic boundary conditions and regularity}
\label{SubSecEllipticBoundaryConditionsRegularity}
In general, the higher check spaces~$\Hcheck^k_A\brackets{\partial M,E}$ satisfy for all $k\in \N_0$
\begin{equation} \label{eq:inclusion-Hcheck}
  \Hsp^{k-\slfrac{1}{2}}\brackets{\partial M,E} \supseteq \Hcheck^k_A\brackets{\partial M,E} \supseteq \Hsp^{k+\slfrac{1}{2}}\brackets{\partial M,E}
\end{equation}
(see \cref{RemHybridSobolevSpcaesInclusions}). A right-elliptic boundary condition ensures that, after intersecting with~$B$, the second inclusion in \cref{eq:inclusion-Hcheck} is an equality. This is exactly what we need to prove the elliptic estimates in \cref{ThmEllipticEstimatesEllipticBoundaryCondition} and the elliptic regularity principle in \cref{ThmBoundaryRegularityEllipticBoundaryCondition}.
\begin{defi}[Right-elliptic boundary conditions] \label{DefEllipticBoundaryCondition}
  A boundary condition~$B\subseteq \Hcheck_A\brackets{\partial M, E}$ is called \textit{right-elliptic} (with respect to $\Dirac$) if there exists for every $k\in \N_0$ a constant $C_{k,B}$ such that
  \begin{enumerate}
    \item \label{DefEllipticBoundaryCondition1}
      $\norm{\phi}_{\Hsp^{k+\slfrac{1}{2}}\brackets{\partial M}} \leq C_{k, B}\, \norm{\phi}_{\Hcheck_A^k\brackets{\partial M}}$ for all $\phi \in \Cinfty\brackets{\partial M,E}\cap B$, and
    \item \label{DefEllipticBoundaryCondition2}
      $\Cinfty\brackets{\partial M,E} \cap B \subseteq \Hcheck^k_A\brackets{\partial M,E} \cap B$ is dense with respect to the~$\Hcheck^k_A$-norm.
  \end{enumerate}
\end{defi}
\begin{rem} \label{RemEllipticBoundaryConditions}
  \begin{enumerate}
    \item \label{RemEllipticBoundaryConditions1}
      We call the boundary condition right-elliptic, instead of elliptic, since we do not require that the adjoint boundary condition (see \cref{def:complementable-self-adjoint-bc}~(\ref{def:complementable-self-adjoint-bc-item1})) satisfies the properties~(\ref{DefEllipticBoundaryCondition1}) and (\ref{DefEllipticBoundaryCondition2}) in \cref{DefEllipticBoundaryCondition} as is the case for $\infty$-regular elliptic boundary conditions in the sense of \textcite[Definition~7.15]{Baer2012}. For the elliptic estimates (\cref{ThmEllipticEstimatesEllipticBoundaryCondition}) as well as the elliptic regularity (\cref{ThmBoundaryRegularityEllipticBoundaryCondition}) it is sufficient to consider right-elliptic boundary conditions as in \cref{DefEllipticBoundaryCondition}. 
    \item \label{RemEllipticBoundaryConditions4}
      Let~$B$ be a right-elliptic boundary condition, $k\in \N_0$, and $\phi \in \Hcheck^k_A\brackets{\partial M,E} \cap B$. By \cref{DefEllipticBoundaryCondition}~(\ref{DefEllipticBoundaryCondition2}) there exists a sequence $\brackets{\phi_j}\subset \Cinfty\brackets{\partial M,E} \cap B$ approximating $\phi$ in the $\Hcheck^k_A$-norm. Then $\brackets{\phi_j}$ is a Cauchy sequence in $\Hsp^{k+\slfrac{1}{2}}\brackets{\partial M,E}$ by \cref{DefEllipticBoundaryCondition}~(\ref{DefEllipticBoundaryCondition1}), hence $\phi\in 
    \Hsp^{k+\slfrac{1}{2}}\brackets{\partial M,E}$. We obtain $\Hcheck^k_A\brackets{\partial M,E} \cap B=\Hsp^{k+\slfrac{1}{2}}\brackets{\partial M,E} \cap B$. In particular, $B\subseteq \Hsp^{\slfrac{1}{2}}\brackets{\partial M,E}$. 
  \end{enumerate}
\end{rem}
\begin{thm}\label{ThmEllipticEstimatesEllipticBoundaryCondition}
  Let $k\in\N_0$ and let~$B$ be a right-elliptic boundary condition. Suppose~$\Dirac$ is elliptic. Then there exists for every compact $K\subseteq M$ a constant~$C_K$ such that
  \begin{equation}
    \norm{u}_{\Hsp^{k+1}}\leq C_K\, \brackets{\norm{\Dirac u}_{\Hsp^k}+ \norm{u}_{\Hsp^k}} \tag*{[\textit{elliptic estimate}]}
  \end{equation}
  for all $u\in \Ccinfty\brackets{M,E}$ with $\supp\brackets{u}\subseteq K$ and $\restrict{u}{\partial M}\in B$.
\end{thm}
\begin{rem}
  For the elliptic estimates in \cref{ThmEllipticEstimatesEllipticBoundaryCondition} it is sufficient to assume that the boundary condition~$B$ satisfies~(\ref{DefEllipticBoundaryCondition1}) in \cref{DefEllipticBoundaryCondition}. 
\end{rem}
\begin{proof}[Proof of \cref{ThmEllipticEstimatesEllipticBoundaryCondition}]
  Fix some~$k\in \N_0$, a right-elliptic boundary condition~$B$ and some compact subset~$K\subseteq M$. Let $\chi\colon M\to \R$ be a smooth cutoff function induced by a map as in \cref{EqDefCutOffFunctionChi}, and $u\in \Ccinfty\brackets{M,E}$ with $\supp\brackets{u}\subseteq K$ and $\restrict{u}{\partial M}\in B$. Let $C_{k,B}$ be a constant as in \cref{DefEllipticBoundaryCondition}~(\ref{DefEllipticBoundaryCondition1}). We write~$\lesssim$ for~$\leq$ modulo a constant which is independent of the section~$u$. We have
  \begin{equation} \label{EqProofEllipticEstimates1}
    \norm{u}_{\Hsp^{k+1}} \leq \norm{\brackets{1-\chi}u}_{\Hsp^{k+1}}+\norm{\brackets{1-\Emap \Rmap}\chi u}_{\Hsp^{k+1}}+\norm{\Emap \Rmap \chi u}_{\Hsp^{k+1}}.
  \end{equation} \medbreak
  The section $\brackets{1-\chi}u$ is supported in the compact set $K\setminus Z_{[0,\slfrac{r}{3})}\subset M\setminus \partial M$. We obtain with the interior elliptic estimates in \cref{PropInteriorEllipticEstimate}
  \begin{equation}
    \begin{split}
      \norm{\brackets{1-\chi}u}_{\Hsp^{k+1}}
      &\lesssim \norm{\Dirac \brackets{1-\chi}u}_{\Hsp^k}+\norm{\brackets{1-\chi}u}_{\Hsp^k} \\
      &\leq \norm{\brackets{1-\chi}\Dirac u}_{\Hsp^k}+\norm{\sqbrackets{\Dirac,\brackets{1-\chi}}u}_{\Hsp^k}+\norm{\brackets{1-\chi}u}_{\Hsp^k} \\
      &\lesssim \norm{\Dirac u}_{\Hsp^k}+\norm{u}_{\Hsp^k}.
    \end{split}
  \end{equation}
  In the last step, we used that $\sqbrackets{\Dirac,\brackets{1-\chi}}$ and $\brackets{1-\chi}$ are zero-order differential operators. \medbreak
  Since $\brackets{1-\Emap \Rmap}\chi u\in \Czinfty\brackets{Z_{[0,r)},E}$, we can apply \cref{PropEllipticEstimatesZeroatBoundary} and obtain for the second term in \cref{EqProofEllipticEstimates1} 
  \begin{equation} \label{EqProofEllipticEstimates2}
    \begin{split}
      \norm{\brackets{1-\Emap \Rmap}\chi u}_{\Hsp^{k+1}}
      &\lesssim \norm{\Dirac\brackets{1-\Emap \Rmap} \chi u}_{\Hsp^k}+\norm{\brackets{1-\Emap \Rmap} \chi u}_{\Hsp^k}\\
      &\leq \norm{\Dirac \chi u}_{\Hsp^k}+\norm{\chi u}_{\Hsp^k}+\norm{\Dirac \Emap \Rmap \chi u}_{\Hsp^k}+\norm{\Emap \Rmap \chi u}_{\Hsp^k}\\
      &\lesssim \norm{\Dirac u}_{\Hsp^k}+\norm{u}_{\Hsp^k}+\norm{\Emap \Rmap u}_{\Hsp^{k+1}}.
    \end{split}
  \end{equation}
  In the last step, we used \cref{PropExtensionDiffOperator} for the compact manifold~$Z_{\sqbrackets{0,r}}$. For the third term in \cref{EqProofEllipticEstimates1} and the last term in \cref{EqProofEllipticEstimates2}, we estimate
  \begin{equation}
    \begin{split}
      \norm{\Emap \Rmap u}_{\Hsp^{k+1}} 
      \lesssim \norm{\Rmap u}_{\Hsp^{k+\slfrac{1}{2}}\brackets{\partial M}}
      \leq C_{k,B} \norm{\Rmap u}_{\Hcheck^k_A\brackets{\partial M}}
      \lesssim \norm{\Dirac u}_{\Hsp^k}+\norm{u}_{\Hsp^k}.
    \end{split}
  \end{equation}
  Here we used \cref{PropExtensionMapEstimatesExtension}~(\ref{PropExtensionMap1}), condition~(\ref{DefEllipticBoundaryCondition1}) in \cref{DefEllipticBoundaryCondition}, and \cref{LemRestrictionMapEstimatesExtension}. 
\end{proof}
The following lemma strengthens \cref{lem:Ccinfty-dense-in-Dmaxk} for right-elliptic boundary conditions. The approximating compactly supported smooth sections can be chosen to satisfy the boundary condition. 
\begin{lem} \label{lem:approximation-by-smooth-domDB}
  Let $k\in \N_0$ and~$B$ be a boundary condition satisfying~(\ref{DefEllipticBoundaryCondition2}) in \cref{DefEllipticBoundaryCondition}. Let $u\in \dom\brackets{\DB}\cap \Hloc^k\brackets{M,E}$ with $\DB u\in \Hloc^k\brackets{M,F}$, and $g\in \Ccinfty\brackets{M,\R}$ which is constant at the boundary of~$M$. Then there exists an open relatively compact subset $U\subseteq M$ together with a sequence of smooth sections supported in~$U$ satisfying the boundary condition and approximating~$gu$ in the $\norm{\placeholder}_{\Dirac,\Hsp^k}$-norm. 
\end{lem}
\begin{proof}
  Let $k\in \N_0$, $u\in \dom\brackets{\DB}$ and $g\in \Ccinfty\brackets{M,\R}$ be as in the lemma. Fix some open relatively compact subset $U\subseteq M$ containing the support of~$g$ and the collar $Z_{[0,r)}$. Then
  \begin{equation}
    gu\in \dom\brackets{\DB}\cap \Hsp^k\brackets{M,E} \quad \text{and} \quad 
    \DB\brackets{gu}=\sqbrackets{\Dirac,g}u+g\DB u\in \Hsp^k\brackets{M,F}.
  \end{equation}
  Here we used that $gu\in \dom\brackets{\Dmax}$ by \cref{lem:gju-in-domDmax}, $\Rmap{gu}=\restrict{g}{\partial M} \Rmap u\in B$, $\sqbrackets{\Dirac,g}$ extends to $\Hsp^k\brackets{M,E}\to \Hsp^k\brackets{M,F}$ since~$g$ is compactly supported, and that $\sqbrackets{\DB,g}u=\sqbrackets{\Dirac,g}u$. In order to approximate~$gu$ by compactly supported smooth sections satisfying the boundary condition, we use the extension map in \cref{PropExtensionMapEstimatesExtension} and the restriction map in \cref{ThmRestrictionMap} 
  \begin{equation}
    \Emap\colon \Hcheck_A\brackets{\partial M,E} \To{} \dom\brackets{\Dmax}, \quad 
    \Rmap\colon \dom\brackets{\Dmax} \To{} \Hcheck_A\brackets{\partial M,E}.
  \end{equation}
  We write $gu=\brackets{1-\Emap \Rmap} \brackets{gu}+\Emap \Rmap \brackets{gu}$ and approximate both terms separately.\medbreak
  \textit{Approximation of $\brackets{1-\Emap \Rmap} \brackets{gu}$.} 
    Since~$gu$ is compactly supported and an element of $\dom\brackets{\Dmax;k}$, there exists by \cref{lem:Ccinfty-dense-in-Dmaxk} a sequence $\brackets{u_j'}\subset \Ccinfty\brackets{M,E}$ supported in~$U$ and converging to~$gu$ in the $\norm{\placeholder}_{\Dirac,\Hsp^k}$-norm. We define $u_j\coloneqq \brackets{1-\Emap \Rmap}u_j'\in \Czinfty\brackets{M,E}$ for $j\in \N$ and obtain by \cref{LemRestrictionMapEstimatesExtension} and \cref{PropExtensionMapEstimatesExtension}~(\ref{PropExtensionMap2})
    \begin{equation}
      \norm{u_j-u_\ell}_{\Dirac, \Hsp^k}
      \leq \norm{u_j'-u_\ell'}_{\Dirac, \Hsp^k}+\norm{\Emap \Rmap \brackets{u_j'-u_\ell'}}_{\Dirac, \Hsp^k}
      \leq C_1 \norm{u_j'-u_\ell'}_{\Dirac, \Hsp^k}
    \end{equation}
    for a suitable constant~$C_1$ and all $j,\ell\in \N$. Since~$\brackets{u_j'}$ converges in $\dom\brackets{\Dmax;k}$, the sequence $\brackets{u_j}$ is Cauchy in $\dom\brackets{\Dmax;k}$. It follows that $\brackets{u_j}$ converges to some $v\in \dom\brackets{\Dmax;k}$ since $\dom\brackets{\Dmax;k}$ is complete by \cref{rem:higher-Dmax-space-closed}. Moreover, we have again by \cref{LemRestrictionMapEstimatesExtension} and \cref{PropExtensionMapEstimatesExtension}~(\ref{PropExtensionMap2}) for $k=0$
    \begin{equation}
      \norm{u_j-\brackets{1-\Emap \Rmap}\brackets{gu}}_\Dirac
      \leq \norm{u_j'-gu}_\Dirac+\norm{\Emap \Rmap\brackets{u_j'-gu}}_\Dirac 
      \leq C_1\norm{u_j'-gu}_{\Dirac,\Hsp^k}
      \To{j\to \infty} 0,
    \end{equation}
    and it follows that $v=\brackets{1-\Emap \Rmap}\brackets{gu}$. \medbreak
  \textit{Approximation of $\Emap \Rmap \brackets{gu}$.} 
    Note that $\Rmap\brackets{gu}\in B$ and, by \cref{LemRestrictionMapEstimatesExtension} and the convergence of~$u_j'$ in the $\Hsp^k$-graph norm, $\Rmap\brackets{gu}\in\Hcheck_A^k\brackets{\partial M,E}$. By \cref{DefEllipticBoundaryCondition}~(\ref{DefEllipticBoundaryCondition2}) there exists a sequence $\brackets{\phi_j}\subset \Cinfty\brackets{\partial M,E}\cap B$ approximating~$\Rmap \brackets{gu}$ in the $\norm{\placeholder}_{\Hcheck^k_A}$-norm. We define $v_j\coloneqq \Emap \phi_j$ for $j\in \N$ and obtain as before
    \begin{equation}
      \begin{split}
        &\norm{v_j-v_\ell}_{\Dirac,\Hsp^k}
        =\norm{\Emap\brackets{\phi_j-\phi_\ell}}_{\Dirac,\Hsp^k}
        \leq C_2 \norm{\phi_j-\phi_\ell}_{\Hcheck^k_A} \quad \text{and}\\
        &\norm{v_j-\Emap \Rmap \brackets{gu}}_\Dirac=\norm{\Emap\brackets{\phi_j-\Rmap\brackets{gu}}}_\Dirac\leq C_2\norm{\phi_j-\Rmap \brackets{gu}}_{\Hcheck_A} \To{j\to \infty} 0,
      \end{split}
    \end{equation}
    for all $j,\ell\in \N$ and a suitable constant~$C_2$. It follows that $\brackets{v_j}$ converges to $\Emap \Rmap \brackets{gu}$ in the $\norm{\placeholder}_{\Dirac,\Hsp^k}$-norm. Note that the restriction of~$v_j$ to the boundary of~$M$ satisfies the boundary condition and that $\supp\brackets{v_j}\subseteq Z_{[0,\slfrac{2r}{3}]}\subseteq U$ for all $j\in \N$. 
\end{proof}
The following two corollaries are immediate consequences of \cref{lem:approximation-by-compactly-supported-sections}, \cref{lem:approximation-by-smooth-domDB} and \cref{ThmEllipticEstimatesEllipticBoundaryCondition} for $k=0$.
\begin{cor} \label{cor:approximation-elliptic-bc}
  Let~$B$ be a boundary condition satisfying~(\ref{DefEllipticBoundaryCondition2}) in \cref{DefEllipticBoundaryCondition} for~$k=0$. Then the unbounded operator~$\DB\colon \dom\brackets{\DB}\to \Ltwo\brackets{M,F}$ is the $\Ltwo$-closure of 
      \begin{equation}
        \Dirac\colon \Ccinfty\brackets{M,E;B}\coloneqq \set{u\in \Ccinfty\brackets{M,E}\given \restrict{u}{\partial M}\in B} \To{} \Ltwo\brackets{M,F}.
      \end{equation}
\end{cor}
\begin{cor} \label{cor:domain-elliptic-boundary-condition-M-compact}
  Suppose the manifold~$M$ is compact and the differential operator~$\Dirac$ is elliptic. Let~$B$ be a right-elliptic boundary condition. Then the domain of the unbounded operator $\Dirac_B$ is given by
  \begin{equation}
    \dom\brackets{\Dirac_B}=\Hsp^1\brackets{M,E;B}\coloneqq \overline{\Ccinfty\brackets{M,E;B}}^{\norm{\placeholder}_{\Hsp^1}}.
  \end{equation}
\end{cor}
\begin{thm}[Higher elliptic regularity] \label{ThmBoundaryRegularityEllipticBoundaryCondition}
  Let~$\Dirac$ be elliptic, $B$ a right-elliptic boundary condition and~$k\in \N_0$. Then the following implication holds:
  \begin{equation}
      u\in \dom\brackets{\DB} \cap \Hloc^k\brackets{M,E} \quad \text{and} \quad 
      \DB u \in \Hloc^k\brackets{M,F} 
    \quad \Longrightarrow \quad u\in\Hloc^{k+1}\brackets{M,E}.
  \end{equation}
\end{thm}
\begin{proof}
  Let $u\in \dom\brackets{\DB} \cap \Hloc^k\brackets{M,E}$ with $\DB u \in \Hloc^k\brackets{M,F}$ and $g\in \Ccinfty\brackets{M,\R}$ which is constant at the boundary of~$M$. By \cref{lem:approximation-by-smooth-domDB} there exist an open relatively compact subset $U\subseteq M$ and a sequence $\brackets{u_j}\subset \Ccinfty\brackets{M,E}$ supported within~$U$ converging to~$gu$ in $\dom\brackets{\Dmax;k}$ and satisfying $\restrict{u_j}{\partial M}\in B$ for all $j\in\N$. Then $\brackets{u_j}$ is a Cauchy sequence in~$\Hsp^{k+1}\brackets{M,E}$ by the elliptic estimates in \cref{ThmEllipticEstimatesEllipticBoundaryCondition} for~$K=\overline{U}$, hence~$\brackets{u_j}$ converges to some $v\in \Hsp^{k+1}\brackets{M,E}$. Since $\brackets{u_j}$ converges in $\Hsp^k\brackets{M,E}$ to~$gu$, it follows that $gu=v\in \Hsp^{k+1}\brackets{M,E}$, hence $u\in \Hloc^{k+1}\brackets{M,E}$.  
\end{proof}
\begin{cor} \label{CorEllipticRegularity}
  Suppose $E=F$ and $\Dirac$ is elliptic. Let~$B$ be a right-elliptic boundary condition. Then $\dom\brackets{\Dirac_B^k} \subseteq \Hloc^k\brackets{M,E}$ for all $k\in \N$. Moreover, if $u\in \dom\brackets{\Dirac_B^k}$ for all $k\in \N$, then the section~$u$ is already smooth.
\end{cor}
Here $\Dirac_B^k$ is the $k$-fold composition of the unbounded operator~$\DB$. This means its domain $\dom\brackets{\Dirac_B^k}$ is given by
  \begin{equation} \label{EqDesdomDk}
    \set[\big]{u\in \Ltwo\brackets{M,E}\given u\in \dom\brackets{\DB}, \DB u\in \dom\brackets{\DB},\dots,\DB^{k-1} u\in \dom\brackets{\DB}}.
  \end{equation}
\begin{proof}
  The case $k=1$ holds by \cref{ThmBoundaryRegularityEllipticBoundaryCondition}. We proceed by induction on~$k$. By the induction hypothesis and the definition of $\dom\brackets{\DB^{k+1}}$ in \cref{EqDesdomDk}, every~$u\in \dom\brackets{\DB^{k+1}}$ satisfies 
  \begin{equation}
    \begin{split}
      u\in \dom\brackets{\Dirac_B^k}\subseteq \Hloc^k\brackets{M,E} \quad \text{and} \quad
      \DB u\in \dom\brackets{\Dirac_B^k}\subseteq \Hloc^k\brackets{M,E},
    \end{split}
  \end{equation}
  hence~$u\in \Hloc^{k+1}\brackets{M,E}$ by the elliptic regularity in \cref{ThmBoundaryRegularityEllipticBoundaryCondition}. This proves the first assertion. If~$u\in \dom\brackets{\Dirac_B^k}\subseteq \Hloc^k\brackets{M,E}$ for all $k \in \N$, we obtain by the Sobolev embedding theorem in \cref{PropSobolevEmbeddingRellich} that $g u\in \Ccinfty\brackets{M,E}$ for all $g\in \Ccinfty\brackets{M,\R}$, hence the section~$u$ is smooth.
\end{proof}
\subsection{Complementable and self-adjoint boundary conditions}
\label{SubSecSelfAdjBoundaryConditions}
If the first-order $\A$-linear differential operator~$\Dirac$ is formally self-adjoint and~$B$ is a boundary condition for~$\Dirac$, then the induced closed unbounded operator given in \cref{ThmBoundaryCondition} is not necessarily self-adjoint. To ensure this, we introduce the notions of complementable and self-adjoint boundary conditions in \cref{def:complementable-self-adjoint-bc} \cite[cf.][Section~7.2]{Baer2012}, and show in \cref{thm:self-adjoint-regular-boundary} that the unbounded operator associated to a formally self-adjoint~$\Dirac$ together with a complementable self-adjoint boundary condition is self-adjoint and regular. The proof is based on the localization criterion of \textcite[Theorem~1.1]{Kaad2011} (see \cref{ThmCriterionSelfAdjointAnalytic}) and the localization principle for bundles of Hilbert $\A$-modules in \cref{SubSubSecSelfAdjRegularLocalizationHilbertModuleBundles}. We follow the approach used for manifolds without boundary in \cite[Theorem~1.14]{Ebert2016}. As a corollary we obtain that the unbounded operator~$\DB$ is regular if the boundary condition~$B$ is complementable. \medbreak
Given some state~$\rho$ of the $\Cstar$-algebra~$\A$, we denote by $E^\rho$, $\Dirac_\rho$ and $A_\rho$ the localizations of~$E$, $\Dirac$ and~$A$, respectively (see \cref{SubSubSecSelfAdjRegularLocalizationHilbertModuleBundles}). Note that~$\Dirac_\rho$ is boundary symmetric with respect to the vector field~$T$, and~$A_\rho$ is an adapted boundary operator for~$\Dirac_\rho$. If~$\Dirac$ is formally self-adjoint, then so is~$\Dirac_\rho$. We start with a generalization of \cite[Lemma~1.18]{Ebert2016}:
\begin{lem} \label{lem:canonical-isometries}
  Let~$\rho$ be a state of the $\Cstar$-algebra~$\A$. Then there exist canonical isometric embeddings $\Phi\colon \Ltwo\brackets{M,E}^{\rho}\to \Ltwo\brackets{M,E^\rho}$,
  \begin{equation}
    \check{\Phi}\colon \Hcheck_A\brackets{\partial M,E}^\rho\To{} \Hcheck_{A_\rho}\brackets{\partial M, E^\rho} 
    \quad \text{and} \quad
    \hat{\Phi}\colon \Hhat_A\brackets{\partial M,E}^\rho\To{} \Hhat_{A_\rho}\brackets{\partial M, E^\rho}.
  \end{equation}
  Moreover, the subspaces
  \begin{align} \label{EqIotaCccinftyDense}
    \Phi\brackets{\Ccinfty\brackets{M,E}\odot_\A H_\rho}\subseteq \overline{\Ccinfty\brackets{M,E^\rho}}^{\norm{\placeholder}_{\Dirac_\rho}}
    \;\mathrel{\text{and}}\;
    \Phi\brackets{\Cccinfty\brackets{M,E}\odot_\A H_\rho}\subseteq \overline{\Cccinfty\brackets{M,E^\rho}}^{\norm{\placeholder}_{\Dirac_\rho}} 
  \end{align} 
  are both dense with respect to the graph norm of~$\Dirac_\rho$. In particular, the maps $\Phi$, $\check{\Phi}$ and~$\hat{\Phi}$ are surjective. Moreover, 
  \begin{equation}
      \Rmap_\rho\Phi\brackets{u\otimes h}=\check{\Phi}\brackets{\Rmap u\otimes h}, \quad
      \Emap_\rho\check{\Phi}\brackets{\phi\otimes h}=\Phi\brackets{\Emap\phi\otimes h},
  \end{equation}
  for all $u\in\dom\brackets{\Dmax}$, $\phi\in\Hcheck_A\brackets{\partial M,E}$ and $h\in H_\rho$. Here $H_\rho$ is the Hilbert space given in the GNS representation associated to the state~$\rho$ (see \cref{SubSubSecLocalizationHilbertModules}). 
\end{lem}
\begin{proof}
  For $\A=\C$, localization is canonically the identity, so the assertions are immediate. We therefore consider the case of finitely generated projective fibers. We define 
    \begin{equation} \label{eq:def-Phi0}
      \Phi_0\colon \Ccinfty\brackets{M,E}\odot_\A H_\rho \To{} \Ltwo\brackets{M,E^\rho},\quad \Phi_0\brackets{u\otimes x}\brackets{p}\coloneqq u\brackets{p}\otimes x\in E^\rho_p.
    \end{equation}
    By definition of the inner product on $\Ltwo\brackets{M,E}\otimes_\A H_\rho$ and $\Ltwo\brackets{M,E^\rho}$, the map $\Phi_0$ preserves the $\Ltwo$-inner products as in the proof of \cite[Lemma 1.18]{Ebert2016}, and therefore extends to an isometric embedding $\Phi\colon \Ltwo\brackets{M,E}^{\rho}\to \Ltwo\brackets{M,E^\rho}$.\medbreak 
    We continue with the proof that any $u\in \Ccinfty\brackets{M,E^\rho}$ can be approximated in the graph norm of~$\Dirac_\rho$ by elements of $\Phi\brackets{\Ccinfty\brackets{M,E}\odot_\A H_\rho}$. By a partition of unity argument as well as the fact that the Hilbert $\A$-module~$P$ is finitely generated and projective, we can assume without loss of generality that $M=\set{x\in \R^n \given x_1\geq 0}\eqqcolon \mathbb{H}^n$ or $M=\R^n$, and $E=M \times \A$. We focus on $M=\mathbb{H}^n$, and it suffices by the considerations in the proof of \cite[Lemma~1.18]{Ebert2016} to show the following statement: Any compactly supported smooth function $u\colon \mathbb{H}^n \to H_\rho$ with values in a fixed finite-dimensional subspace $H_0\subseteq H_\rho$ can be approximated in the $C^1$-norm by functions of the form $p\mapsto \pi_\rho\brackets{v\brackets{p}}x$ for $v\in \Ccinfty\brackets{\mathbb{H}^n,\A}$ and $x\in H_\rho$.\medbreak
    We follow the proof in \cite[Lemma~1.18]{Ebert2016}. Fix a nonzero compactly supported smooth function $u\colon \mathbb{H}^n\to H_0\subseteq H_\rho$, an orthonormal basis $\set{x_1,\dots,x_r}$ of~$H_0$ and some $\epsilon>0$. Let $x_\rho \in H_\rho$ be the cyclic unit vector as in \cref{SubSubSecLocalizationHilbertModules}. Then there exist $a_1,\dots,a_r\in \A$ such that 
    \begin{equation} \label{EqProofCritSelfAdjointaj}
      \norm{\pi_\rho\brackets{a_j}x_\rho-x_j}<\brackets{\sqrt{r} \norm{u}_{C^1}}^{-1}\epsilon
    \end{equation}
    for all $j\in \set{1,\dots,r}$. Let $\sigma\colon H_0\to \A$ be the linear map given by $x_j\mapsto a_j$ for all $j\in \set{1,\dots,r}$. Then the operator norm of $\Psi\colon H_0\to H_\rho$, defined via $x \mapsto \pi_\rho\brackets{\sigma\brackets{x}}x_\rho-x$, is less than $\epsilon \norm{u}_{C^1}^{-1}$. We define $v\colon \mathbb{H}^n\to \A$ by $v\brackets{p}\coloneqq \sigma\brackets{u\brackets{p}}$, and obtain 
    \begin{equation}
      \norm{\pi_\rho\brackets{v\brackets{\placeholder}}x_\rho-u\brackets{\placeholder}}_{C^1}
      =\norm{\Psi\brackets{u}}_{C^1}
      \leq \opnorm{\Psi} \norm{u}_{C^1} <\epsilon.
    \end{equation} \medbreak
    This finishes the proof that $\Phi\brackets{\Ccinfty\brackets{M,E}\odot_\A H_\rho}\subseteq \overline{\Ccinfty\brackets{M,E^\rho}}^{\norm{\placeholder}_{\Dirac_\rho}}$ is dense with respect to the graph norm of~$\Dirac_\rho$. The proof of the corresponding statement about sections with compact support in the interior of~$M$ is similar. We obtain in particular that any $u\in \Ccinfty\brackets{M,E^\rho}$ can be approximated by elements in $\Phi\brackets{\Ccinfty\brackets{M,E}\odot_\A H_\rho}$ in the $\Ltwo$-norm. Therefore, the map~$\Phi$ has dense range, hence is surjective since it is an isometric embedding.\medbreak
    On the closed boundary~$\partial M$, the canonical $\Ltwo$-identification intertwines the boundary operators on smooth elementary tensors. By the density in the graph norm proved above, this identity extends to their self-adjoint closures. Their functional calculi are therefore compatible with localization. The definitions of the hybrid inner products then show that the analogous map on elementary tensors of smooth boundary sections extends to the isometric embeddings~$\hat{\Phi}$ and~$\check{\Phi}$. Applying the same approximation argument to~$A_\rho$ on~$\partial M$, whose graph norm is equivalent to the $\Hsp^1$-norm, and using that $\Hsp^1\brackets{\partial M,E^\rho}$ embeds continuously and densely into both hybrid spaces, we obtain that~$\check{\Phi}$ and~$\hat{\Phi}$ have dense range and are therefore surjective.\medbreak
    The restriction and extension maps $\Rmap_\rho$ and $\Emap_\rho$ are well-defined since the analytic setup of \cref{sec:Analytic-foundations} applies to bundles of Hilbert spaces. The restriction identity holds for smooth elementary tensors and extends by graph-norm density. The functional calculi of~$A$ and~$A_\rho$ are compatible with localization. Consequently, the extension identity follows for smooth boundary data from the definition of the extension maps and extends by continuity.
\end{proof}
Let~$B\subseteq \Hcheck_A\brackets{\partial M,E}$ be some boundary condition and~$\rho$ a state of the $\Cstar$-algebra~$\A$. We define the \textit{localized boundary condition} $B_\rho\coloneqq \check{\Phi}\brackets{B\otimes_\A H_\rho}$. Since~$B$ is a closed $\A$-submodule of $\Hcheck_A\brackets{\partial M, E}$ and $\check{\Phi}$ is an isometric embedding (\cref{lem:canonical-isometries}), $B_\rho$ is a closed linear subspace of $\Hcheck_{A_\rho}\brackets{\partial M, E^\rho}$, hence a boundary condition for~$\Dirac_\rho$.
\begin{defi} \label{def:complementable-self-adjoint-bc}
  Let~$B\subseteq \Hcheck_A\brackets{\partial M,E}$ be a boundary condition for~$\Dirac$ and $\tilde{A}$ some boundary operator adapted to the formal adjoint~$\Dirac^\dagger$. 
  \begin{enumerate}
    \item \label{def:complementable-self-adjoint-bc-item1}
      The \textit{adjoint boundary condition} of~$B$ is defined as
      \begin{equation}
        B^\ad\coloneqq \set[\big]{\psi\in \Hcheck_{\tilde{A}}\brackets{\partial M,F}\given \pairing{\sigma_\Dirac\brackets{\tau}\phi}{\psi}=0 \, \forall \phi\in B}.
      \end{equation}
    \item \label{def:complementable-self-adjoint-bc-item2}
      We call~$B$ \textit{complementable} if $\brackets{B^\ad}^\ad=B$ and $\brackets{B_\rho}^\ad=\brackets{B^\ad}_\rho$ for every state~$\rho$ of the $\Cstar$-algebra~$\A$. 
    \item \label{def:complementable-self-adjoint-bc-item3}
      Suppose~$\Dirac$ is formally self-adjoint (in particular $E=F$). We call~$B$ \textit{self-adjoint} if $B=B^\ad$ for the adapted operator $\tilde{A}=A$.  
  \end{enumerate}
\end{defi}
In \cref{def:complementable-self-adjoint-bc}~(\ref{def:complementable-self-adjoint-bc-item1}) $\pairing{\placeholder}{\placeholder}$ denotes the perfect pairing $\Hhat_{\tilde{A}}\brackets{\partial M, F} \times \Hcheck_{\tilde{A}}\brackets{\partial M, F} \to \A$ in \cref{LemPerfectPairing} which is well-defined since $\sigma_{\Dirac}\brackets{\tau}$ extends to a bounded operator $\Hcheck_A\brackets{\partial M, E}\to \Hhat_{\tilde{A}}\brackets{\partial M, F}$ by \cref{LemGreensformulaExtension}~(\ref{LemGreensformulaExtension1}). The definition of the adjoint boundary condition is motivated by Green's formula in \cref{ThmRestrictionMap}. The adjoint boundary condition defines a boundary condition for~$\Dirac^\dagger$, and we will see in \cref{cor:regular} that the unbounded operator associated to $\Dirac^\dagger$ with the adjoint boundary condition~$B^\ad$ is indeed the adjoint of~$\Dirac_B$. 
\begin{rem} \label{rem:complementable-always-when-Hilbert-space}
  \begin{enumerate}
    \item \label{rem:complementable-always-when-Hilbert-space1}
      The boundary conditions $B=\set{0}$ and $B=\Hcheck_A\brackets{\partial M,E}$ are both complementable for~$\Dirac$. Here we use the surjectivity of the canonical map~$\check{\Phi}$ in \cref{lem:canonical-isometries}, applied to~$\Dirac$ and its formal adjoint.
    \item \label{rem:complementable-always-when-Hilbert-space2}
      Suppose $\A=\C$. Then every boundary condition~$B$ for~$\Dirac$ is complementable: We obtain by Green's formula (\cref{LemGreensFormula}), the trace properties in \cref{ThmRestrictionMap} and the same argument as in \cite[Section~7.2]{Baer2012} $\brackets{\DB}^\ad=\brackets{\Dirac^\dagger}_{B^\ad}$. Since~$\DB$ is regular as a densely defined closed operator on a Hilbert space, it follows by \cref{LemBasicPropertiesRegular}~(\ref{LemBasicPropertiesRegular2})
      \begin{equation}
        \Dirac_{\brackets{B^\ad}^\ad}
        =\brackets{\brackets{\Dirac^\dagger}_{B^\ad}}^\ad
        =\brackets{\brackets{\DB}^{\ad}}^{\ad}
        =\DB,
      \end{equation}
      hence $\brackets{B^\ad}^\ad=B$ by surjectivity of the trace map. The compatibility with localizations is automatic for $\A=\C$, since the only localization is canonically the identity.
  \end{enumerate}
\end{rem}
\begin{thm} \label{thm:self-adjoint-regular-boundary}
  Let~$\Dirac$ be formally self-adjoint (in particular $E=F$) and let $B\subseteq \Hcheck_A\brackets{\partial M, E}$ be a complementable self-adjoint boundary condition for~$\Dirac$. Then the unbounded operator
  \begin{equation}
    \DB\colon \dom\brackets{\DB} \To{} \Ltwo\brackets{M, E}
  \end{equation}
  is self-adjoint and regular.
\end{thm}
We obtain by the localization criterion of \textcite{Kaad2011} and \cref{lem:canonical-isometries}:
\begin{lem} \label{lem:criterion-self-adjoint-regular-boundary}
  Let~$\Dirac$ be formally self-adjoint and let~$B$ be a self-adjoint boundary condition for~$\Dirac$. The unbounded operator $\DB\colon \dom\brackets{\DB}\to \Ltwo\brackets{M,E}$ is self-adjoint and regular if and only if $\brackets{\Dirac_\rho}_{B_\rho}\colon \dom\brackets{\brackets{\Dirac_\rho}_{B_\rho}}\to \Ltwo\brackets{M,E^\rho}$ is self-adjoint for every state~$\rho$ of the $\Cstar$-algebra~$\A$.
\end{lem}
\begin{proof}
  Note that~$\DB$ is densely defined and closed by \cref{ThmBoundaryCondition}, and symmetric by Green's formula and the self-adjointness of~$B$. The criterion of \textcite{Kaad2011} in \cref{ThmCriterionSelfAdjointAnalytic} states that $\DB$ is self-adjoint and regular if and only if the closure of 
  \begin{equation}
    \DB \odot_\A \id_{H_\rho} \colon \dom\brackets{\DB}\odot_\A H_\rho \To{} \Ltwo\brackets{M,E}^\rho
  \end{equation}
  is self-adjoint for every state~$\rho$ of the $\Cstar$-algebra~$\A$. Since $\Phi\colon \Ltwo\brackets{M,E}^\rho \to \Ltwo\brackets{M,E^\rho}$ is a surjective isometric embedding, the closure of $\DB\odot_\A \id_{H_\rho}$ is self-adjoint if and only if the closure of 
  \begin{equation}
    \brackets{\Dirac_\rho}_{B_\rho}\colon \Phi\brackets{\dom\brackets{\DB}\odot_\A H_\rho}\To{} \Ltwo\brackets{M,E^\rho}
  \end{equation}
  is self-adjoint. Here we used that $\Phi\brackets{\dom\brackets{\DB}\odot_\A H_\rho}\subseteq \dom\brackets{\brackets{\Dirac_\rho}_{B_\rho}}$ and that $\Dirac_\rho\comp \Phi=\Phi\comp \brackets{\Dirac\odot_\A \id_{H_\rho}}$ on $\Ccinfty\brackets{M,E}\odot_\A H_\rho$ (as can be seen in local trivializations) and therefore by \cref{prop:smooth-compact-dense-in-domDmax} and \cref{lem:canonical-isometries} also on $\dom\brackets{\DB}\odot_\A H_\rho \subseteq \dom\brackets{\Dmax}\odot_\A H_\rho$.\medbreak
  It remains to show that 
  \begin{equation}
    \Phi\brackets{\dom\brackets{\DB}\odot_\A H_\rho}\subseteq \dom\brackets{\brackets{\Dirac_\rho}_{B_\rho}}
  \end{equation}
  is dense with respect to the graph norm of~$\Dirac_\rho$.
    Let~$u\in \dom\brackets[\big]{\brackets{\Dirac_\rho}_{B_\rho}}$. Then, we obtain by \cref{ThmRestrictionMap} and \cref{lem:canonical-isometries}
    \begin{equation}
      u_0\coloneqq \Emap_\rho\brackets{\Rmap_\rho u}-u\in \ker\brackets{\Rmap_\rho}
      =\overline{\Cccinfty\brackets{M,E^\rho}}^{\norm{\placeholder}_{\Dirac_\rho}}
      =\overline{\Phi\brackets{\Cccinfty\brackets{M,E}\odot_\A H_\rho}}^{\norm{\placeholder}_{\Dirac_\rho}},
    \end{equation}
    hence~$u_0$ can be approximated by elements in $\Phi\brackets{\dom\brackets{\DB}\odot_\A H_\rho}$ in the graph norm of~$\Dirac_\rho$. It remains to show that $\Emap_\rho\brackets{\Rmap_\rho u}$ admits such an approximation as well. By \cref{ConstLocalizationAnalytic}~(\ref{ConstLocalizationAnalytic-Iota}), we have that $\iota\brackets{B}\subseteq B\otimes_\A H_\rho$ is dense, and we obtain
    \begin{equation}
      \Rmap_\rho u \in B_\rho= \check{\Phi}\brackets{B\otimes_\A H_\rho}= \check{\Phi}\brackets[\big]{\overline{\iota\brackets{B}}}. 
    \end{equation}
    Let~$\brackets{\phi_j}$ be a sequence in~$B$ such that $\check{\Phi}\brackets{\phi_j\otimes x_\rho}$ approximates~$\Rmap_\rho u$ in $\Hcheck_{A_\rho}\brackets{\partial M, E^\rho}$. Here~$x_\rho$ is the distinguished cyclic unit vector given in \cref{SubSubSecLocalizationHilbertModules}. Using the extension identity in \cref{lem:canonical-isometries} and the estimate in \cref{PropExtensionMapEstimatesExtension}, we obtain a constant~$C$ such that for all $j\in\N$
    \begin{equation}
      \norm{\Emap_\rho\brackets{\Rmap_\rho u}-\Phi\brackets{\brackets{\Emap \phi_j}\otimes x_\rho}}_{\Dirac_\rho}
      =\norm{\Emap_\rho\brackets{\Rmap_\rho u-\check{\Phi}\brackets{\phi_j\otimes x_\rho}}}_{\Dirac_\rho}
      \leq C\norm{\Rmap_\rho u-\check{\Phi}\brackets{\phi_j\otimes x_\rho}}_{\Hcheck_{A_\rho}}.
    \end{equation}
    This proves that $\Phi\brackets{\Emap \phi_j\otimes x_\rho}\in\Phi\brackets{\dom\brackets{\DB}\odot_\A H_\rho}$ approximates $\Emap_\rho\brackets{\Rmap_\rho u}$ in the graph norm of~$\Dirac_\rho$, and the lemma is proved.
\end{proof}
\begin{proof}[Proof of \cref{thm:self-adjoint-regular-boundary}]
  Let~$B$ be a complementable self-adjoint boundary condition for~$\Dirac$, and~$\rho$ some state of the $\Cstar$-algebra~$\A$. By \cref{lem:criterion-self-adjoint-regular-boundary} we have to show that $\brackets{\Dirac_\rho}_{B_\rho}\colon \dom\brackets{\brackets{\Dirac_\rho}_{B_\rho}}\to \Ltwo\brackets{M,E^\rho}$ is self-adjoint. Since~$B$ is complementable and self-adjoint, we obtain $\brackets{B_\rho}^\ad=\brackets{B^\ad}_\rho=B_\rho$, hence the localized boundary condition is self-adjoint. From now on we omit the subscript~$\rho$ to improve readability. We have to show that the Hilbert spaces
    \begin{equation} 
      \begin{split}
        &\dom\brackets{\DB}
        \overset{B \text{ self-adjoint}}{=} \set[\big]{v\in \dom\brackets{\Dmax}\given \pairing{\sigma_{\Dirac}\brackets{\tau}\phi}{\Rmap v}=0 \:\forall \phi\in B} \quad \text{and}\\
        &\dom\brackets{\brackets{\DB}^\ad} 
        \overset{\text{def.}}{=}
        \set[\big]{v\in \Ltwo\brackets{M,E}\given \exists w\in\Ltwo\brackets{M,E}\colon \Ltwoscalarproduct{\DB u}{v}\!=\!\Ltwoscalarproduct{u}{w} \:\forall u\in \dom\brackets{\DB}}
      \end{split}
    \end{equation} 
    coincide. \medbreak
    %
      Fix $v\in \dom\brackets{\DB}$. We calculate for $w\coloneqq \DB v\in \Ltwo\brackets{M,E}$ and $u\in \dom\brackets{\DB}$
      \begin{equation}
        \Ltwoscalarproduct{\DB u}{v}
        =\Ltwoscalarproduct{u}{\DB v}-\pairing{\sigma_\Dirac\brackets{\tau}\Rmap u}{\Rmap v}
        =\Ltwoscalarproduct{u}{w},
      \end{equation}
      hence $v\in \dom\brackets{\brackets{\DB}^\ad}$. In the first step we used Green's formula (\cref{ThmRestrictionMap}), $\Dirac=\Dirac^\dagger$ and $\DB\subseteq \Dmax$, and in the second step $\Rmap u \in B$ and that~$B$ is a self-adjoint boundary condition in the sense of \cref{def:complementable-self-adjoint-bc}~(\ref{def:complementable-self-adjoint-bc-item3}). \medbreak
    %
      Fix~$v\in \dom\brackets[\big]{\brackets[\big]{\DB}^{\ad}}$. Since~$\Dirac_{\mathrm{cc}}\subseteq \DB$ and~$\Dirac=\Dirac^\dagger$, we have $\brackets{\DB}^{\ad}\subseteq \brackets{\Dirac_{\mathrm{cc}}}^{\ad}=\Dmax$ and therefore $v\in \dom\brackets{\Dmax}$ with $\brackets{\DB}^{\ad}\,v=\Dmax v$. We obtain by Green's formula in \cref{ThmRestrictionMap}, $\Dirac=\Dirac^\dagger$ and the definition of $\dom\brackets[\big]{\brackets{\DB}^{\ad}}$
      \begin{equation} \label{EqFormulaLeftInclusion}
        \pairing{\sigma_\Dirac\brackets{\tau}\Rmap u}{\Rmap v}
        =-\Ltwoscalarproduct{\DB u}{v}+\Ltwoscalarproduct[\big]{u}{\Dmax v}
        =\Ltwoscalarproduct{u}{\brackets{-\brackets{\DB}^\ad+\Dmax} v}
        =0
      \end{equation}
      for all $u\in \dom\brackets{\DB}\subseteq \dom\brackets{\Dmax}$. Since we can extend by \cref{PropExtensionMapEstimatesExtension} any~$\phi \in B$ by the extension map to an element in $\dom\brackets{\DB}$, \cref{EqFormulaLeftInclusion} yields that $v\in \dom\brackets{\DB}$, and the theorem is proved.
\end{proof}
\begin{cor} \label{cor:regular}
  Let~$B$ be a complementable boundary condition for~$\Dirac$. Then the unbounded operator~$\DB\colon \dom\brackets{\DB}\to \Ltwo\brackets{M,F}$ is regular, and its adjoint is given by the unbounded operator $\brackets{\Dirac^\dagger}_{B^\ad}\colon \dom\brackets{\brackets{\Dirac^\dagger}_{B^\ad}}\to \Ltwo\brackets{M,E}$. 
\end{cor}
\begin{proof}
  Let~$B$ be a complementable boundary condition as in the corollary and~$\tilde{A}$ a boundary operator adapted to~$\Dirac^\dagger$. We consider the formally self-adjoint boundary symmetric first-order differential operator
  \begin{equation}
    \mathcal{P}\coloneqq 
      \begin{pmatrix}
        0 & \Dirac^\dagger\\
        \Dirac & 0
      \end{pmatrix}
      \colon \Cinfty\brackets{M,E\oplus F}\To{} \Cinfty\brackets{M,E\oplus F}
  \end{equation}
  with adapted boundary operator $A\oplus \tilde{A}$, and the boundary condition $B\oplus B^\ad\subseteq \Hcheck_A\brackets{\partial M,E}\oplus \Hcheck_{\tilde{A}}\brackets{\partial M,F}\cong \Hcheck_{A\oplus \tilde{A}}\brackets{\partial M,E\oplus F}$. Since~$B$ is complementable, the boundary condition $B\oplus B^\ad$ is complementable and self-adjoint by
  \begin{equation}
    \begin{split}
      &\brackets{B\oplus B^\ad}^\ad=\brackets{B^\ad}^\ad\oplus B^\ad=B\oplus B^\ad, \text{ and}\\
      &\brackets{\brackets{B\oplus B^\ad}_\rho}^\ad
      =\brackets{\brackets{B^\ad}_\rho}^\ad\oplus \brackets{B_\rho}^\ad
      =B_\rho \oplus \brackets{B^\ad}_\rho
      =\brackets{\brackets{B\oplus B^\ad}^\ad}_\rho
    \end{split}
  \end{equation}
  for every state~$\rho$ of the $\Cstar$-algebra~$\A$. Here we used that the localization~$B_\rho$ is complementable by \cref{rem:complementable-always-when-Hilbert-space}~(\ref{rem:complementable-always-when-Hilbert-space2}). We apply \cref{thm:self-adjoint-regular-boundary} and obtain that $\mathcal{P}_{B\oplus B^\ad}$ is self-adjoint and regular, hence~$\Dirac_B$ is regular with adjoint given by $\brackets{\Dirac^\dagger}_{B^\ad}$. 
\end{proof}
%
\section{Index theory} \label{sec:index-theory}
In this section we show that a formally self-adjoint boundary symmetric first-order elliptic differential operator equipped with a right-elliptic complementable self-adjoint boundary condition gives rise to a Fredholm operator in the sense of \cref{DefFrehdom}, provided it is invertible at infinity (\cref{def:invertible-at-infinity,thmFredholm}). In the presence of a grading and a Real structure we obtain by \cref{con:fredholm-index} an associated class in the Real K-theory of the underlying Real $\Cstar$-algebra. Moreover, we prove a splitting theorem in \cref{subsec:splitting_theorem} in the spirit of \cite[Theorem~8.17]{Baer2012}. \medbreak
\begin{setup} \label{setup:index-theory}
  Let~$M$ be a Riemannian manifold with compact boundary~$\partial M$, $\A$ a graded Real unital $\Cstar$-algebra, $E\to M$ a bundle of finitely generated projective graded Real Hilbert $\A$-modules equipped with an $\A$-linear metric connection, and $\Dirac\colon \Cinfty\brackets{M,E} \to \Cinfty\brackets{M,E}$ an odd Real first-order $\A$-linear differential operator such that $\brackets{M,\Dirac}$ is complete. Suppose~$\Dirac$ is boundary symmetric with respect to some vector field~$T$ along~$\partial M$ pointing into the interior of~$M$.
\end{setup}
\begin{rem}
  In contrast to the previous sections, we assume in \cref{setup:index-theory} that~$E$ is a bundle of finitely generated projective Hilbert $\A$-modules. This means in the case $\A=\C$ that~$E$ is a vector bundle with finite-dimensional fibers and not just a bundle of Hilbert spaces. The reason is that we need Rellich's theorem (\cref{PropSobolevEmbeddingRellich}~(\ref{PropRellich-Item})) in the proof of \cref{thmFredholm}.
\end{rem}
\subsection{The higher index} \label{subseq:higher_index}
\begin{defi} \label{def:invertible-at-infinity}
  We call~$\Dirac$ \textit{invertible at infinity} if there exist a compact subset $K\subseteq M$ and a constant~$C>0$ such that 
  \begin{equation} \label{eq:invertible-at-infinity}
    \Ltwoscalarproduct{\Dirac u}{\Dirac u}\geq C\Ltwoscalarproduct{u}{u} \quad 
  \end{equation}
  for all $u\in \Ccinfty\brackets{M,E}$ with $\supp\brackets{u}\cap K=\emptyset$. 
\end{defi}
\begin{rem} \label{rem:invertible-at-infinity}
  Suppose~$\Dirac$ is invertible at infinity. Then \cref{eq:invertible-at-infinity} holds for all $u\in \dom\brackets{\Dmax}$ with $\supp\brackets{u}\cap K=\emptyset$, since every such~$u$ can be approximated in the graph norm of~$\Dirac$ by compactly supported smooth sections whose supports are disjoint from~$K$, using \cref{prop:smooth-compact-dense-in-domDmax} and multiplication by a suitable smooth cutoff function~$\chi$.
\end{rem}
\begin{thm} \label{thmFredholm}
  Let~$\Dirac$ be elliptic, formally self-adjoint and invertible at infinity, and let~$B\subseteq \Hcheck_A\brackets{\partial M,E}$ be a right-elliptic complementable and self-adjoint boundary condition with respect to some adapted boundary operator~$A$. Suppose~$B$ is invariant under the grading automorphism and the Real structure of~$E$. Then we obtain an unbounded odd Real Fredholm operator
  \begin{equation}
    \DB\colon \dom\brackets{\DB} \To{} \Ltwo\brackets{M, E}
  \end{equation}
  in the sense of \cref{DefFrehdom}, hence it has a well-defined index class $\ind\brackets{\DB}\in \KO_0\brackets{\A}$.
\end{thm}
\begin{proof}
  Since~$\Dirac$ is formally self-adjoint and the boundary condition is complementable and self-adjoint, we obtain by \cref{thm:self-adjoint-regular-boundary} a self-adjoint and regular unbounded operator $\DB\colon \dom\brackets{\DB}\to \Ltwo\brackets{M,E}$ together with a functional calculus as in \cref{PropFunctionalCalculus}. Moreover, the unbounded operator~$\DB$ is odd and Real since the first-order differential operator~$\Dirac$ is odd and Real, and the boundary condition~$B$ is invariant under grading and Real structure. It remains to show that $\DB$ is Fredholm in the sense of \cref{DefFrehdom}. Then~$\DB$ gives rise to a well-defined index class in $\KO_0\brackets{\A}$ by \cref{con:fredholm-index}.\medbreak
  It is sufficient to show that $gf\brackets{\DB}$ and $f\brackets{\DB}g$ are compact for all $f\in \Cz\brackets{\R}$ and all $g\in \Ccinfty\brackets{M,\R}$ constant at the boundary of~$M$. This follows by the same arguments as in \cite[Proposition 2.34]{Ebert2016}. Then the same considerations as in the proof of \cite[Theorem 2.41]{Ebert2016} yield together with \cref{rem:invertible-at-infinity} that~$\DB$ is a Fredholm operator. Fix some $g\in \Ccinfty\brackets{M,\R}$ which is constant at the boundary of~$M$. We just show that $gf\brackets{\DB}$ is compact for all $f\in \Cz\brackets{\R}$ since the proof for $f\brackets{\DB}g$ is similar. Consider the closed ideal
  \begin{equation}
    J\coloneqq \set[\big]{f\in \Cz\brackets{\R}\given gf\brackets{\DB}\in \Kom_{\A}\brackets{\Ltwo\brackets{M,E}}}\subseteq \Cz\brackets{\R}.
  \end{equation}
  It remains to show that $g\brackets{\Dirac_B^2+1}^{-1}$ and $g\DB \brackets{\Dirac_B^2+1}^{-1}$ are compact operators on~$\Ltwo\brackets{M,E}$. Then the functions $\brackets{x^2+1}^{-1}$ and $x\brackets{x^2+1}^{-1}$ would be in the ideal~$J$, hence by the Stone--Weierstrass theorem the ideal~$J$ would be equal to $\Cz\brackets{\R}$.\medbreak
  Let $K\subseteq M$ be a compact submanifold such that $\supp\brackets{g}\subseteq \operatorname{int}_M K\subseteq M$. Then the adjointable operator $g\brackets{\DB^2+1}^{-1}$ is given by a composition of the bounded operators
  \begin{equation} \label{eq:composition-maps-frehdolm}
    \Ltwo\brackets{M,E} \To{\brackets{\Dirac_B\,-\,i}^{-1}}\Ltwo\brackets{M,E} \To{\brackets{\Dirac_B\,+\,i}^{-1}} \dom\brackets{\DB} \To{g\cdot} \Hsp^1\brackets{K,E} \To{} \Ltwo\brackets{M,E}.
  \end{equation}
  By the properties~(\ref{PropFunctionalCalculus6}) and~(\ref{PropFunctionalCalculus8}) of the functional calculus in \cref{PropFunctionalCalculus}, the first and second maps in \cref{eq:composition-maps-frehdolm} are well-defined. The third map in \cref{eq:composition-maps-frehdolm} is initially defined on the subspace $\Ccinfty\brackets{M,E;B}\subseteq \dom\brackets{\DB}$, but it extends to a bounded operator $\dom\brackets{\DB}\to \Hsp^1\brackets{K,E}$ by the elliptic estimates in \cref{ThmEllipticEstimatesEllipticBoundaryCondition} and \cref{cor:approximation-elliptic-bc}. We write the fourth map in \cref{eq:composition-maps-frehdolm} as $\Hsp^1\brackets{K,E} \to \Ltwo\brackets{K,E} \to \Ltwo\brackets{M,E}$, which is a compact operator since the first map is compact by Rellich's theorem in \cref{PropSobolevEmbeddingRellich}~(\ref{PropRellich-Item}). Finally, the adjointable operator~$g\brackets{\Dirac_B^2+1}^{-1}\colon \Ltwo\brackets{M,E}\to \Ltwo\brackets{M,E}$ is compact, since it factors as a bounded operator followed by a compact operator, as in \cref{eq:composition-maps-frehdolm}. The same argument yields that $g\DB\brackets{\Dirac_B^2+1}^{-1}\colon \Ltwo\brackets{M,E}\to \Ltwo\brackets{M,E}$ is compact since $\DB\brackets{\DB-i}^{-1}$ is an adjointable operator on~$\Ltwo\brackets{M,E}$, and the theorem is proved.
\end{proof}
\subsection{The splitting theorem} \label{subsec:splitting_theorem}
In this subsection, we prove a splitting theorem (\cref{thm:splitting_theorem}) in the spirit of \cite[Theorem~8.17]{Baer2012}. The theorem applies when a manifold without boundary is cut along a closed two-sided hypersurface. With suitable boundary conditions on the two copies of the hypersurface, the induced operator on the cut manifold has the same index as the original operator. This gives a way to compute the index of the boundary value problem from the index on the uncut manifold.
\begin{setup}
  Suppose that $\partial M=N_1\sqcup N_2$, where $N_1$ and $N_2$ are diffeomorphic to a closed manifold~$N$. Assume that $W\coloneqq M/_{N_1\sim N_2}$ is a Riemannian manifold and that $E'\coloneqq E/_{N_1\sim N_2}$ is a bundle of finitely generated projective graded Real Hilbert $\A$-modules over~$W$ together with an induced odd Real first-order $\A$-linear differential operator $\Dirac'\colon \Cinfty\brackets{W,E'}\to \Cinfty\brackets{W,E'}$. Moreover, let
  \begin{itemize}
    \item 
      $\tau$ be a covector field along~$N_1$ such that, under the gluing identification, $\tau\oplus\brackets{-\tau}$ is the covector field associated to the normalized normal component of~$T$ along~$\partial M$, and
    \item $A$ an adapted boundary operator for~$\Dirac$ along~$N_1$.
  \end{itemize}
\end{setup}
\begin{thm}[Splitting theorem] \label{thm:splitting_theorem}
  Suppose $\brackets{M,\Dirac}$ is complete and~$\Dirac$ is elliptic, formally self-adjoint and invertible at infinity. Let $B\subseteq \Hcheck_A\brackets{N,E}$ be a right-elliptic complementable and self-adjoint boundary condition which is invariant under the grading automorphism and the Real structure of~$E$ and satisfies
  \begin{enumerate}
    \item \label{item1:assumption_splitting_theorem}
      $f\brackets{A}\brackets{B\cap \Cinfty\brackets{N,E}}\subseteq B$ for all even Real $f\in \Ct\brackets{\R}$ of at most polynomial growth,
    \item \label{item2:assumption_splitting_theorem}
      $\sigma_\Dirac\brackets{\tau} \sigma_\Dirac\brackets{\tau}B=B$, and
    \item \label{item3:assumption_splitting_theorem}
      $B+\sigma_\Dirac\brackets{\tau} B= \Hsp^{\slfrac{1}{2}}\brackets{N,E}$.
  \end{enumerate}
  Then $B\oplus \sigma_\Dirac{\brackets{\tau}} B\subseteq \Hcheck_{A\oplus \brackets{-A}}\brackets{\partial M,E}$ defines a right-elliptic complementable and self-adjoint boundary condition and the index of the associated Fredholm operator is given by
  \begin{equation}
     \ind\brackets[\big]{\Dirac_{B\oplus \sigma_\Dirac\brackets{\tau}B}}=\ind\brackets{\Dirac'}\in \KO_0\brackets{\A}.
   \end{equation}
\end{thm}
\begin{rem}
  \begin{enumerate}
    \item Note that $A\oplus \brackets{-A}$ is an adapted boundary operator for~$\Dirac$ along~$\partial M$.
    \item Under the hypotheses in \cref{thm:splitting_theorem} the first-order differential operator~$\Dirac'$ is elliptic, formally self-adjoint and invertible at infinity, and $\brackets{W,\Dirac'}$ is complete. Therefore, $\ind\brackets{\Dirac'}\in \KO_0\brackets{\A}$ is well-defined. 
  \end{enumerate}
\end{rem}
The key observation in the proof of \cref{thm:splitting_theorem} is that the index formula holds for the so-called \textit{transmission boundary condition} (defined in \cref{lem:transmission-boundary-condition}). In the proof of the classical splitting theorem in \cite[Theorem~8.17]{Baer2012}, B\"ar and Ballmann then show that the index associated with the transmission boundary condition agrees with the index associated with a certain generalized Atiyah--Patodi--Singer boundary condition. Then they use a homotopy argument to show that the index associated with $B\oplus B^\perp$ agrees with the index associated with the same generalized Atiyah--Patodi--Singer boundary condition. In both steps, they use an explicit formula \cite[Corollary~8.8]{Baer2012} expressing the difference between the indices associated with two elliptic boundary conditions in terms of the dimension of their quotient. In our setting, the adapted boundary operator need not have a spectral gap at the chosen cut, so the corresponding Atiyah--Patodi--Singer boundary condition may be unavailable. Moreover, the explicit formula for the index difference in \cite[Corollary~8.8]{Baer2012} is not available since the fibers of the Hilbert $\A$-module bundle~$E$ can be infinite-dimensional as vector spaces. \medbreak
We proceed with the proof of \cref{thm:splitting_theorem} by writing down an explicit family of right-elliptic complementable and self-adjoint boundary conditions~$\set{B_s}_{s\in\sqbrackets{0,1}}$ that connects the transmission boundary condition to the boundary condition $B\oplus \sigma_\Dirac\brackets{\tau}B$ (\cref{lem:homotopy_of_boundary_conditions}). Then, similarly to \textcite[Theorem~8.12]{Baer2012}, we show that the index with respect to the boundary condition~$B_s$ is independent of the parameter~$s$ (\cref{prop:homotopy-invariance}). To ensure that the family $\set{B_s}_{s\in\sqbrackets{0,1}}$ consists of right-elliptic complementable and self-adjoint boundary conditions and that~$B_1$ is isomorphic to the transmission boundary condition, we impose the conditions~(\ref{item1:assumption_splitting_theorem})--(\ref{item3:assumption_splitting_theorem}) in \cref{thm:splitting_theorem}. These additional conditions are satisfied by the Atiyah--Patodi--Singer boundary condition and by the chiral boundary condition studied in \cref{sec:examples}.\medbreak
We first define the transmission boundary condition and show that it is right-elliptic, complementable and self-adjoint (\cref{lem:transmission-boundary-condition}). We then introduce and study the family of boundary conditions $\set{B_s}_{s\in\sqbrackets{0,1}}$ in \cref{lem:homotopy_of_boundary_conditions} and establish homotopy invariance of the higher index for such families in \cref{prop:homotopy-invariance}. We conclude the section with the proof of \cref{thm:splitting_theorem}.
\begin{lem}[Transmission boundary condition] \label{lem:transmission-boundary-condition}
  Suppose~$\Dirac$ is formally self-adjoint. Then
  \begin{equation}
    B_{\text{tr}}\coloneqq \set{\brackets{\phi,\phi}\given \phi \in \Hsp^{1/2}\brackets{N,E}}\subseteq \Hsp^{1/2}\brackets{N,E}\oplus \Hsp^{1/2}\brackets{N,E}\cong \Hsp^{1/2}\brackets{\partial M,E}
  \end{equation}
  defines a right-elliptic complementable and self-adjoint boundary condition which is invariant under the grading automorphism and the Real structure of~$E$.
\end{lem}
\begin{proof}
  We first show that~$B_{\text{tr}}$ defines a right-elliptic boundary condition in the sense of \cref{DefBoundaryCondition} and \cref{DefEllipticBoundaryCondition}. For $k\in \N_0$ there exists a constant~$C$ such that
  \begin{equation}
    \abs{\brackets{\phi,\phi}}^2_{\Hsp^{k+1/2}}
    =2\Ltwoscalarproduct{\brackets{1\!+\!A^2}^{k+1/2}\phi}{\phi}
    \leq C \Ltwoscalarproduct{\brackets{1\!+\!A^2}^k\brackets{\check{f}\brackets{A}\!+\!\hat{f}\brackets{A}}\phi}{\phi}
    =C\abs{\brackets{\phi,\phi}}^2_{\Hcheck_{A\oplus\brackets{-A}}^k}
  \end{equation}
  for all $\brackets{\phi,\phi}\in B_{\text{tr}}\cap \Cinfty\brackets{\partial M,E}=\set{\brackets{\phi,\phi}\given \phi\in \Cinfty\brackets{N,E}}$, which proves part~(\ref{DefEllipticBoundaryCondition1}) of \cref{DefEllipticBoundaryCondition}. In particular, $B_{\text{tr}}$ is a closed $\A$-submodule of $\Hcheck_{A\oplus \brackets{-A}}\brackets{\partial M,E}$, and therefore defines a boundary condition. In order to prove part~(\ref{DefEllipticBoundaryCondition2}) of \cref{DefEllipticBoundaryCondition}, fix some $k\in \N_0$ and some $\brackets{\phi,\phi}\in B_{\text{tr}}\cap \Hcheck_{A\oplus\brackets{-A}}^k\brackets{\partial M,E}$. Since $\phi\in \Hcheck^k_A\brackets{N,E}\cap \Hhat^k_A\brackets{N,E}=\Hsp^{k+1/2}\brackets{N,E}$ there exists a sequence $\brackets{\phi_j}\subset \Cinfty\brackets{N,E}$ approximating~$\phi$ in the norm $\norm{\placeholder}_{\Hsp^{k+1/2}}$. Then 
  \begin{equation}
    \norm{\brackets{\phi,\phi}-\brackets{\phi_j,\phi_j}}_{\Hcheck^k_{A\oplus\brackets{-A}}}
    \leq \norm{\phi-\phi_j}_{\Hcheck_A^k}+\norm{\phi-\phi_j}_{\Hhat_A^k}
    \lesssim \norm{\phi-\phi_j}_{\Hsp^{k+1/2}} \To{j\to \infty} 0,
  \end{equation}
  hence $B_{\text{tr}}$ defines a right-elliptic boundary condition.\medbreak
  We next show that the transmission boundary condition is self-adjoint in the sense of \cref{def:complementable-self-adjoint-bc}~(\ref{def:complementable-self-adjoint-bc-item3}), i.e.\ we have to show that
  \begin{equation}
    B_{\text{tr}}^\ad
    =\set{\brackets{\Phi,\Psi}\in \Hcheck_{A\oplus\brackets{-A}}\brackets{\partial M,E}\given \pairing{\sigma_{\Dirac}\brackets{\tau\!\oplus\!\brackets{-\tau}}\brackets{\phi,\phi}}{\brackets{\Phi,\Psi}}\!=\!0\,\forall \phi\in \Hsp^{1/2}\brackets{N,E}}
    =B_{\text{tr}}.
  \end{equation}
  Since 
  \begin{equation}
    \pairing{\sigma_{\Dirac}\brackets{\tau\!\oplus\!\brackets{-\tau}}\brackets{\phi,\phi}}{\brackets{\psi,\psi}}
    =\pairing{\sigma_\Dirac\brackets{\tau}\phi}{\psi}+\pairing{\sigma_\Dirac\brackets{-\tau}\phi}{\psi}
    =0
  \end{equation}
  for all $\brackets{\phi,\phi},\brackets{\psi,\psi}\in B_{\text{tr}}$, we obtain $B_{\text{tr}}\subseteq B_{\text{tr}}^\ad$. For the other inclusion, fix some $\brackets{\Phi,\Psi}\in B_{\text{tr}}^\ad$. Then $\Phi\in \Hcheck_A\brackets{N,E}$ and $\Psi\in \Hhat_A\brackets{N,E}$, hence $\Phi-\Psi\in \Hsp^{-1/2}\brackets{N,E}$. We obtain
  \begin{equation}
    \pairing{\sigma_\Dirac\brackets{\tau}\phi}{\Phi-\Psi}
    =\pairing{\sigma_\Dirac\brackets{\tau\oplus\brackets{-\tau}}\brackets{\phi,\phi}}{\brackets{\Phi,\Psi}}
    =0
  \end{equation}
  for all $\phi\in \Cinfty\brackets{N,E}$, hence $\Psi=\Phi\in \Hcheck_A\brackets{N,E}\cap \Hhat_A\brackets{N,E}=\Hsp^{1/2}\brackets{N,E}$ and $\brackets{\Phi,\Psi}\in B_{\text{tr}}$. This proves self-adjointness of~$B_{\text{tr}}$. \medbreak
  Let~$\rho$ be a state of the $\Cstar$-algebra~$\A$. Then the localized boundary condition is given by
  \begin{equation}
    \brackets{B_{\text{tr}}}_\rho=\set{\brackets{\phi,\phi}\given \phi\in \Hsp^{1/2}\brackets{N,E^\rho}}
  \end{equation}
  and the same considerations as for~$B_{\text{tr}}$ yield that its localization is self-adjoint. We obtain
  \begin{equation}
    \brackets{\brackets{B_{\text{tr}}}^\ad}_{\rho}=\brackets{B_{\text{tr}}}_\rho=\brackets{\brackets{B_{\text{tr}}}_\rho}^\ad,
  \end{equation}
  hence $B_{\text{tr}}$ is complementable. Since the grading automorphism and the Real structure of~$E$ act componentwise, both preserve the transmission boundary condition~$B_{\text{tr}}$.
\end{proof}
\begin{lem} \label{lem:homotopy_of_boundary_conditions}
  Suppose~$\Dirac$ is formally self-adjoint, and let~$B\subseteq \Hcheck_{A}\brackets{N,E}$ be a boundary condition as in \cref{thm:splitting_theorem}. Then  
  \begin{equation}
    \begin{split}
      B_s
      &\coloneqq \set[\big]{\brackets{\phi+s\sigma_\Dirac\brackets{\tau}\psi,s\phi+\sigma_\Dirac\brackets{\tau}\psi}\given \phi,\psi \in B\subseteq \Hsp^{1/2}\brackets{N,E}}\\
      &\subseteq \Hsp^{1/2}\brackets{N,E}\oplus \Hsp^{1/2}\brackets{N,E}\cong \Hsp^{1/2}\brackets{\partial M,E}, \quad s\in \sqbrackets{0,1},
    \end{split}
  \end{equation}
  satisfies $B_0=B\oplus \sigma_\Dirac\brackets{\tau}B$ and $B_1=B_{\text{tr}}$, and $B_s$ defines a right-elliptic complementable and self-adjoint boundary condition which is invariant under the grading automorphism and the Real structure of~$E$ for all $s\in \sqbrackets{0,1}$. Moreover, there exists for every $s\in \sqbrackets{0,1}$ an even and Real isomorphism $k_s\colon B_0\to B_s$ with $k_0=\id$ such that 
      \begin{equation}
        \sqbrackets{0,1}\To{} \Lin_\A\brackets[\big]{B_0, \Hsp^{\slfrac{1}{2}}\brackets{\partial M, E}}, \quad s \Mapsto k_s
      \end{equation}
      is continuous. Here~$B_s$ is equipped with the $\A$-valued inner product inherited from~$\Hsp^{\slfrac{1}{2}}\brackets{\partial M,E}$. 
\end{lem}
\begin{proof}
  We obtain by the assumption~(\ref{item3:assumption_splitting_theorem}) in \cref{thm:splitting_theorem}
  \begin{align}
    &B_0
    =\set[\big]{\brackets{\phi,\sigma_\Dirac\brackets{\tau}\psi}\given \phi,\psi\in B}
      =B\oplus\sigma_\Dirac\brackets{\tau}B \quad \text{and}\\
    &B_1
    =\set[\big]{\brackets{\phi+\sigma_\Dirac\brackets{\tau}\psi,\phi+\sigma_\Dirac\brackets{\tau}\psi}\given \phi,\psi\in B}
    =\set{\brackets{\phi,\phi}\given \phi\in\Hsp^{1/2}\brackets{N,E}}
      =B_{\mathrm{tr}}.
  \end{align}
  In particular, the first part of the lemma holds for $s=1$ by \cref{lem:transmission-boundary-condition}. We fix some $s\in [0,1)$, and denote by $\lesssim$ the estimate $\leq$ modulo a constant which is independent of the involved sections. \medbreak
  \textit{\textbullet\hspace{1pt} The $\A$-submodule $B_s\subseteq \Hsp^{1/2}\brackets{\partial M,E}$ defines a right-elliptic boundary condition.}\newline
  Fix some $k\in \N_0$ and some
  \begin{equation}
    \brackets{\Phi,\Psi}=\brackets{\phi+s\sigma_\Dirac\brackets{\tau}\psi,s\phi+\sigma_\Dirac\brackets{\tau}\psi}\in 
    B_s\cap \brackets{\Cinfty\brackets{N,E}\oplus \Cinfty\brackets{N,E}}.
  \end{equation}
  Since $s\neq 1$, we obtain 
  \begin{equation}
    \phi= \frac{\Phi-s\Psi}{1-s^2}\in B\cap \Cinfty\brackets{N,E}, \quad \text{and} \quad
    \psi= \sigma_{\Dirac}\brackets{\tau}^{-1}\frac{\Psi-s\Phi}{1-s^2}\in B\cap \Cinfty\brackets{N,E}.
  \end{equation}
  By assumption~(\ref{item1:assumption_splitting_theorem}) in \cref{thm:splitting_theorem} and the self-adjointness of~$B$, we have 
  \begin{equation}
    f\brackets{A}\phi \in f\brackets{A}\brackets{B\cap \Cinfty\brackets{N,E}}\subseteq B=B^\ad,
  \end{equation}
  and it follows
  \begin{equation} \label{eq:mixed-terms-vanish}
    \Ltwoscalarproduct{f\brackets{A}\phi}{\sigma_\Dirac\brackets{\tau}\psi}=0 \quad \text{and} \quad 
    \Ltwoscalarproduct{f\brackets{A}\sigma_\Dirac\brackets{\tau}\psi}{\phi}=\Ltwoscalarproduct{\sigma_\Dirac\brackets{\tau}\psi}{f\brackets{A}\phi}=0
  \end{equation}
  for all even Real functions $f\in \Ct\brackets{\R}$ with at most polynomial growth. We obtain
  \begin{equation} \label{eq:elliptic-estimate-start}
    \begin{split}
      \norm{\brackets{\phi+s\sigma_\Dirac\brackets{\tau}\psi,s\phi+\sigma_\Dirac\brackets{\tau}\psi}}_{\Hsp^{k+1/2}}
      &\lesssim \norm{\phi+s\sigma_\Dirac\brackets{\tau}\psi}_{\Hsp^{k+1/2}}+\norm{s\phi+\sigma_\Dirac\brackets{\tau}\psi}_{\Hsp^{k+1/2}} \\
      &\lesssim \norm{\phi}_{\Hsp^{k+1/2}}+\norm{\psi}_{\Hsp^{k+1/2}}\\
      &\lesssim \norm{\phi}_{\Hcheck^k_A}+\norm{\psi}_{\Hcheck^k_A}\\
      &\lesssim \norm{\phi}_{\Hcheck^k_A}+\norm{\sigma_\Dirac\brackets{\tau}\psi}_{\Hcheck^k_{-A}}.
    \end{split}
  \end{equation}
  Here we used in the second step that $\sigma_\Dirac\brackets{\tau}$ extends to a bounded operator $\Hsp^{k+1/2}\brackets{N,E}\to \Hsp^{k+1/2}\brackets{N,E}$, in the third step that~$B$ is right-elliptic, and in the last step \cref{LemGreensformulaExtension}~(\ref{LemGreensformulaExtension1}). Since $\check{f}+\hat{f}$ is an even function, we obtain by \cref{eq:mixed-terms-vanish} 
  \begin{align}
    \norm{\brackets{\phi+s\sigma_\Dirac\brackets{\tau}\psi,s\phi+\sigma_\Dirac\brackets{\tau}\psi}}_{\Hcheck^k_{A\oplus\brackets{-A}}}^2
    &=\Anorm[\Big]{\abs{\phi}^2_{\Hcheck^k_A}+s^2\abs{\sigma_\Dirac\brackets{\tau}\psi}^2_{\Hcheck^k_A}+s^2\abs{\phi}^2_{\Hhat^k_A}+\abs{\sigma_\Dirac\brackets{\tau}\psi}^2_{\Hhat^k_A}} \\
    &\geq \Anorm[\big]{\abs{\phi}^2_{\Hcheck^k_A}+\abs{\sigma_\Dirac\brackets{\tau}\psi}^2_{\Hhat^k_A}},
  \end{align}
  which, together with \cref{eq:elliptic-estimate-start}, proves the first part of \cref{DefEllipticBoundaryCondition}. \medbreak
  The subspaces~$B$ and~$\sigma_\Dirac\brackets{\tau}B$ are closed in~$\Hsp^{1/2}\brackets{N,E}$. We have a bounded isomorphism
  \begin{equation}
    \begin{pmatrix}1&s\\s&1\end{pmatrix}\colon \Hsp^{1/2}\brackets{\partial M,E} \to \Hsp^{1/2}\brackets{\partial M,E}
  \end{equation}
  taking~$B\oplus\sigma_\Dirac\brackets{\tau}B$ onto~$B_s$, hence~$B_s$ is closed in~$\Hsp^{1/2}\brackets{\partial M,E}$. By density, the preceding estimates for~$k=0$ give equivalence of the~$\Hsp^{1/2}$-norm and the~$\Hcheck_{A\oplus\brackets{-A}}$-norm on~$B_s$. Consequently, $B_s$ is also closed in~$\Hcheck_{A\oplus\brackets{-A}}\brackets{\partial M,E}$ and therefore defines a boundary condition in the sense of \cref{DefBoundaryCondition}.\medbreak
  For the second part of \cref{DefEllipticBoundaryCondition} we have to show that 
  \begin{equation}
  B_s\cap \Cinfty\brackets{\partial M,E}\subseteq B_s\cap \Hcheck^k_{A\oplus\brackets{-A}}\brackets{\partial M,E}
  \end{equation}
  is dense with respect to the $\Hcheck^k_{A\oplus\brackets{-A}}$-norm. We start with three preliminaries. 
  \begin{myenumi}
    \item \label{item1:preliminaries_proof_familyBs}
      We show that $e^{-tA^2}\phi\in B \cap \Cinfty\brackets{N,E}$ for all $\phi\in B$ and for all $t>0$. Fix some $\phi \in B$ and $t>0$. For every $\ell\in\N_0$, the map $e^{-tA^2}\colon \Cinfty\brackets{N,E}\to \Hsp^\ell\brackets{N,E}$ extends to a bounded operator from $\Hsp^{-1/2}\brackets{N,E}\to \Hsp^\ell\brackets{N,E}$ since
      \begin{equation}
        \norm{e^{-tA^2}\phi}^2_{\Hsp^\ell}=\Anorm{\Ltwoscalarproduct{\brackets{1+A^2}^\ell e^{-2tA^2}\phi}{\phi}}\lesssim \norm{\phi}^2_{\Hsp^{-1/2}}
      \end{equation}
      for all $\phi\in \Cinfty\brackets{N,E}$. Therefore, $e^{-tA^2}\phi \in \Cinfty\brackets{N,E}$ for all $\phi\in \Hsp^{-1/2}\brackets{N,E}$ by the Sobolev embedding in \cref{PropSobolevEmbeddingRellich}~(\ref{PropSobolevEmbedding-Item}). Since~$B$ is right-elliptic, there exists by \cref{DefEllipticBoundaryCondition}~(\ref{DefEllipticBoundaryCondition2}) a sequence $\brackets{\phi_j}\subset B\cap \Cinfty\brackets{N,E}$ such that $\phi_j\to \phi$ in $\Hcheck_A\brackets{N,E}$. By the estimate
      \begin{align}
        \norm{e^{-tA^2}\phi_j-e^{-tA^2}\phi_i}^2_{\Hcheck_A}
        =\Anorm{\Ltwoscalarproduct{\check{f}\brackets{A}e^{-2tA^2}\brackets{\phi_j-\phi_i}}{\phi_j-\phi_i}}
        \leq \norm{\phi_j-\phi_i}^2_{\Hcheck_A}
      \end{align}
      for $i,j\in \N$, and assumption~(\ref{item1:assumption_splitting_theorem}) in \cref{thm:splitting_theorem}, we obtain that the sequence $\brackets{e^{-tA^2}\phi_j}\subset B\cap \Cinfty\brackets{N,E}$ is Cauchy. Since~$B$ is closed with respect to the $\Hcheck_A$-norm, it follows that $e^{-tA^2}\phi\in B$.
    \item \label{item2:preliminaries_proof_familyBs}
      We show that $e^{-tA^2}\sigma_\Dirac\brackets{\tau}\phi\in \sigma_\Dirac\brackets{\tau}B \cap \Cinfty\brackets{N,E}$ for all $\phi\in B$ and for all $t>0$. Fix some $\phi\in B$ and $t>0$. By the considerations in~(\ref{item1:preliminaries_proof_familyBs}) $e^{-tA^2}\sigma_\Dirac\brackets{\tau}\phi$ is smooth. It remains to show that $e^{-tA^2}\sigma_\Dirac\brackets{\tau}\phi\in \sigma_\Dirac\brackets{\tau}B$. By assumption~(\ref{item3:assumption_splitting_theorem}) in \cref{thm:splitting_theorem} we have
      \begin{equation}
        e^{-tA^2}\sigma_\Dirac\brackets{\tau}\phi\in \Cinfty\brackets{N,E}\subset \Hsp^{1/2}\brackets{N,E}=B+\sigma_\Dirac\brackets{\tau}B,
      \end{equation}
      hence there exist $\psi,\psi'\in B$ such that $e^{-tA^2}\sigma_\Dirac\brackets{\tau}\phi=\psi+\sigma_\Dirac\brackets{\tau}\psi'$. Then 
      \begin{align}
        \pairing{\psi}{\psi}
        &=\pairing{e^{-tA^2}\sigma_\Dirac\brackets{\tau}\phi}{\psi}-\pairing{\sigma_\Dirac\brackets{\tau}\psi'}{\psi}\\
        &=\pairing{\sigma_\Dirac\brackets{\tau}\phi}{e^{-tA^2}\psi}-\pairing{\sigma_\Dirac\brackets{\tau}\psi'}{\psi}=0,
      \end{align}
      hence $\psi=0$ and $e^{-tA^2}\sigma_\Dirac\brackets{\tau}\phi\in \sigma_\Dirac\brackets{\tau}B$. Here we used that $\phi,\psi'\in B$ and $\psi, e^{-tA^2} \psi\in B=B^\ad$ by~(\ref{item1:preliminaries_proof_familyBs}) and the self-adjointness of~$B$.
    \item \label{item3:preliminaries_proof_familyBs}
      Fix some $\phi\in \Hcheck^k_A\brackets{N,E}$. Then there exists for every $\epsilon>0$ a smooth section $\phi'\in \Cinfty\brackets{N,E}$ such that $\norm{\phi-\phi'}_{\Hcheck^k_A}\leq \frac{\epsilon}{2}$. For $j'\in \N$ sufficiently large, we obtain 
      \begin{align}
        &\norm{\brackets{1-e^{-A^2/j}}\phi}^2_{\Hcheck^k_A}\\
        &\qquad\leq 2\Anorm{\Ltwoscalarproduct{\brackets{1+A^2}^k\check{f}\brackets{A}\brackets{1-e^{-A^2/j}}^2\phi'}{\phi'}}
        +2\norm{\brackets{1-e^{-A^2/j}}\brackets{\phi-\phi'}}^2_{\Hcheck^k_A} \\
        &\qquad\leq \frac{2}{j^2}\norm{A^2\phi'}^2_{\Hcheck^k_A}+2\norm{\phi-\phi'}^2_{\Hcheck^k_A} 
        <\epsilon^2
      \end{align}
      for all $j\geq j'$, hence $\norm{\brackets{1-e^{-A^2/j}}\phi}_{\Hcheck^k_A}\to 0$ for $j\to \infty$. Here we used that
      \begin{equation}
        \brackets{1-e^{-x^2/j}}^2
        \leq \min\brackets{j^{-2}x^4,1}
        \leq 1
      \end{equation}
      for all $x\in \R$ and all $j\in \N$. We obtain for all $\phi\in \Hhat^k_A\brackets{N,E}$ the corresponding limit in the $\Hhat^k_A$-norm. 
  \end{myenumi}
  Let $\Psi=\brackets{\phi+s\sigma_\Dirac\brackets{\tau}\psi,s\phi+\sigma_\Dirac\brackets{\tau}\psi}\in B_s\cap \brackets{\Hcheck^k_A\oplus \Hhat^k_A}$. We define for $j\in \N$ 
  \begin{equation}
    \phi_j\coloneqq \brackets{e^{-A^2/j}\phi+se^{-A^2/j}\sigma_\Dirac\brackets{\tau}\psi,se^{-A^2/j}\phi+e^{-A^2/j}\sigma_\Dirac\brackets{\tau}\psi}\in B_s\cap \Cinfty\brackets{\partial M,E}.
  \end{equation}
  By the preliminaries~(\ref{item1:preliminaries_proof_familyBs}) and~(\ref{item2:preliminaries_proof_familyBs}), $\phi_j\in B_s$ and is smooth for every $j\in \N$. Since $\phi+s\sigma_\Dirac\brackets{\tau}\psi\in \Hcheck_A^k\brackets{N,E}$ and $s\phi+\sigma_\Dirac\brackets{\tau}\psi\in \Hhat^k_A\brackets{N,E}$, we obtain by the preliminary~(\ref{item3:preliminaries_proof_familyBs}) 
  \begin{align}
    \norm{\Psi-\phi_j}_{\Hcheck^k_{A\oplus \brackets{-A}}}
    &\leq \norm{\brackets{1-e^{-A^2/j}}\brackets{\phi+s\sigma_\Dirac\brackets{\tau}\psi}}_{\Hcheck^k_A}
    + \norm{\brackets{1-e^{-A^2/j}}\brackets{s\phi+\sigma_\Dirac\brackets{\tau}\psi}}_{\Hhat^k_A} \\*
    &\To{j\to \infty} 0.
  \end{align} \medbreak
  \textit{\textbullet\hspace{1pt} The boundary condition~$B_s$ is self-adjoint.}
  We show 
  \begin{equation} \label{eq:toshow-self-adjoint}
    \begin{split}
      B_s^\ad
      &=
      \Big\{\brackets{\Phi,\Psi}\in \Hcheck_{A\oplus\brackets{-A}}\brackets{\partial M,E}\Big\vert\\
      &\hspace{1cm}\pairing{\sigma_\Dirac\brackets{\tau\oplus \brackets{-\tau}}\brackets{\phi+s\sigma_\Dirac\brackets{\tau}\psi,s\phi+\sigma_\Dirac\brackets{\tau}\psi}}{\brackets{\Phi,\Psi}}=0 \, \forall \phi,\psi\in B\Big\}=B_s.
    \end{split}
  \end{equation}
  We first show the inclusion~$\supseteq$ in \cref{eq:toshow-self-adjoint}. We calculate for $\phi,\phi',\psi,\psi'\in B$
  \begin{align}
    &\pairing{\sigma_\Dirac\brackets{\tau\oplus \brackets{-\tau}}\brackets{\phi+s\sigma_\Dirac\brackets{\tau}\psi,s\phi+\sigma_\Dirac\brackets{\tau}\psi}}
    {\brackets{\phi'+s\sigma_\Dirac\brackets{\tau}\psi',s\phi'+\sigma_\Dirac\brackets{\tau}\psi'}} \\
    &\hspace{5cm} =\brackets{1-s^2}\brackets[\big]{\pairing{\sigma_\Dirac\brackets{\tau}\phi}{\phi'}+\pairing{\sigma_\Dirac\brackets{-\tau}\sigma_\Dirac\brackets{\tau}\psi}{\sigma_\Dirac\brackets{\tau}\psi'}}\\
    &\hspace{5cm} =\brackets{1-s^2}\brackets[\big]{\pairing{\sigma_\Dirac\brackets{\tau}\phi}{\phi'}+\pairing{\sigma_\Dirac\brackets{\tau}\psi}{\sigma_\Dirac\brackets{\tau}\sigma_\Dirac\brackets{\tau}\psi'}}=0.
  \end{align}
  The mixed terms cancel out, and in the last step we used
  \begin{equation}
    \phi'\in B=B^\ad \quad \text{and} \quad 
    \sigma_\Dirac\brackets{\tau}\sigma_\Dirac\brackets{\tau}\psi'\in \sigma_\Dirac\brackets{\tau}\sigma_\Dirac\brackets{\tau}B=B
  \end{equation}
  which holds by the self-adjointness of~$B$ and assumption~(\ref{item2:assumption_splitting_theorem}) in \cref{thm:splitting_theorem}. \medbreak
  We next show the inclusion~$\subseteq$ in \cref{eq:toshow-self-adjoint}. Fix some $\brackets{\Phi,\Psi}\in B_s^\ad$, and approximate it by smooth sections as in the preliminaries~(\ref{item1:preliminaries_proof_familyBs}) and~(\ref{item3:preliminaries_proof_familyBs}) in the proof of the right-ellipticity of~$B_s$.
  \begin{equation}
    \brackets{\Phi_j,\Psi_j}
    \coloneqq \brackets{e^{-A^2/j}\,\Phi,e^{-A^2/j}\,\Psi} \quad \To{j\to \infty} 
    \quad \brackets{\Phi,\Psi} \quad \text{in} \quad
    \Hcheck_{\brackets{A\oplus\brackets{-A}}}\brackets{\partial M,E}.
  \end{equation}
  Let~$\phi\in B$. By the preliminaries~(\ref{item1:preliminaries_proof_familyBs}) and~(\ref{item2:preliminaries_proof_familyBs}), and assumption~(\ref{item2:assumption_splitting_theorem}) in \cref{thm:splitting_theorem}, there exist $\phi',\phi''\in B$ such that 
  \begin{equation}
    e^{-A^2/j}\sigma_\Dirac\brackets{\tau}\phi =\sigma_\Dirac\brackets{\tau} \phi' \quad \text{and} \quad
    -e^{-A^2/j}\phi=\sigma_\Dirac\brackets{\tau}\sigma_\Dirac\brackets{\tau}\phi''.
  \end{equation}
  It follows
  \begin{align}
    &\pairing{\sigma_\Dirac\brackets{\tau}\phi}{\Phi_j-s\Psi_j}
    =\pairing{\sigma_\Dirac\brackets{\tau}\phi'}{\Phi-s\Psi}
    =\pairing{\sigma_\Dirac\brackets{\tau\oplus\brackets{-\tau}}\brackets{\phi',s\phi'}}{\brackets{\Phi,\Psi}}=0\\
    &
    \pairing{\sigma_\Dirac\brackets{\tau}\phi}{\sigma_\Dirac\brackets{\tau}^{-1}\brackets{s\Phi_j-\Psi_j}}
    =\pairing{-\phi}{s\Phi_j-\Psi_j}\\
    &\quad \quad
    =\pairing{\sigma_\Dirac\brackets{\tau}\sigma_\Dirac\brackets{\tau}\phi''}{s\Phi-\Psi}
    =\pairing{\sigma_\Dirac\brackets{\tau\oplus \brackets{-\tau}}\brackets{s\sigma_\Dirac\brackets{\tau}\phi'',\sigma_\Dirac\brackets{\tau}\phi''}}{\brackets{\Phi,\Psi}}=0,
  \end{align}
  hence $\Phi_j-s\Psi_j\in B^\ad=B$ and $\sigma_\Dirac\brackets{\tau}^{-1}\brackets{s\Phi_j-\Psi_j}\in B^\ad=B$. For
  \begin{equation}
    \psi\coloneqq \frac{\Phi_j-s\Psi_j}{1-s^2}\in B \quad \text{and} \quad \psi'\coloneqq -\frac{s\Phi_j-\Psi_j}{1-s^2}\in \sigma_\Dirac\brackets{\tau}B,
  \end{equation}
  we obtain $\brackets{\Phi_j,\Psi_j}=\brackets{\psi+s\psi',s\psi+\psi'}\in B_s$, and finally $\brackets{\Phi,\Psi}\in B_s$ since $B_s$ is closed with respect to the $\norm{\placeholder}_{\Hcheck_{A\oplus\brackets{-A}}}$-norm. \medbreak
  \textit{\textbullet\hspace{1pt} $B_s$ is complementable.}
    Let~$\rho$ be a state of the $\Cstar$-algebra~$\A$. Since $B_s$ is self-adjoint, we have to show, according to \cref{def:complementable-self-adjoint-bc}~(\ref{def:complementable-self-adjoint-bc-item2}), that $\brackets{B_s}_\rho$ is a self-adjoint boundary condition. This follows from the previous steps applied to $\brackets{B_\rho}_s$ using that~$B_\rho$ is a self-adjoint right-elliptic boundary condition satisfying
    \begin{equation}
      \sigma_{\Dirac_\rho}\brackets{\tau}
      \sigma_{\Dirac_\rho}\brackets{\tau}B_\rho=B_\rho,
      \qquad
      \Hsp^{1/2}\brackets{N,E^\rho}
      =B_\rho\oplus\sigma_{\Dirac_\rho}\brackets{\tau}B_\rho,
      \quad \text{and} \quad
      \brackets{B_s}_\rho=\brackets{B_\rho}_s.
    \end{equation}
    The estimates and approximation arguments above pass to localization by the density of smooth elementary tensors and the compatibility of the canonical boundary identifications with the functional calculus and with~$\sigma_\Dirac\brackets{\tau}$.
  \medbreak
  \textit{\textbullet\hspace{1pt} Grading and Real structure.}
  Since the boundary condition~$B$ is invariant under the grading automorphism and the Real structure of~$E$, the boundary condition~$B_s$ is also invariant under these structures. Here we use that the symbol $\sigma_\Dirac\brackets{\tau}$ anti-commutes with the grading automorphism and commutes with the Real structure of~$E$. \medbreak
  \textit{\textbullet\hspace{1pt} The family of isomorphisms $k_s$.} We define for $s\in \sqbrackets{0,1}$ an even Real $\A$-linear map
  \begin{equation}
    k_s\colon B_0\To{} B_s, \, \brackets[\big]{\phi,\sigma_\Dirac\brackets{\tau}\psi}\Mapsto \brackets[\big]{\phi+s\sigma_\Dirac\brackets{\tau}\psi,s\phi+\sigma_\Dirac\brackets{\tau}\psi}.
  \end{equation}
  Let $\brackets{\phi+s\sigma_\Dirac\brackets{\tau}\psi,s\phi+\sigma_\Dirac\brackets{\tau}\psi}=\brackets{\phi'+s\sigma_\Dirac\brackets{\tau}\psi',s\phi'+\sigma_\Dirac\brackets{\tau}\psi'}\in B_s$. We obtain for 
  \begin{equation}
    x\coloneqq \phi-\phi'\in B, \quad y\coloneqq \sigma_\Dirac\brackets{\tau}\brackets{\psi-\psi'}\in \sigma_\Dirac\brackets{\tau}B
  \end{equation}
  $x+sy=0$ and $sx+y=0$, hence $x=y=0$. Here we use for the case $s=1$ that $B\cap \sigma_\Dirac\brackets{\tau}B=0$ which is a direct consequence of the self-adjointness of~$B$. We obtain a well-defined $\A$-linear map 
  \begin{equation}
  k_s^{-1}\colon B_s\To{} B_0, \brackets[\big]{\phi+s\sigma_\Dirac\brackets{\tau}\psi,s\phi+\sigma_\Dirac\brackets{\tau}\psi} \Mapsto \brackets[\big]{\phi, \sigma_\Dirac\brackets{\tau}\psi},
  \end{equation}
  which is inverse to~$k_s$. By self-adjointness of~$B$ and assumption~(\ref{item1:assumption_splitting_theorem}) in \cref{thm:splitting_theorem}, we obtain $\scalarproduct{k_s x}{k_s y}=\brackets{1+s^2}\scalarproduct{x}{y}$ for all $x,y\in B_0$, and it follows
  \begin{equation}
    \brackets{k_s}^\ad=\brackets{1+s^2}k_s^{-1} \quad \text{and} \quad
    \brackets{k_s^{-1}}^\ad=\brackets{1+s^2}^{-1}k_s.
  \end{equation}
  Therefore, both maps, $k_s$ and $k_s^{-1}$, are adjointable and in particular bounded, and~$k_s$ defines an isomorphism from~$B_0$ to $B_s$. For~$s,t\in \sqbrackets{0,1}$, we obtain $\brackets{k_s-k_t}\brackets{\phi,\sigma_\Dirac\brackets{\tau}\psi}=\brackets{s-t}\brackets{\sigma_\Dirac\brackets{\tau}\psi,\phi}$ for all $\phi,\psi\in B$, hence the map 
  \begin{equation}
    \sqbrackets{0,1}\To{} \Lin_\A\brackets{B_0,\Hsp^{1/2}\brackets{\partial M,E}}, \quad s\Mapsto k_s
  \end{equation}
  is Lipschitz continuous.
\end{proof}
\begin{prop}[Homotopy invariance] \label{prop:homotopy-invariance}
  Suppose $\brackets{M,\Dirac}$ is complete and~$\Dirac$ is elliptic, formally self-adjoint and invertible at infinity. Let $\set{B_s}_{s\in \sqbrackets{0,1}}$ be a family of boundary conditions with respect to the adapted boundary operator $A\oplus \brackets{-A}$ satisfying the properties in \cref{lem:homotopy_of_boundary_conditions}. Then
  \begin{equation}
    \ind\brackets{\Dirac_{B_0}}=\ind\brackets{\Dirac_{B_1}}\in \KO_0\brackets{\A}.
  \end{equation}
\end{prop}
\begin{proof}
  Let~$\set{B_s}_{s\in \sqbrackets{0,1}}$ be a family of boundary conditions satisfying the properties in \cref{lem:homotopy_of_boundary_conditions}. By \cref{thmFredholm}, we have a family of unbounded odd Real Fredholm operators
  \begin{equation}
    \Dirac_s\coloneqq \Dirac_{B_s}\colon \dom\brackets{\Dirac_s}\coloneqq \dom\brackets{\Dirac_{B_s}}\To{} \Ltwo\brackets{M,E}.
  \end{equation}
  We want to apply the homotopy invariance of the higher index stated in \cref{lem:abstract-homotopy-invariance}. \medbreak
  For the construction of the family of isomorphisms~$K_s$, we follow the proof of the corresponding classical statement in \cite[Section~8.2]{Baer2012}. Fix some family of isomorphisms $k_s\colon B_0\to B_s$ as in~\cref{lem:homotopy_of_boundary_conditions}, and define families of bounded $\A$-linear maps
  \begin{equation}
    \begin{split}
      &J_s\colon \dom\brackets{\Dmin}\oplus B_s \To{} \dom\brackets{\Dirac_s}, \, \brackets{u,\phi}\Mapsto u+\Emap \phi, \quad \text{and}\\
      &K_s\colon \dom\brackets{\Dirac_0}\To{} \dom\brackets{\Dirac_s}, \,u\Mapsto u+\Emap\brackets{k_s\brackets{\Rmap u}-\Rmap u}.
    \end{split}
  \end{equation}
  Here we equip all operator domains with their graph norms and each $B_s$ with the norm induced by $\Hsp^{1/2}\brackets{\partial M,E}$. By \cref{LemRestrictionMapEstimatesExtension} and the right-ellipticity of $B_s$, the trace map $\Rmap\colon\dom\brackets{\Dirac_s}\to B_s$ is bounded for these norms. Since the diagram 
  \begin{equation}
    \begin{tikzcd}[column sep=3em, row sep=3em]
      \dom\brackets{\Dmin}\oplus B_0 
      \arrow{r}{J_0}[swap]{\cong}
      \arrow{d}{\cong}[swap]{\id\oplus k_s}
      & \dom\brackets{\Dirac_0} 
      \arrow{d}[swap]{K_s} \\
      \dom\brackets{\Dmin}\oplus B_s 
      \arrow{r}{J_s}[swap]{\cong}
      & \dom\brackets{\Dirac_s},
    \end{tikzcd}
  \end{equation}
  commutes and both $J_s$ and $k_s$ are bounded $\A$-linear isomorphisms, so is $K_s$ for every $s\in\sqbrackets{0,1}$. Moreover, by \cref{PropExtensionMapEstimatesExtension}~(\ref{PropExtensionMap2}), \cref{LemRestrictionMapEstimatesExtension}, and the definition of~$K_s$, there exists a constant~$C$ such that
  \begin{equation}
    \opnorm{K_s-K_t}
    =\norm{\Emap\brackets{k_s-k_t}\Rmap}_{\dom\brackets{\Dirac_0}\to \dom\brackets{\Dmax}}
    \leq C \opnorm{k_s-k_t}
  \end{equation}
  for every $s,t\in \sqbrackets{0,1}$, hence 
  \begin{equation} \label{eq:norm-continuity-K}
    \sqbrackets{0,1}\To{} \mathfrak{B}_{\A}\brackets{\dom\brackets{\Dirac_0},\dom\brackets{\Dmax}}, \quad s\Mapsto K_s
  \end{equation}
  is continuous. Here we used that the family~$k_s$ is continuous in the sense of \cref{lem:homotopy_of_boundary_conditions}. We denote by $\mathfrak{B}_{\A}$ the Banach space of bounded operators equipped with the operator norm. The continuity established in \cref{eq:norm-continuity-K} ensures that the hypotheses of \cref{lem:abstract-homotopy-invariance} are satisfied, hence $\ind\brackets{\Dirac_0}=\ind\brackets{\Dirac_1} \in\KO_0\brackets{\A}$.
\end{proof}
\begin{proof}[Proof of \cref{thm:splitting_theorem}]
  The transmission boundary condition $B_{\text{tr}}\coloneqq \set{\brackets{\phi,\phi}\given \phi\in \Hsp^{1/2}\brackets{N,E}}\subseteq \Hsp^{1/2}\brackets{\partial M,E}$ defines a right-elliptic boundary condition by \cref{lem:transmission-boundary-condition}. It follows by \cref{cor:approximation-elliptic-bc} that
  \begin{equation}
    \Ccinfty\brackets{M,E;B_{\text{tr}}}\subseteq \dom\brackets{\Dirac_{B_{\text{tr}}}}
  \end{equation}
  is dense with respect to the graph norm of~$\Dirac$. For some $u\in \Ccinfty\brackets{M,E;B_{\text{tr}}}$ we define a section $u'$ of the bundle~$E'\to W$ by gluing the smooth section~$u$ along the two boundary components~$N_1$ and~$N_2$. Note that 
  \begin{equation}
    \begin{split}
      \scalarproduct{\Dirac'w'}{u'}_{\Ltwo\brackets{W}}
      =\scalarproduct{\Dirac w}{u}_{\Ltwo\brackets{M}}
      &=\scalarproduct{w}{\Dirac u}_{\Ltwo\brackets{M}}-\scalarproduct{\sigma_\Dirac\brackets{\tau\oplus \brackets{-\tau}}\Rmap w}{\Rmap u}_{\Ltwo\brackets{\partial M}}\\
      &=\scalarproduct{w'}{v'}_{\Ltwo\brackets{W}}
    \end{split}
  \end{equation}
  for all $w'\in\Ccinfty\brackets{W,E'}$, where $w\in\Ccinfty\brackets{M,E;B_{\text{tr}}}$ is obtained by cutting $w'$ along $N$. Consequently, $u'\in\dom\brackets{\brackets{\Dirac'_{\mathrm{c}}}^\ad}=\dom\brackets{\Dirac'_{\max}}$ and $\Dirac'_{\max}u'=v'$. Here~$v'\in \Ltwo\brackets{W,E'}$ is defined as the gluing of~$\Dirac u$ along~$N_1$ and~$N_2$. The second step uses Green's formula in \cref{LemGreensformulaExtension}~(\ref{LemGreensformulaExtension2}), and the last step uses the fact that~$w$ and~$u$ satisfy the transmission boundary condition. It follows that the even and Real $\A$-linear maps 
  \begin{equation}
    u\in \Ccinfty\brackets{M,E;B_{\text{tr}}}\Mapsto u'\in \dom\brackets{\Dirac'_{\text{max}}}\quad \text{and} \quad 
    u\in \Ccinfty\brackets{M,E} \Mapsto u'\in \Ltwo\brackets{W,E'}
  \end{equation}
  extend to even Real $\A$-linear unitary isomorphisms
  \begin{equation}
    \Phi_1\colon \dom\brackets{\Dirac_{B_{\text{tr}}}}\To{} \dom\brackets{\Dirac'_{\text{max}}} \quad \text{and} \quad
    \Phi_2\colon \Ltwo\brackets{M,E} \To{} \Ltwo\brackets{W,E'}.
  \end{equation}
  Here~$\Phi_1$ and~$\Phi_2$ are surjective since their ranges are closed and contain~$\Ccinfty\brackets{W,E'}$, which is dense in the graph norm of~$\Dirac'$ and in the $\Ltwo$-norm, respectively. We obtain that the two unbounded odd Real Fredholm operators~$\Dirac_{B_{\text{tr}}}$ and~$\Dirac'$ are isomorphic in the sense that the following diagram commutes
  \begin{equation}
    \begin{tikzcd}[column sep=3em, row sep=3em]
      \dom\brackets{\Dirac_{B_{\text{tr}}}} 
      \arrow{r}{\Dirac_{B_{\text{tr}}}} 
      \arrow{d}{\cong}[swap]{\Phi_1}
      & \Ltwo\brackets{M,E} 
      \arrow{d}{\cong}[swap]{\Phi_2} \\
      \dom\brackets{\Dirac'_{\text{max}}} 
      \arrow{r}{\Dirac'}
      & \Ltwo\brackets{W,E'},
    \end{tikzcd}
  \end{equation}
  hence their indices coincide in $\KO_0\brackets{\A}$. We obtain by the homotopy invariance of the higher index in \cref{prop:homotopy-invariance}, and \cref{lem:homotopy_of_boundary_conditions} 
  \begin{equation}
    \ind\brackets{\Dirac_{B\oplus \sigma_\Dirac\brackets{\tau}B}}
    \overset{}{=}\ind\brackets{\Dirac_{B_0}}
    =\ind\brackets{\Dirac_{B_1}}
    =\ind\brackets{\Dirac_{B_{\text{tr}}}}
    =\ind\brackets{\Dirac'}\in \KO_0\brackets{\A},
  \end{equation}
  hence the splitting theorem in \cref{thm:splitting_theorem} is proved.
\end{proof}
\section{Examples of boundary conditions} \label{sec:examples}
In this section we study the generalized Atiyah--Patodi--Singer boundary condition (\cref{subsec:APS-bc}) and chiral boundary conditions arising from a suitable involution along the boundary (\cref{subsec:local-chiral-bc}). In \cref{prop:APS-bc} and \cref{prop:chiral-bc}, we give conditions under which these boundary conditions are right-elliptic, complementable, and self-adjoint in the sense of \cref{DefBoundaryCondition}, \cref{DefEllipticBoundaryCondition} and \cref{def:complementable-self-adjoint-bc}.
\begin{setup}
  Let~$M$ be a Riemannian manifold with compact boundary~$\partial M$, $\A$ a unital $\Cstar$-algebra, $E$ and~$F$ two bundles of finitely generated projective Hilbert $\A$-modules over~$M$ equipped with $\A$-linear metric connections, and~$\Dirac\colon \Cinfty\brackets{M,E} \to \Cinfty\brackets{M,F}$ a first-order $\A$-linear differential operator such that $\brackets{M,\Dirac}$ is complete. Suppose~$\Dirac$ is boundary symmetric with respect to a vector field~$T$ along~$\partial M$ pointing into the interior of~$M$. We denote by~$\tau$ the covector field along~$\partial M$ associated to the normalized normal component of~$T$.
\end{setup}
\subsection{The generalized Atiyah--Patodi--Singer boundary condition} \label{subsec:APS-bc}
The generalized Atiyah--Patodi--Singer (APS) boundary condition requires that the boundary values of a section lie in a certain part of the spectrum of the adapted boundary operator~$A$. Equivalently, the projection onto the complementary part of the spectrum vanishes on the boundary values. Since the spectrum of~$A$ need not be discrete, such projections do not always exist. However, if a point~$a\in \R$ is not in the spectrum of~$A$, we can use the functional calculus for~$A$ (see \cref{ThmSelfAdRegularNoBoundary} and \cref{PropFunctionalCalculus}) to define generalized APS boundary conditions. These boundary conditions are right-elliptic in the sense of \cref{DefEllipticBoundaryCondition}. See \cite{Atiyah1975} for the classical APS boundary condition and \cite[Example~7.27]{Baer2012} for the generalized APS boundary condition in the setting of finite-rank vector bundles. 
\begin{prop} \label{prop:APS-bc}
  Let~$A$ be an adapted boundary operator for~$\Dirac$ and $a\in \R\setminus \spec\brackets{A}$. We define
  \begin{equation}
    B^a_{\mathrm{APS}}\coloneqq f^a_\epsilon\brackets{A} \Hsp^{\slfrac{1}{2}}\brackets{\partial M,E} \subseteq \Hcheck_A\brackets{\partial M,E}
  \end{equation}
  for some $\epsilon>0$ such that $\brackets{a-\epsilon, a+\epsilon}\cap \spec\brackets{A}=\emptyset$, and some function $f^a_\epsilon\in \Cinfty\brackets{\R,[0,1]}$ such that $f^a_\epsilon\equiv 1$ on $\brackets{-\infty,a-\frac{\epsilon}{2}}$ and $f^a_\epsilon \equiv 0$ on $\brackets{a+\frac{\epsilon}{2}, \infty}$. Then the following holds:
  \begin{enumerate}
    \item \label{prop:APS-bc-item1}
      $B^a_{\mathrm{APS}}$ is independent of~$\epsilon$ and the function~$f^a_\epsilon$. 
    \item \label{prop:APS-bc-item2}
      $B^a_{\mathrm{APS}}$ defines a right-elliptic boundary condition for~$\Dirac$.
    \item \label{prop:APS-bc-item3}
      Suppose there exist an adapted boundary operator~$\tilde{A}$ for~$\Dirac^\dagger$ and an $\epsilon>0$ such that $\sigma_\Dirac\brackets{\tau} f^a_\epsilon\brackets{A}=f^a_\epsilon\brackets{-\tilde{A}} \sigma_\Dirac\brackets{\tau}$ and 
      \begin{equation}
        \brackets{a-\epsilon, a+\epsilon}\cap \spec\brackets{A}=\emptyset, \quad
        \brackets{-a-\epsilon, -a+\epsilon}\cap \spec\brackets{\tilde{A}}=\emptyset.
      \end{equation}
      Then~$B^a_{\mathrm{APS}}$ is a complementable boundary condition with adjoint boundary condition $B^{-a}_{\mathrm{APS}}$ defined using~$\tilde{A}$.
    \item \label{prop:APS-bc-item4}
      Suppose~$\Dirac$ is formally self-adjoint (in particular $E=F$), $a=0$ and the adapted boundary operator~$A$ anti-commutes with~$\sigma_\Dirac\brackets{\tau}$. Then the Atiyah--Patodi--Singer boundary condition $B_{\mathrm{APS}}\coloneqq B^0_{\mathrm{APS}}$ is right-elliptic, complementable and self-adjoint, and satisfies the properties (\ref{item1:assumption_splitting_theorem})--(\ref{item3:assumption_splitting_theorem}) in \cref{thm:splitting_theorem}.
  \end{enumerate}
\end{prop}
\begin{defi}
  Boundary conditions as in \cref{prop:APS-bc} are called \textit{generalized Atiyah--Patodi--Singer boundary conditions}. 
\end{defi}
\begin{proof}[Proof of \cref{prop:APS-bc}]
  We start with part~(\ref{prop:APS-bc-item1}). Let $\epsilon,\epsilon'>0$ and $f^a_\epsilon,{f^a_{\epsilon'}}'$ be as in the proposition. Since $\supp\brackets{{f^a_{\epsilon'}}'-f^a_\epsilon}\cap \spec\brackets{A}=\emptyset$, we obtain by the properties of the functional calculus in \cref{PropFunctionalCalculus}
  \begin{equation}
    \Ltwonorm{\brackets{{f^a_{\epsilon'}}'\brackets{A}-f^a_\epsilon\brackets{A}}\phi}
    \leq \opnorm{{f^a_{\epsilon'}}'\brackets{A}-f^a_\epsilon\brackets{A}} \Ltwonorm{\phi} 
    =\sup_{t\,\in\,\spec\brackets{A}}\abs{{f^a_{\epsilon'}}'\brackets{t}-f^a_\epsilon\brackets{t}}\,\Ltwonorm{\phi}
    =0
  \end{equation}
  for all $\phi\in \Cinfty\brackets{\partial M,E}$. It follows that $f^a_\epsilon\brackets{A}$ and ${f^a_{\epsilon'}}'\brackets{A}$ agree on smooth sections. Since both operators are bounded on $\Ltwo\brackets{\partial M,E}$, they agree on all of $\Ltwo\brackets{\partial M,E}$ by density, hence their images of $\Hsp^{\slfrac{1}{2}}\brackets{\partial M,E}$ coincide. This proves part~(\ref{prop:APS-bc-item1}). \medbreak
  We next prove part~(\ref{prop:APS-bc-item2}). Fix some~$k\in \N_0$, and some $\epsilon>0$ and $f^a_\epsilon$ as in the proposition. There exists a constant~$C$ such that
  \begin{equation}
    \begin{split}
      \norm{f^a_\epsilon\brackets{A}\phi}^2_{\Hsp^{k+\slfrac{1}{2}}}
      &=\Anorm{\Ltwoscalarproduct[\big]{\brackets{1+A^2}^{k+\slfrac{1}{2}}\brackets{f^a_\epsilon}^2\brackets{A}\phi}{\phi}}\\
      &\leq C\,\Anorm{\Ltwoscalarproduct[\big]{\brackets{1+A^2}^k\check{f}\brackets{A}\brackets{f^a_\epsilon}^2\brackets{A}\phi}{\phi}}\\
      &=C\,\norm{f^a_\epsilon\brackets{A}\phi}_{\Hcheck_A^k}^2
    \end{split}
  \end{equation}
  for all $f^a_\epsilon\brackets{A} \phi\in f^a_\epsilon\brackets{A}\Cinfty\brackets{\partial M,E}=\Cinfty\brackets{\partial M,E}\cap B^a_{\textrm{APS}}$. Here we used in the second step that $\brackets{f^a_\epsilon}^2$ is supported in $\brackets{-\infty,a+\epsilon}$. This shows part~(\ref{DefEllipticBoundaryCondition1}) in \cref{DefEllipticBoundaryCondition}. In particular, the $\Hcheck_A$-norm is equivalent to the $\Hsp^{\slfrac{1}{2}}$-norm on $f^a_\epsilon\brackets{A}\Cinfty\brackets{\partial M,E}$, hence $B^a_{\mathrm{APS}}$ is closed in $\Hcheck_A\brackets{\partial M,E}$ and~$B^a_{\mathrm{APS}}$ defines a boundary condition for~$\Dirac$. To show that~$B^a_{\mathrm{APS}}$ is a right-elliptic boundary condition, it remains to prove part~(\ref{DefEllipticBoundaryCondition2}) in \cref{DefEllipticBoundaryCondition}, namely that 
  \begin{equation}
    f^a_\epsilon\brackets{A}\Cinfty\brackets{\partial M,E}=\Cinfty\brackets{\partial M,E} \cap B^a_{\mathrm{APS}} \subseteq \Hcheck_A^k\brackets{\partial M,E}\cap B^a_{\mathrm{APS}}
  \end{equation}
  is dense with respect to the $\Hcheck^k_A$-norm. Fix some $\phi\in \Hcheck_A^k\brackets{\partial M,E}\cap B^a_{\mathrm{APS}}$. Let $\brackets{\phi_j'}\subseteq \Cinfty\brackets{\partial M,E}$ be a sequence converging to~$\phi$ in the $\Hcheck^k_A$-norm. Since $\phi\in B^a_{\mathrm{APS}}$, there exists $\phi'\in \Hsp^{\slfrac{1}{2}}\brackets{\partial M,E}$ with $\phi=f^a_\epsilon\brackets{A}\phi'$, and we obtain $\brackets{f^a_\epsilon\brackets{A}-1}\phi=0$ by
  \begin{equation}
    \Ltwonorm{\brackets{f^a_\epsilon\brackets{A}-1}\phi}
    \leq \max_{t\,\in\,\spec\brackets{A}}\abs{\brackets{f^a_\epsilon\brackets{t}-1}f^a_\epsilon\brackets{t}}\,\Ltwonorm{\phi'}
    =0.
  \end{equation}
  We define $\phi_j\coloneqq f^a_\epsilon\brackets{A}\phi_j'\in f^a_\epsilon\brackets{A}\Cinfty\brackets{\partial M,E}$ for all $j\in \N_0$ and obtain
  \begin{equation} \label{eq:APS-dense-convergence}
    \norm{\phi_j-\phi}_{\Hcheck_A^k}
    \leq \norm{\phi_j'-\phi}_{\Hcheck_A^k}+\norm{\brackets{f^a_\epsilon\brackets{A}-1}\phi_j'}_{\Hcheck_A^k}
    \To{j\to \infty} 0,
  \end{equation} 
  hence $f^a_\epsilon\brackets{A}\Cinfty\brackets{\partial M,E}$ is dense in $\Hcheck_A^k\brackets{\partial M,E}\cap B^a_{\mathrm{APS}}$ and $B^a_{\mathrm{APS}}$ is right-elliptic. The convergence in \cref{eq:APS-dense-convergence} holds since~$\phi_j'$ converges to~$\phi$ in $\Hcheck^k_A$ and by
  \begin{equation}
    \begin{split}
      \norm{\brackets{f^a_\epsilon\brackets{A}-1}\phi_j'}_{\Hcheck^k_A}^2
      &=\Anorm{\Ltwoscalarproduct{\brackets{1+A^2}^k\check{f}\brackets{A}\brackets{f^a_\epsilon\brackets{A}-1}^2\phi_j'}{\phi_j'}}\\
      &\leq C \,\Anorm{\Ltwoscalarproduct{\brackets{1+A^2}^{k-\slfrac{1}{2}}\brackets{f^a_\epsilon\brackets{A}-1}^2\phi_j'}{\phi_j'}}\\
      &=C\,\norm{\brackets{f^a_\epsilon\brackets{A}-1}\phi_j'}^2_{\Hsp^{k-\slfrac{1}{2}}} 
      \To{j\to \infty} C\, \norm{\brackets{f^a_\epsilon\brackets{A}-1}\phi}^2_{\Hsp^{k-\slfrac{1}{2}}}=0
    \end{split}
  \end{equation}
  for a suitable constant~$C$ independent of~$j$.\medbreak
  We continue with part~(\ref{prop:APS-bc-item3}). Fix~$\epsilon>0$ and~$A$, $\tilde{A}$ as in the proposition. We obtain
  \begin{equation}
    \begin{split}
      \brackets{B^a_{\mathrm{APS}}}^\ad
      &=\set[\big]{\psi\in \Hcheck_{\tilde{A}}\brackets{\partial M,F}\given \pairing{\sigma_\Dirac\brackets{\tau}\phi}{\psi}=0 \, \forall \phi\in B^a_{\mathrm{APS}}} \\
      &=\set[\big]{\psi\in \Hcheck_{\tilde{A}}\brackets{\partial M,F}\given \pairing{\sigma_\Dirac\brackets{\tau}\phi}{f^a_\epsilon\brackets{-\tilde{A}}\psi}=0 \, \forall \phi\in \Hsp^{\slfrac{1}{2}}\brackets{\partial M,E}} \\
      &=\set[\big]{\psi\in \Hcheck_{\tilde{A}}\brackets{\partial M,F}\given \brackets{1-f_\epsilon^{-a}\brackets{\tilde{A}}}\psi=0}\\
      &=f^{-a}_\epsilon\brackets{\tilde{A}}\Hsp^{\slfrac{1}{2}}\brackets{\partial M,F}.
    \end{split}
  \end{equation}
  Here we used the intertwining identity $\sigma_\Dirac\brackets{\tau}f^a_\epsilon\brackets{A}=f^a_\epsilon\brackets{-\tilde{A}}\sigma_\Dirac\brackets{\tau}$, and
  \begin{equation}
    f^{-a}_\epsilon\brackets{\tilde{A}}+f^a_\epsilon\brackets{-\tilde{A}}=1,
    \qquad
    \brackets{f^{-a}_\epsilon\brackets{\tilde{A}}}^2 =f^{-a}_\epsilon\brackets{\tilde{A}}.
  \end{equation} 
  Repeating this argument using $\sigma_{\Dirac^\dagger}\brackets{\tau}f^{-a}_\epsilon\brackets{\tilde{A}}=f^{-a}_\epsilon\brackets{-A}\sigma_{\Dirac^\dagger}\brackets{\tau}$ yields $\brackets{\brackets{B^a_{\mathrm{APS}}}^\ad}^\ad=B^a_{\mathrm{APS}}$. Moreover, we obtain
  \begin{equation}
    \brackets{\brackets{B^a_{\mathrm{APS}}}_\rho}^\ad
    =f^{-a}_\epsilon\brackets{\tilde{A}_\rho}
      \Hsp^{\slfrac{1}{2}}\brackets{\partial M,F^\rho}
    =\brackets{\brackets{B^a_{\mathrm{APS}}}^\ad}_\rho
  \end{equation}
  for every state~$\rho$ of~$\A$, hence~$B^a_{\mathrm{APS}}$ is a complementable boundary condition in the sense of \cref{def:complementable-self-adjoint-bc}~(\ref{def:complementable-self-adjoint-bc-item2}). Here we used that the spectral gaps of~$A$ and~$\tilde{A}$ persist for the localized boundary operators $A_\rho$ and $\tilde{A}_\rho$, respectively, and that the localized cutoff operators are given by $f^a_\epsilon\brackets{A_\rho}$ and $f^{-a}_\epsilon\brackets{\tilde{A}_\rho}$ by \cref{lem:canonical-isometries}.\medbreak
  It remains to prove part~(\ref{prop:APS-bc-item4}). Since $A$ anti-commutes with $\sigma_\Dirac\brackets{\tau}$, the functional calculus gives $\sigma_\Dirac\brackets{\tau}f^0_\epsilon\brackets{A}=f^0_\epsilon\brackets{-A}\sigma_\Dirac\brackets{\tau}$. Parts~(\ref{prop:APS-bc-item2}) and~(\ref{prop:APS-bc-item3}), with $\tilde{A}=A$, show that $B_{\mathrm{APS}}$ is right-elliptic, complementable, and self-adjoint. The properties~(\ref{item1:assumption_splitting_theorem}) and~(\ref{item2:assumption_splitting_theorem}) in \cref{thm:splitting_theorem} hold since $f\brackets{A}$ commutes with $f^0_\epsilon\brackets{A}$ on smooth sections for every even Real function $f\in \Ct\brackets{\R}$ of at most polynomial growth, $\sigma_\Dirac\brackets{\tau}\sigma_\Dirac\brackets{\tau}$ commutes with $f_\epsilon^0\brackets{A}$, and $\sigma_\Dirac\brackets{\tau} \Hsp^{1/2}\brackets{\partial M,E}=\Hsp^{1/2}\brackets{\partial M,E}$. Moreover, property~(\ref{item3:assumption_splitting_theorem}) in \cref{thm:splitting_theorem} holds by
  \begin{equation}
      B_{\mathrm{APS}}+\sigma_\Dirac\brackets{\tau}B_{\mathrm{APS}}
      =f^0_\epsilon\brackets{A}\Hsp^{\slfrac{1}{2}}\brackets{\partial M,E}
        +f^0_\epsilon\brackets{-A}
          \Hsp^{\slfrac{1}{2}}\brackets{\partial M,E}
      =\Hsp^{\slfrac{1}{2}}\brackets{\partial M,E},
  \end{equation}
  hence the last part of the proposition is proved. 
\end{proof}
\subsection{Local boundary conditions and chirality} \label{subsec:local-chiral-bc}
In this subsection, we define chiral boundary conditions. These are boundary conditions induced by a suitable involution~$\chi$ of~$E$ along the boundary of the manifold~$M$ \cite[see][Example~7.26]{Baer2012}. They play a crucial role in the study of scalar curvature on manifolds with boundary as illustrated in \cite{Lott2021} and \cite{Cecchini2024}. We show that chiral boundary conditions are right-elliptic, complementable, self-adjoint, and local (see \cref{def:local-bc}). 
\begin{defi} \label{def:local-bc}
  A boundary condition~$B \subseteq \Hcheck_A\brackets{\partial M,E}$ for~$\Dirac$ is called \textit{local} if there exists a subbundle~$E_0$ of~$\restrict{E}{\partial M}$ such that~$B$ is equal to the closure of $\Cinfty\brackets{\partial M,E_0}$ in the $\Hcheck_A$-norm.
\end{defi}
\begin{prop} \label{prop:chiral-bc}
  Let~$\Dirac$ be formally self-adjoint (in particular $E=F$), and~$\chi$ be a smooth self-adjoint $\A$-linear involution of the bundle
  $\restrict{E}{\partial M}$ such that 
  \begin{itemize}
    \item $\sigma_\Dirac\brackets{\tau}$ anti-commutes with~$\chi$ and
    \item $\sigma_\Dirac\brackets{\xi}$ commutes with~$\chi$ for all $\xi\in \restrict{T^*M}{\partial M}$ with $\xi\brackets{T}=0$. 
  \end{itemize}
  We denote by $E_1\subseteq \restrict{E}{\partial M}$ the~$+1$ eigenbundle of~$\chi$. Then $B_\chi \coloneqq \Hsp^{\slfrac{1}{2}}\brackets{\partial M,E_1}$ defines a right-elliptic complementable self-adjoint local boundary condition for~$\Dirac$ which satisfies the properties (\ref{item1:assumption_splitting_theorem})--(\ref{item3:assumption_splitting_theorem}) in \cref{thm:splitting_theorem} for a suitable choice of adapted boundary operator~$A$.
\end{prop}
\begin{defi} \label{def:chiral-bc}
  Boundary conditions as in \cref{prop:chiral-bc} are called \textit{chiral boundary conditions}. 
\end{defi}
\begin{proof}[Proof of \cref{prop:chiral-bc}]
  Let~$A_0$ be some adapted boundary operator for~$\Dirac$. We write~$A_0$ as 
  \begin{equation} \label{eq:proof-chiral-bc-1}
    A_0=\tfrac{1}{2}\brackets{A_0-\chi A_0 \chi}+\tfrac{1}{2}\brackets{A_0+\chi A_0 \chi}\eqqcolon A+A_1.
  \end{equation}
  Note that 
  \begin{equation} \label{eq:proof-chiral-bc-2}
    \sigma_{\chi A_0 \chi}\brackets{\xi}=\chi \sigma_{A_0}\brackets{\xi} \chi=\chi \sigma_{\Dirac}\brackets{\tau}^{-1}\sigma_{\Dirac}\brackets{\xi} \chi=-\sigma_{A_0}\brackets{\xi}
  \end{equation}
  for all $\xi\in \restrict{T^*M}{\partial M}$ with $\xi\brackets{T}=0$ (see proof of \cref{PropNormalForm}). We obtain that $A$ is of first order, formally self-adjoint, elliptic and anti-commutes with~$\chi$, and that~$A_1$ is a zero-order differential operator. Therefore,~$A$ is an adapted boundary operator for~$\Dirac$ which anti-commutes with~$\chi$. We write 
  \begin{equation} \label{eq:proof-chiral-bc-3}
    \check{f}=\tfrac12 \brackets{\check{f}+\hat{f}}+\tfrac12 \brackets{\check{f}-\hat{f}}\eqqcolon f_{\mathrm{ev}}+f_{\mathrm{odd}}
  \end{equation}
  and obtain for $k\in \N_0$ and $\phi\in \Cinfty\brackets{\partial M, E}\cap B_\chi=\Cinfty\brackets{\partial M,E_1}$
  \begin{equation} \label{eq:proof-chiral-bc-4}
      \abs{\phi}^2_{\Hsp^{k+\slfrac{1}{2}}}
      =\Ltwoscalarproduct[\big]{\brackets{1+A^2}^{k+\slfrac{1}{2}}\phi}{\phi}
      \leq C_k \Ltwoscalarproduct[\big]{\brackets{1+A^2}^k f_{\mathrm{ev}}\brackets{A}\phi}{\phi}
      = C_k \abs{\phi}^2_{\Hcheck^k_A}
  \end{equation}
  for a suitable constant~$C_k$ independent of~$\phi$. In the second step we used that $f_{\mathrm{ev}}\brackets{x}=\tfrac12\brackets{\abs{x}+\abs{x}^{-1}}$ for $\abs{x}\geq 1$, and in the third step
  \begin{equation} \label{eq:proof-chiral-bc-5}
    \Ltwoscalarproduct[\big]{\brackets{1+A^2}^kf_{\mathrm{odd}}\brackets{A}\,\phi}{\phi}
    =\Ltwoscalarproduct[\big]{\brackets{1+A^2}^kf_{\mathrm{odd}}\brackets{A}\,\chi \phi}{\chi \phi}
    =-\Ltwoscalarproduct[\big]{\brackets{1+A^2}^kf_{\mathrm{odd}}\brackets{A}\,\phi}{\phi},
  \end{equation}
  which holds since~$\phi$ satisfies the boundary condition, $\chi$ is self-adjoint and anti-commutes with~$A$, and $\chi^2=1$. Equation~(\ref{eq:proof-chiral-bc-4}) yields that $B_\chi\subseteq \Hcheck_A\brackets{\partial M,E}$ satisfies~(\ref{DefEllipticBoundaryCondition1}) in \cref{DefEllipticBoundaryCondition} and is closed with respect to~$\norm{\placeholder}_{\Hcheck_A}$. In particular, $B_\chi$ defines a boundary condition in the sense of \cref{DefBoundaryCondition}. \medbreak
  We show next that~$B_\chi$ satisfies part~(\ref{DefEllipticBoundaryCondition2}) in \cref{DefEllipticBoundaryCondition}, namely that 
  \begin{equation}
    \Cinfty\brackets{\partial M,E}\cap B_\chi\subseteq \Hcheck^k_A\brackets{\partial M,E}\cap B_\chi
  \end{equation}
  is dense with respect to the $\Hcheck^k_A$-norm for all $k\in \N_0$. Let $k\in \N_0$ and $\phi \in \Hcheck^k_A\brackets{\partial M,E} \cap B_\chi$. Note that~$\chi$ extends to a bounded operator from $\Hcheck^k_A\brackets{\partial M,E} \to \Hhat^k_A\brackets{\partial M,E}$ by 
  \begin{equation}
    \norm{\chi \psi}^2_{\Hhat^k_A}
    =\Anorm{\Ltwoscalarproduct{\brackets{1+A^2}^k \hat{f}\brackets{A} \chi \psi}{\chi \psi}}
    =\Anorm{\Ltwoscalarproduct{\brackets{1+A^2}^k \hat{f}\brackets{-A} \psi}{\psi}}
    =\norm{\psi}^2_{\Hcheck^k_A}
  \end{equation}
  for all $\psi\in \Cinfty\brackets{\partial M,E}$. Here we used that~$\chi$ is formally self-adjoint and that $\chi \brackets{1+A^2}^k \hat{f}\brackets{A}=\brackets{1+A^2}^k \hat{f}\brackets{-A}\chi$ since $A$ anti-commutes with $\chi$. Since~$\phi\in B_\chi$, we obtain 
  \begin{equation}
    \phi =\chi \phi\in \Hcheck^k_A\brackets{\partial M,E} \cap\Hhat^k_A\brackets{\partial M,E}=\Hsp^{k+\slfrac{1}{2}}\brackets{\partial M,E}.
  \end{equation}
  Let $\brackets{\phi_j'}\subset \Cinfty\brackets{\partial M,E}$ be a sequence converging to~$\phi$ in the $\Hsp^{k+\slfrac{1}{2}}$-norm. We define $\phi_j\coloneqq \tfrac{1}{2}\brackets{1+\chi}\phi_j'\in \Ccinfty\brackets{\partial M,E}\cap B_\chi$ for all $j\in \N$, and obtain
  \begin{equation}
    \begin{split}
      \norm{\phi_j-\phi}_{\Hcheck^k_A}
      &\leq \frac{1}{2} \norm{\brackets{1-\chi}\phi_j'}_{\Hcheck^k_A}+\norm{\phi_j'-\phi}_{\Hcheck_A^k} \\
      &\leq C\, \norm{\brackets{1-\chi}\phi_j'}_{\Hsp^{k+\slfrac{1}{2}}}+C\, \norm{\phi_j'-\phi}_{\Hsp^{k+\slfrac{1}{2}}}
      \To{j\to \infty} C\, \norm{\brackets{1-\chi}\phi}_{\Hsp^{k+\slfrac{1}{2}}}=0
    \end{split}
  \end{equation}
  for a suitable constant~$C$ independent of~$j$. Here we used that $\brackets{1-\chi}$ is a zero-order differential operator, hence extends to a bounded operator from $\Hsp^{k+\slfrac{1}{2}}\brackets{\partial M,E}\to \Hsp^{k+\slfrac{1}{2}}\brackets{\partial M,E}$ by \cref{PropExtensionDiffOperator} and Sobolev interpolation. This proves part~(\ref{DefEllipticBoundaryCondition2}) in \cref{DefEllipticBoundaryCondition} and shows that~$B_\chi$ is a right-elliptic boundary condition. \medbreak
  We show next that~$B_\chi$ is self-adjoint in the sense of \cref{def:complementable-self-adjoint-bc}~(\ref{def:complementable-self-adjoint-bc-item3}), i.e.\
  \begin{equation} \label{eq:proof-chiral-bc-7}
    B_\chi=\brackets{B_\chi}^\ad\overset{\text{ def. }}{=}
    \set[\big]{\psi \in \Hcheck_A\brackets{\partial M, E}\big\vert \pairing{\sigma_{\Dirac}\brackets{\tau}\phi}{\psi}=0 \text{ for all } \phi \in B_\chi}.
  \end{equation}
  For~$\phi, \psi\in B_\chi=\Hsp^{\slfrac{1}{2}}\brackets{\partial M,E_1}$, we have 
  \begin{equation} \label{eq:proof-chiral-bc-8}
    \Ltwoscalarproduct{\sigma_\Dirac\brackets{\tau} \phi}{\psi}
    =\Ltwoscalarproduct{\sigma_\Dirac\brackets{\tau} \chi \phi}{\chi \psi}
    =\Ltwoscalarproduct{-\sigma_\Dirac\brackets{\tau} \phi}{\psi},
  \end{equation}
  where we used that~$\chi$ is self-adjoint and that $\sigma_\Dirac\brackets{\tau}$ anti-commutes with~$\chi$. This proves the inclusion~$\subseteq$ in \cref{eq:proof-chiral-bc-7}. 
  Let $\psi\in \Hcheck_A\brackets{\partial M,E}$ such that $\pairing{\sigma_\Dirac\brackets{\tau}\phi}{\psi}=0$ for all $\phi\in B_\chi$. Note that~$\chi$ extends to a bounded operator from $\Hcheck_A\brackets{\partial M,E}$ to $\Hhat_A\brackets{\partial M,E}$ since it anti-commutes with~$A$ by the construction at the beginning of the proof. In particular, $\brackets{1-\chi}\psi\in \Hsp^{-1/2}\brackets{\partial M,E}$, and we obtain
  \begin{equation}
    \pairing{\sigma_\Dirac\brackets{\tau}\phi}{\brackets{1\!-\!\chi}\psi}
    =\pairing{\sigma_\Dirac\brackets{\tau}\phi_0}{\psi}
    \!-\!\underbrace{\pairing{\chi \sigma_\Dirac\brackets{\tau}\phi_0}{\psi}}_{=\pairing{\sigma_\Dirac\brackets{\tau}\phi_0}{\psi}}
    \!+\!\underbrace{\pairing{\sigma_\Dirac\brackets{\tau}\phi_1}{\psi}}_{=0}\!-\!\underbrace{\pairing{\chi \sigma_\Dirac\brackets{\tau}\phi_1}{\psi}}_{=0}
    =0
  \end{equation}
  for all $\phi=\frac{1}{2}\brackets{\phi-\chi \phi}+\frac{1}{2}\brackets{\phi+\chi \phi}\eqqcolon \phi_0+\phi_1\in \Cinfty\brackets{\partial M,E}$, hence $\brackets{1-\chi}\psi=0$. Here we denote by $\pairing{\placeholder}{\placeholder}$ the perfect pairing $\Hsp^{1/2}\brackets{\partial M,E}\times \Hsp^{-1/2}\brackets{\partial M,E}\to \A$ (see \cref{rem:perfect_pairing_Hs}). We used that~$\chi$ is self-adjoint and anti-commutes with $\sigma_\Dirac\brackets{\tau}$. We obtain 
  \begin{equation}
    \psi=\chi \psi\in \Hcheck_A\brackets{\partial M,E}\cap \Hhat_A\brackets{\partial M,E}=\Hsp^{1/2}\brackets{\partial M,E},
  \end{equation}
  hence $\psi\in B_\chi$ which shows the inclusion $\supseteq$ in \cref{eq:proof-chiral-bc-7} and finishes the proof of the self-adjointness of~$B_\chi$.\medbreak
  We show next that~$B_\chi$ is a complementable boundary condition in the sense of \cref{def:complementable-self-adjoint-bc}~(\ref{def:complementable-self-adjoint-bc-item2}). Let~$\rho$ be a state of the $\Cstar$-algebra~$\A$. We obtain by the same considerations that $\brackets{B_{\chi_\rho}}^\ad=B_{\chi_\rho}$. Since the localized boundary condition of~$B_\chi$ is given by $B_{\chi_\rho}$, we obtain
  \begin{equation}
    \brackets{\brackets{B_\chi}_\rho}^\ad
    =\brackets{B_{\chi_\rho}}^\ad
    =B_{\chi_\rho}
    =\brackets{B_\chi}_\rho
    =\brackets{\brackets{B_\chi}^\ad}_\rho,
  \end{equation}
  hence~$B_\chi$ is complementable. \medbreak
  It remains to show that the boundary condition~$B_\chi$ satisfies the three properties in \cref{thm:splitting_theorem}. Property~(\ref{item1:assumption_splitting_theorem}) in \cref{thm:splitting_theorem} follows from the fact that the involution~$\chi$ commutes with~$f\brackets{A}$ on smooth sections for all even functions $f\in \Ct\brackets{\R}$ of at most polynomial growth. Since~$\sigma_\Dirac\brackets{\tau}$ anti-commutes with~$\chi$, we obtain
  \begin{equation} \label{eq:minus1eigenbundle}
    \sigma_\Dirac\brackets{\tau}B_\chi=\Hsp^{1/2}\brackets{\partial M,E_{-1}},
  \end{equation}
  where~$E_{-1}\subseteq \restrict{E}{\partial M}$ is the eigenbundle corresponding to the eigenvalue~$-1$ of the involution~$\chi$. It follows that property~(\ref{item2:assumption_splitting_theorem}) in \cref{thm:splitting_theorem} holds. Moreover, \cref{eq:minus1eigenbundle} together with $E_1+E_{-1}=\restrict{E}{\partial M}$ implies $B_\chi+\sigma_\Dirac\brackets{\tau}B_\chi=\Hsp^{1/2}\brackets{\partial M,E}$. This shows property~(\ref{item3:assumption_splitting_theorem}) in \cref{thm:splitting_theorem} for the boundary condition~$B_\chi$, and the proposition is proved. 
\end{proof}
\phantomsection
\addcontentsline{toc}{section}{References}
\printbibliography
\end{document}